\documentclass[11pt,reqno]{amsart}

\usepackage[letterpaper,margin=1.12in,headheight=14pt,headsep=17pt]{geometry}
\usepackage[T1]{fontenc}
\usepackage{amsmath,amssymb,amsthm,mathtools}
\usepackage{newpxtext}
\usepackage{newpxmath}
\usepackage{mathrsfs}
\usepackage[final]{microtype}

\usepackage{stmaryrd}
\newcommand{\rigidify}{\mkern-5mu\fatslash\mkern5mu}

\usepackage{xcolor}
\usepackage{tikz-cd}
\usepackage{ytableau}
\usepackage{booktabs}
\usepackage{enumitem}

\definecolor{linkblue}{HTML}{22506A}
\usepackage[
  colorlinks=true,
  linkcolor=linkblue,
  citecolor=linkblue,
  urlcolor=linkblue,
  pdfencoding=auto,
  psdextra
]{hyperref}
\hypersetup{
  pdftitle={The order of the top Hodge class on A\string_g and M\string_g},
  pdfauthor={Emma Bishop and Michael Ruofan Zeng}
}
\usepackage{bookmark}
\usepackage[capitalize,nameinlink,noabbrev]{cleveref}
\usepackage{aliascnt}

\numberwithin{equation}{section}

\theoremstyle{plain}
\newtheorem{theorem}{Theorem}[section]
\newaliascnt{proposition}{theorem}
\newtheorem{proposition}[proposition]{Proposition}
\aliascntresetthe{proposition}
\newaliascnt{lemma}{theorem}
\newtheorem{lemma}[lemma]{Lemma}
\aliascntresetthe{lemma}
\newaliascnt{corollary}{theorem}
\newtheorem{corollary}[corollary]{Corollary}
\aliascntresetthe{corollary}

\theoremstyle{definition}
\newaliascnt{definition}{theorem}
\newtheorem{definition}[definition]{Definition}
\aliascntresetthe{definition}
\newaliascnt{example}{theorem}
\newtheorem{example}[example]{Example}
\aliascntresetthe{example}

\theoremstyle{remark}
\newaliascnt{remark}{theorem}
\newtheorem{remark}[remark]{Remark}
\aliascntresetthe{remark}

\crefname{theorem}{theorem}{theorems}
\crefname{proposition}{Proposition}{Propositions}
\crefname{lemma}{lemma}{lemmas}
\crefname{corollary}{corollary}{corollaries}
\crefname{definition}{definition}{definitions}
\crefname{example}{example}{examples}
\crefname{remark}{remark}{remarks}
\crefformat{equation}{(#2#1#3)}
\Crefformat{equation}{(#2#1#3)}

\allowdisplaybreaks[1]

\newcommand{\CH}{\operatorname{CH}}
\newcommand{\GW}{\operatorname{GW}}
\DeclareMathOperator{\Pic}{Pic}
\DeclareMathOperator{\Spec}{Spec}
\DeclareMathOperator{\Hom}{Hom}
\DeclareMathOperator{\End}{End}
\DeclareMathOperator{\Lie}{Lie}
\DeclareMathOperator{\Sym}{Sym}
\DeclareMathOperator{\Gr}{Gr}
\DeclareMathOperator{\Hilb}{Hilb}
\DeclareMathOperator{\GL}{GL}
\DeclareMathOperator{\SL}{SL}
\DeclareMathOperator{\Sp}{Sp}
\DeclareMathOperator{\PSp}{PSp}
\DeclareMathOperator{\codim}{codim}
\DeclareMathOperator{\ord}{ord}
\newcommand{\et}{\text{\'{e}t}}

\title{The order of the top Hodge class on $\mathscr A_g$ and $\mathscr M_g$}
\author{Emma Bishop}
\author{Michael Ruofan Zeng}

\begin{document}
\begin{abstract}
For $g\geq2$, we show that pullback along the Torelli morphism
$\tau_g:\mathscr M_g\rightarrow\mathscr A_g$ in characteristic 0 halves the order of
every positive power of the top Hodge class $\lambda_g$. More precisely, for $i\geq 1$
let $n_i$ be the greatest common divisor of $p^{2i}-1$ over
all primes $p>2i+1$. We prove that for every $m\geq 1$, $\lambda_g^m$ has order $n_g$ on
$\mathscr A_g$ and
$n_g/2$ on $\mathscr M_g$, both in integral Chow over every field of characteristic $0$
and in integral Betti cohomology over $\mathbb C$. For $\lambda_g$, this resolves the
ambiguity of a factor of $2(g-1)!$ in the bounds of Ekedahl and van der Geer on
$\mathscr A_g$ and of a factor of $2$ in the bounds of Mislin on $\mathscr M_g$.
On $\mathscr A_g$, we go further and determine the orders over every field of positive
characteristic and over $\mathbb Z$.

While computing the order of $\lambda_g^2$ on $\mathscr M_g$, we are
led to determine the ideal of universal integral polynomial
relations among the Chern classes of the alternating de Rham class
of a smooth projective morphism over a smooth base in
characteristic $0$. We show that this ideal is generated by $2c_{2i-1}$ and
$(n_i/2)c_{2i}$ for $i\geq1$, and that in each codimension $n$ we can detect all
such relations on the permutation representation of $\Sigma_{2n}$.
For families of curves, we obtain sharp integral refinements of Mumford's relations.
\end{abstract}
\maketitle

\section{Introduction}
Let $g\geq2$. Let $\mathscr A_g$ denote the moduli stack of principally polarized abelian varieties of dimension $g$, and let $\mathscr M_g$ denote the moduli stack of smooth projective geometrically connected curves of genus $g$, both over $\mathbb Z$. For a base scheme $B$, we denote their base changes to $B$ by $\mathscr A_{g,B}$ and $\mathscr M_{g,B}$, respectively. The Torelli morphism $\tau_g:\mathscr M_g\rightarrow\mathscr A_g$ sends a curve $C$ to its Jacobian $J(C)$ equipped with its canonical principal polarization.

Let $\pi:\mathscr X_g\rightarrow\mathscr A_g$ be the universal abelian scheme. The \emph{Hodge bundle} on $\mathscr A_g$ is the rank-$g$ vector bundle $\pi_*\Omega^1_{\mathscr X_g/\mathscr A_g}$, and the
\emph{Hodge bundle} on $\mathscr M_g$ is the rank-$g$ vector bundle
$\pi_*\Omega^1_{\mathscr C_g/ \mathscr M_g}$, where
$\pi:\mathscr C_g\rightarrow \mathscr M_g$ is the universal curve. Since the Torelli morphism
pulls the Hodge bundle back to the Hodge bundle, we abuse notation and write
$\mathbb E_g$ for the Hodge bundle and $\lambda_i=c_i(\mathbb E_g)$ for its Chern
classes on both stacks.

It is well-known that the top Hodge class $\lambda_g$ is torsion in $\CH^g(\mathscr A_{g,\mathbb C})$ \cite[Proposition~1.2]{VanDerGeer1999}. Therefore, it is natural to ask for its additive order in the integral Chow group, how this order changes under pullback along the Torelli morphism, and how it depends on the base $B$.

For $g\geq1$, let
\[
  n_g=2^{3+v_2(g)}\prod_{\substack{\ell>2\ \mathrm{prime}\\\ell-1\mid2g}}\ell^{1+v_\ell(g)},
\]
where $v_\ell(g)$ denotes the exponent of $\ell$ in $g$. In 1994, Mislin \cite[\S5.2, TOR-Theorem]{Mislin1994} showed that the order of $\lambda_g$ in integral Betti cohomology on $\mathscr M_{g,\mathbb C}$ is either $n_g/2$ or $n_g$, with the smaller value occurring in genus $2$. In 2004, Ekedahl and van der Geer \cite[Theorem~3.5 and Corollary~4.5]{EkedahlVanDerGeer2004} gave lower and upper bounds
\[
  \frac{n_g}{2}\mid\ord(\lambda_g)\mid(g-1)!n_g
  \qquad\text{in }\CH^g(\mathscr A_{g,\mathbb C}).
\]

In general, progress towards determining these orders has been limited by the difficulty of computing integral Chow rings of moduli stacks. In genus $2$, Vistoli
\cite{Vistoli1998} computed the integral Chow ring of $\mathscr M_{2,\mathbb C}$, and
Helfer, Jovinelly, Larson, Tenie, and Wang \cite[Theorem~1.1]{HJLTW} computed that of
$\mathscr M_{2,\mathbb C}^{\mathrm{ct}}\cong\mathscr A_{2,\mathbb C}$,
giving the order of $\lambda_2$ as $120=n_2/2$
on $\mathscr M_{2,\mathbb C}$ and $240=n_2$ on $\mathscr A_{2,\mathbb C}$. More recently,
Bishop \cite[Theorems~A and B]{Bishop2026} computed the integral Chow rings of
$\mathscr A_{3,\mathbb C}$ and $\mathscr M_{3,\mathbb C}$, obtaining orders $504=n_3$ and
$252=n_3/2$ for $\lambda_3$, respectively. Thus, in all previously known cases
the order on $\mathscr A_{g,\mathbb C}$ is $n_g$ and pullback
along the Torelli morphism halves this order.

We show that in characteristic 0 this is a general phenomenon, even if we replace
$\lambda_g$ with any of its positive powers. On $\mathscr A_g$ we go even further:
we determine the orders of all positive powers of $\lambda_g$ over any field and in
fact over $\mathbb Z$. In particular, this settles the problem of extending the
upper bound of Ekedahl and van der Geer to $\mathbb Z$ raised in
\cite[Remark~3.6]{EkedahlVanDerGeer2004}.

\begin{theorem}
\label{thm:main}
Let $g\geq2$ and $m\geq1$. For each prime $p$, let $D_{g,p}=n_g/p^{v_p(n_g)}$ be the prime-to-$p$ part of $n_g$. The orders of $\lambda_g^m$ in $\CH^{gm}(\mathscr A_{g,B})$ are as follows, where $k$ is any field of the indicated characteristic.
\[
  \begin{array}{lcc}
    \toprule
    \text{Base }B & \ord(\lambda_g) & \ord(\lambda_g^m),\quad m\geq2\\
    \midrule
    \Spec\mathbb Z&n_g&n_g\\
    \Spec k,\ \operatorname{char}k=0&n_g&n_g\\
    \Spec k,\ \operatorname{char}k=p>2&n_g&D_{g,p}\\
    \Spec k,\ \operatorname{char}k=2&n_g/2&D_{g,2}\\
    \bottomrule
  \end{array}
\]
Over $\mathbb C$, the class $\lambda_g^m$ also has order $n_g$ in
$H^{2gm}(\mathscr A_{g,\mathbb C}^{\mathrm{an}},\mathbb Z)$. In each case, $\lambda_g^m$
generates an additive direct summand of $\CH^{gm}(\mathscr A_{g,B})$ and has the same
order after reduction modulo its order.
\end{theorem}

\begin{theorem}
\label{thm:intro-curves}
Let $k$ be a field of characteristic $0$, and let $g\geq2$. For every $m\geq1$, the class $\lambda_g^m$ has order $n_g/2$ in $\CH^{gm}(\mathscr M_{g,k})$ and in $H^{2gm}(\mathscr M_{g,\mathbb C}^{\mathrm{an}},\mathbb Z)$.
\end{theorem}

In particular, the kernel of pullback along $\tau_g$ on the cyclic subgroup generated by $\lambda_g^m$ in $\CH^{gm}(\mathscr A_{g,k})$ is
\[
  \ker\!\left(\langle\lambda_g^m\rangle\xrightarrow{\ \tau_g^*\ }\CH^{gm}(\mathscr M_{g,k})\right)
  =\left\langle\frac{n_g}{2}\lambda_g^m\right\rangle\cong\mathbb Z/2.
\]

We now describe another of our main results, which we came across only due to our
initial difficulty with extending the $\mathscr A_g$ computation to $\mathscr M_g$.

Let $k$ be a field of characteristic $0$. We first consider $\lambda_g^2$.
For a smooth projective family $\pi: C\rightarrow S$ of geometrically connected curves of genus $g$ with Hodge bundle $\mathbb E$, the Hodge filtration gives
\[
  c_{2g}(\mathcal H^1_{\mathrm{dR}}(C/S))
  =c_g(\mathbb E)c_g(\mathbb E^\vee)=(-1)^g\lambda_g^2,
\]
and so $\lambda_g^2$ differs from the top Chern class of the de Rham bundle by only a sign.
Thus, if we can show that $(n_g/2)c_{2g}(\mathcal H^1_{\mathrm{dR}}(C/S))=0$,
we will have the upper bound in \Cref{thm:intro-curves} for every $m\geq2$.

Now $\mathcal H^0_{\mathrm{dR}}(C/S)$ and $\mathcal H^2_{\mathrm{dR}}(C/S)$ are
trivial line bundles, so we can just as well replace $\mathcal H^1_{\mathrm{dR}}(C/S)$
with the negative of the alternating sum
\[
  -\sum_{i=0}^2(-1)^i[\mathcal H^i_{\mathrm{dR}}(C/S)]\in K_0(S).
\]
The advantage of working with the alternating sum is that, as we
will show in \Cref{thm:derham-polynomial-relations}, it suffices
to prove the corresponding relation for families of points.

More precisely, let $f:X\rightarrow S$ be a smooth projective morphism over a smooth
quasi-projective $k$-scheme, and write
\[
  E_f=\sum_{i\geq0}(-1)^i[\mathcal H^i_{\mathrm{dR}}(X/S)]\in K_0(S)
\]
for its alternating de Rham class. In particular,
$-E_\pi=[\mathbb E]+[\mathbb E^\vee]-2[\mathcal O_S]$.

For a finite \'etale morphism $p: Z\rightarrow S$, we have $E_p=[p_*\mathcal O_Z]$.
Combining the bounds of Fulton and MacPherson \cite[Corollary~19.3]{FultonMacPherson1987}
for permutation bundles with Totaro's comparison theorem \cite[\S13]{Totaro1999}, we obtain
\[
  \frac{n_g}{2}c_{2g}(E_p)=0.
\]

All we need at this point is for this one relation to hold for
$-E_\pi$, even though $\pi$ is not finite \'etale. What we show in
\Cref{thm:derham-polynomial-relations} is considerably stronger: \emph{every} integral
polynomial relation among the Chern classes of finite \'etale algebra bundles holds for
both $E_f$ and $-E_f$ for \emph{every} smooth projective morphism $f$.
Thus, for our family of curves we have
\[
  0=\frac{n_g}{2}c_{2g}(-E_\pi)=(-1)^g\frac{n_g}{2}\lambda_g^2.
\]

More generally, this raises the question of which polynomial relations among the Chern
classes of $E_f$ hold for every smooth projective family. In each codimension we show that
these universal relations can be read off from a single moduli stack of finite \'etale schemes.

Over $k$, the stack $\mathscr B\Sigma_n$ parametrizes finite \'etale schemes of degree $n$. Its universal family is $\pi_n:\mathscr B\Sigma_{n-1}\rightarrow\mathscr B\Sigma_n$, and its alternating de Rham class is the class of the rank-$n$ permutation bundle $\mathcal V_n=(\pi_n)_*\mathcal O_{\mathscr B\Sigma_{n-1}}$. For $P\in\mathbb Z[c_1,c_2,\ldots]$ and $v\in K_0(S)$, write $P(v)=P(c_1(v),c_2(v),\ldots)$. Let $I_{\mathrm{dR}}$ be the ideal of polynomials $P$ for which $P(E_f)=0$ in $\CH^\bullet(S)$ for every $f$ as above.
For $j>0$, let
\begin{equation}
  \label{eq:definition-of-Dj}
  D_j=\prod_{\substack{\ell\ \mathrm{prime}\\\ell-1\mid j}}
  \ell^{1+v_\ell(j)}.
\end{equation}
Thus $D_{2i}=n_i/2$, while $D_j=2$ for odd $j$.

\begin{theorem}
\label{thm:intro-derham-annihilator}
Let $k$ be a field of characteristic zero, and let $P\in\mathbb Z[c_1,c_2,\ldots]$ be homogeneous of weight $n>0$, where $c_i$ has weight $i$. Then $P\in I_{\mathrm{dR}}$ if and only if
\[
  P(\mathcal V_{2n})=0\quad\text{in }\CH^n((\mathscr B\Sigma_{2n})_k).
\]
The ideal is given by
\[
  I_{\mathrm{dR}}=(D_jc_j\mid j\geq1).
\]
The same ideal is obtained by restricting to families with connected rational geometric fibers and allowing the relative dimension to vary. For each $j>0$, $D_j$ is the least positive integer annihilating $c_j(E_f)$ for all families of connected rational surfaces.
\end{theorem}

For a single Chern class in positive even codimension $j$, the coefficient $D_j$ halves the coefficient in the smooth case of Maillot--R\"ossler's theorem for the alternating logarithmic de Rham class \cite[Theorem~1.2(d)]{MaillotRosslerGaussManin}. Since $c(E_f)=c(\mathcal H^2_{\mathrm{dR}}(X/S))$ for families of connected rational surfaces, we also obtain their conjecture \cite[Conjecture~1.1]{MaillotRosslerGaussManin} for these families, again with half the proposed coefficient in even codimension (\Cref{rem:maillot-rossler}).

For our family of curves $\pi:C\rightarrow S$, we similarly have
\[
  c(-E_\pi)=c(\mathcal H^1_{\mathrm{dR}}(C/S))
  =c(\mathbb E)c(\mathbb E^\vee).
\]
Recall that in rational Chow we have Mumford's relations
\cite[Corollary~5.3 and equation~(5.4)]{Mumford1983}
\[
  c(\mathbb E)c(\mathbb E^\vee)=1,\qquad
  \operatorname{ch}_{2m}(\mathbb E)=0\qquad(m\geq1).
\]
Thus, in bounding the order of $\lambda_g^2$, we have already
given an integral refinement of the degree-$2g$ part of the
first of Mumford's relations.

Of course, there was nothing special about the top Chern class
in our argument. Indeed, by
\Cref{thm:derham-polynomial-relations,thm:intro-derham-annihilator},
we have
\[
  \frac{n_i}{2}c_{2i}(\mathbb E\oplus\mathbb E^\vee)
  =D_{2i}c_{2i}(-E_\pi)=0
\]
for every $1\leq i\leq g$. Combining this calculation with
Newton's identities gives integral refinements of both of
Mumford's relations. In the following corollary, $\mathsf N_j(\mathcal E)=\sum_a x_a^j$
for the Chern roots $x_a$ of a vector bundle $\mathcal E$, and
\[
  \operatorname{denom}(B_{2m})
  =\prod_{\substack{\ell\ \mathrm{prime}\\\ell-1\mid2m}}\ell
\]
is the denominator of the Bernoulli number $B_{2m}$.

\begin{corollary}[Integral Mumford relations]
\label{cor:integral-mumford}
Let $k$ be a field of characteristic zero, let $g\geq2$, and let $\mathbb E_g$ be the Hodge bundle on $\mathscr M_{g,k}$. In integral Chow we have
\begin{align*}
  \frac{n_i}{2}\,c_{2i}(\mathbb E_g\oplus\mathbb E_g^\vee)&=0
  &&(1\leq i\leq g),\\
  2\,\operatorname{denom}(B_{2m})\,
  \mathsf N_{2m}(\mathbb E_g)&=0
  &&(m\geq1).
\end{align*}
For each $i\geq1$, $n_i/2$ is the least positive integer annihilating $c_{2i}(\mathbb E_g\oplus\mathbb E_g^\vee)$ for every $g\geq\max\{2,i\}$. For each $m\geq1$, $2\operatorname{denom}(B_{2m})$ is the least positive integer annihilating $\mathsf N_{2m}(\mathbb E_g)$ for every $g\geq2$. Over $\mathbb C$, the same assertions hold in integral Betti cohomology.
\end{corollary}

For smooth families of curves over smooth quasi-projective schemes over an algebraically closed field of characteristic zero, Maillot--R\"ossler's theorem gives the coefficient $n_i$ in the first relation \cite[Theorem~1.2(e)]{MaillotRosslerGaussManin}. Earlier integral bounds for the even Newton classes, including the optimal bounds in some degrees, follow from \cite[\S2.d.3, equation~(2.10)]{Pappas2007}.

It's now natural to wonder whether the relations
\[
  \frac{n_i}{2}c_{2i}(\mathbb E_g\oplus\mathbb E_g^\vee)=0
\]
already hold on $\mathscr A_g$. For $i=g$, we know from
\Cref{thm:main} that this relation fails even in
integral Betti cohomology. It turns out that the same is true
for every $1\leq i\leq g$.

Let $\mathcal H_g=\mathcal H^1_{\mathrm{dR}}
(\mathscr X_{g,\mathbb C}/\mathscr A_{g,\mathbb C})$ denote the de Rham bundle. As above,
by the Hodge filtration we have $c(\mathcal H_g)=c(\mathbb E_g)c(\mathbb E_g^\vee)$. In
particular, $c_{2g}(\mathcal H_g)=(-1)^g\lambda_g^2$. Ekedahl and van der Geer showed that
the order of $c_{2i}(\mathcal H_g)$ in integral cohomology is either $n_i/2$ or $n_i$ for
$1\leq i\leq g$. In genus one the smaller value $n_1/2=12$ occurs, and they raised the
question of whether this might occur in every genus
\cite[Theorem~4.4 and Remark~4.6]{EkedahlVanDerGeer2004}. Combining the case $m=2$ of
\Cref{thm:main} with the calculation in \Cref{prop:hodge-even-primary-order} shows that
the drop in order from $n_i$ to $n_i/2$ is in fact a genus-one fluke.

\begin{corollary}
\label{cor:de-rham}
Let $g\geq2$. For every $1\leq i\leq g$, the class $c_{2i}(\mathcal H_g)$ has order $n_i$ in $H^{4i}(\mathscr A_{g,\mathbb C},\mathbb Z)$.
\end{corollary}

\subsection{Outline of the proofs}
In the course of describing our results, we have already said quite a
bit about how we prove them. We now explain the reduction to families
of points and how we determine the order of $\lambda_g$ itself on
both $\mathscr A_g$ and $\mathscr M_g$ in characteristic $0$.

\subsubsection*{The reduction to families of points}
Let $f:X\rightarrow S$ be a smooth projective morphism as above.
By the motivic Gauss--Bonnet formula of Levine and Raksit
\cite[Theorem~8.3]{LevineRaksit2020}, $E_f$ is the image of
the relative motivic Euler characteristic of $X$ over $S$ under the unit map
from the motivic sphere spectrum to algebraic $K$-theory.
In particular, both $E_f$ and $-E_f$ are in the image of this map.
Thus, to prove \Cref{thm:derham-polynomial-relations}, it suffices to
show that every integral polynomial relation among the Chern classes
of finite \'etale algebra bundles holds for every class in the image
of the unit map (\Cref{prop:chow-etale-detection}).

The description of the motivic sphere due to Elmanto et al.\
\cite[Theorem~5.1.8]{ElmantoEtAl2021} and Bachmann et al.\
\cite[Theorem~1.5]{BachmannEtAl2021} allows us to test these relations on the
universal families over the normally framed Hilbert schemes $X_{d,N}$ of
$d$ points in $\mathbb A_k^N$. The universal family $p:Z\rightarrow X_{d,N}$
still gives the class $[p_*\mathcal O_Z]$ \cite[\S5 and Proposition~6.2]{HoyoisEtAl2025},
but the fibers of $p$ may be nonreduced. We prove in
\Cref{thm:framed-hilbert-chow} that restriction to the finite
\'etale locus induces an isomorphism of integral Chow rings.
Thus, it suffices to check these relations when $p$ is \'etale.

\subsubsection*{The order of $\lambda_g$}
We first explain how we obtain the upper bound of $n_g$ on $\mathscr A_{g,k}$ over a
characteristic 0 field $k$. Let $e:\mathscr A_{g,k}\rightarrow\mathscr X_{g,k}$
be the zero section and write $[0]$ for its class. Since the normal
bundle of the zero section is $\mathbb E_g^\vee$, we have
$e^*[0]=(-1)^g\lambda_g$. For $N\geq2$, let
$[N]: \mathscr X_{g,k}\rightarrow\mathscr X_{g,k}$ denote multiplication by $N$. To
compare $[N]^*[0]$ with $[0]$, we use the following result.

\begin{theorem}
\label{thm:intro-translation}
Let $S$ be a separated scheme of finite type over a field or over $\mathbb Z$.
Let $A\rightarrow S$ be an abelian scheme and let $s\in A(S)$ satisfy $Ns=0$
for some $N\geq2$. Then translation by $s$ acts as the identity on
$\CH(A;\mathbb Z[1/N])$.
\end{theorem}

Applying this over the base $\mathscr X_{g,k}[N]$, we see
that the zero section and the tautological $N$-torsion section of
$\mathscr X_{g,k}\times_{\mathscr A_{g,k}}\mathscr X_{g,k}[N]\rightarrow\mathscr X_{g,k}[N]$
have the same Chow class after inverting $N$. Since $\mathscr X_{g,k}[N]$ is finite
locally free of degree $N^{2g}$ over $\mathscr A_{g,k}$, pushing forward along the first
projection gives
\[
  [N]^*[0]=[\mathscr X_{g,k}[N]]=N^{2g}[0]\qquad\text{in }\CH^g(\mathscr X_{g,k};
  \mathbb Z[1/N]).
\]
Since $[N]\circ e=e$, pulling back along $e$ gives
$(N^{2g}-1)\lambda_g=0$ after inverting $N$.

Ekedahl and van der Geer \cite[Definition--Lemma~3.3]{EkedahlVanDerGeer2004}
observed that $n_g$ is the greatest common divisor of $p^{2g}-1$ as
$p$ ranges over all sufficiently large primes. Thus, for each prime $\ell$,
taking $N=p$ for all sufficiently large $p\ne\ell$ gives
$n_g\lambda_g=0$ in $\CH^g(\mathscr A_{g,k})_{(\ell)}$, so
$n_g\lambda_g=0$ integrally. Notice that this argument works just as well over $\mathbb Z$,
since we made no smoothness assumption on the base in \Cref{thm:intro-translation}.

On the other hand, by considering cyclic covers of $\mathbb P^1$
and their Jacobians, we show that $n_g/2$ divides the order of
$\lambda_g^m$ on both $\mathscr M_{g,k}$ and $\mathscr A_{g,k}$
for every $m\geq1$ (\Cref{prop:cyclic-hodge-order}).
To see that the order on $\mathscr A_{g,k}$ is $n_g$, we need to obtain the missing
factor of 2. In odd genus we use the Gysin sequence for the $\mu_2$-gerbe over the
rigidification of $\mathscr A_g$ by $\{\pm1\}$, and in even genus we
use the Moret--Bailly family in characteristic $3$ to construct families
with generalized quaternion group actions and then compare geometric
fibers with finite coefficients (\Cref{sec:prime-to-characteristic-lower-bounds}).

Pulling back along the Torelli morphism now gives $n_g\lambda_g=0$ on $\mathscr M_{g,k}$.
Thus, the class $\frac{n_g}{2}\lambda_g$ which we have just shown to be nonzero on
$\mathscr A_{g,k}$ is precisely the class that we would like to show vanishes upon
pullback.

Let $\mathscr J$ be the universal Jacobian over $\mathscr M_{g,k}$.
Since $v_2(5^{2g}-1)=v_2(n_g)$, it suffices to show that
$\frac{5^{2g}-1}{2}\lambda_g=0$ in $\CH^g(\mathscr M_{g,k})_{(2)}$.
Now, $5^{2g}-1$ is the degree of the finite \'etale cover
$\mathscr J[5]\setminus0\rightarrow\mathscr M_{g,k}$ parametrizing nonzero
$5$-torsion points, and if we identify each point $P$ with $-P$, we can halve the degree of
the cover.

Over the quotient
$h:\mathscr R=(\mathscr J[5]\setminus0)/\{\pm1\}\rightarrow\mathscr M_{g,k}$,
the tautological $5$-torsion section is defined only up to sign.
To make it descend, we let the involution act on the Jacobian by inversion
as well. Since inversion acts by $-1$ on differentials, the resulting Hodge
bundle is $h^*\mathbb E_g\otimes\mathcal L$, where $\mathcal L$ is the sign
line bundle of the double cover $\mathscr J[5]\setminus0\rightarrow\mathscr R$.

Once again, the zero section and the tautological $5$-torsion
section of this twist have the same Chow class after inverting $5$.
This time the two sections are disjoint, so by self-intersection we have
$c_g(h^*\mathbb E_g\otimes\mathcal L)=0$. Pushing forward along $h$,
we obtain (\Cref{lem:signed-pairing})
\[
  \frac{5^{2g}-1}{2}\lambda_g=-\sum_{j=1}^g\lambda_{g-j}h_*c_1(\mathcal L)^j
  \qquad\text{in }\CH^g(\mathscr M_{g,k})_{(2)}.
\]

It suffices to show
that $h_*c_1(\mathcal L)^j=0$ for every $j>0$. By
\Cref{thm:sign-line-newton}, we have
\[
  h_*c_1(\mathcal L)^j=2\mathsf N_j(\mathbb E_g\oplus\mathbb E_g^\vee)
  \qquad\text{in }\CH^j(\mathscr M_{g,k})_{(2)},
\]
and the right hand side vanishes by the second integral Mumford relation.
Thus $\lambda_g$ has the same order as $\lambda_g^2$, completing the whole argument.

\subsection{AI methodology}
The following models were used while writing this paper. From OpenAI: Astra 6, 6.2, 6.3;
Sol 6.2. From Anthropic: Opus 5.5; Fable 5.1, 5.2. The usage for the Anthropic models
was provided by the \textit{Doing Mathematics with AI Agents} conference at Harvard CMSA,
while the OpenAI usage was from the authors' \$200 ChatGPT
subscriptions. MRZ's subscription was supported by the UW Math AI Lab. The authors used AI to prepare preliminary versions of this paper,
which enabled rapid ``prototyping'' of different structures for the arguments.
The authors also used AI to draft and revise passages of the mathematical exposition, reorganize the arguments, proofread the manuscript, and assist with typesetting.

We now give a thorough description of how AI was used in the research process.

While finishing her recent paper \cite{Bishop2026} on the integral Chow rings of
$\mathscr A_3$ and $\mathscr M_3$, EB realized the result could be used to improve
the bounds of Ekedahl and van der Geer on $\mathscr A_g$ for odd $g$. Astra 6 was used to
improve the upper bound to match this lower bound, and to find the extension to even genus.
Both of these were what could be described as a ``one-shot'', in that the authors provided
very little input other than suggesting the problem and providing the approach for odd
genus. The majority of our effort was spent in
extending the result to $\mathscr M_g$, where there was only a factor of $2$ left to
be determined. After some fairly heavy AI usage, we managed to obtain the order
$n_g/2$ in Betti cohomology over $\mathbb C$. The idea behind this proof is described in \Cref{rem:betti-motivation}.

We weren't quite satisfied with this result, but we had a difficult time finding the right
Chow analogue of the cohomological argument. Astra 6 and 6.2, Sol 6.2, Opus 5.5, and
Fable 5.1 also showed essentially zero acuity for this, despite \textit{very} sustained
efforts over several weeks. After extensive (human) conversations, the authors began to
develop a sense of where the effort needed to be spent. It was then in a lengthy exchange
with Fable 5.2 that EB was able to draw out the key idea, taking an intermediate
route through the motivic Euler characteristic. Interestingly, Fable was \textit{unable}
to do anything with this idea, but Astra 6.2 was. In this sense, the use of AI in this
project took many forms, ranging from pure AI (the one-shot of the upper bound and even
genus case) to a true human--AI collaboration (the $\mathscr M_g$ Chow result) to pure
human research (the impetus for this project, the odd-genus bounds).

\subsection{Acknowledgments}
The authors would like to thank Jarod Alper for helpful discussions.

EB's Claude subscription was supported by the \emph{Doing Mathematics with AI Agents}
conference at Harvard CMSA. MRZ's ChatGPT subscription was supported by the UW Math AI Lab.
MRZ was partially supported by a Simons Dissertation Fellowship in Mathematics.

\section{Upper bounds for the order of $\lambda_g$}

In this section, we establish the upper bounds for the orders of $\lambda_g$ and its powers in \Cref{thm:main}.

For an abelian scheme $\pi:A\rightarrow S$ of relative dimension $g$, its \textit{Hodge bundle} is the rank-$g$ vector bundle $\mathbb E_A=\pi_*\Omega^1_{A/S}$ on $S$.

For a group scheme $G$ over a field $k$, its Lie algebra $\Lie(G)$ is the tangent space at the identity. If $\pi: A\rightarrow S$ is an abelian scheme of relative dimension $g$ and $e:S\rightarrow A$ is the zero section, these tangent spaces form the vector bundle $\Lie(A/S)=(e^*\Omega^1_{A/S})^\vee$ of rank $g$. There are canonical isomorphisms \cite[Proposition~3.15 and Definition~13.9]{EdixhovenVanDerGeerMoonen}
\begin{equation}
  \label{eq:hodge-identities}
  \Omega^1_{A/S}\cong\pi^*e^*\Omega^1_{A/S},\qquad
  \mathbb E_A\cong e^*\Omega^1_{A/S},
\end{equation}
and so the Hodge bundle is canonically isomorphic to $\Lie(A/S)^\vee$.

A homomorphism $A\rightarrow B$ over $S$ induces a map $\Lie(A/S)\rightarrow\Lie(B/S)$, whose dual is pullback on Hodge bundles. In particular, $[-1]_A$ acts as $-1$ on $\Lie(A/S)$ and hence as $-1$ on $\mathbb E_A$ and $(-1)^g$ on $\det\mathbb E_A$.

Assume for the moment that $S$ is smooth over a field or over $\mathbb Z$. Since the normal bundle of the zero section is $\mathbb E_A^\vee$, the self-intersection formula gives
\[
  e^*[e(S)]=c_g(\mathbb E_A^\vee)=(-1)^gc_g(\mathbb E_A).
\]
Thus, to obtain relations involving the top Hodge class, it is natural to study the class of the zero section.

For $N\geq2$, let $[N]: A\rightarrow A$ denote multiplication by $N$. Since $[N]\circ e=e$, we have
\[
  \begin{aligned}
    e^*[A[N]]
    &=e^*[N]^*[e(S)]\\
    &=([N]\circ e)^*[e(S)]\\
    &=e^*[e(S)].
  \end{aligned}
\]
On the other hand, $A[N]$ is finite locally free of degree $N^{2g}$ over $S$. Thus, if we can show that
\begin{equation}
  \label{eq:torsion-kernel}
  [A[N]]=N^{2g}[e(S)]
  \quad\text{in }\CH^g(A;\mathbb Z[1/N]),
\end{equation}
then pulling back along $e$ gives
\[
  (N^{2g}-1)c_g(\mathbb E_A)=0
  \quad\text{in }\CH^g(S;\mathbb Z[1/N]).
\]
Varying $N$ then gives the desired upper bound of $n_g$.

Over $A[N]$, translation by the tautological $N$-torsion section of $A\times_S A[N]$
carries the zero section to the tautological section. If the two sections have the same
class, pushing forward to $A$ gives \eqref{eq:torsion-kernel}. Since $A[N]$ need not be
smooth over $S$, we prove the following result without any smoothness assumption on the
base.

\begin{theorem}
\label{thm:translation}
Let $S$ be a separated scheme of finite type over a field or over $\mathbb Z$. Let $A\rightarrow S$ be an abelian scheme and $s\in A(S)$ satisfy $Ns=0$. Then translation by $s$ acts as the identity on $\CH(A;\mathbb Z[1/N])$.
\end{theorem}

\subsection{Torsion points on abelian varieties}

Suppose first that $S$ is the spectrum of an algebraically closed field of characteristic prime to $N$. Then $A[N]$ consists of $N^{2g}$ distinct points, so \eqref{eq:torsion-kernel} follows if
\[
  [t]=[0_A]\quad\text{in }\CH_0(A;\mathbb Z[1/N])
\]
for every $t\in A[N]$.

We begin with the case of a Jacobian $J$ of a smooth projective curve $C$. In this case, an $N$-torsion point corresponds to a line bundle $\mathcal L$ on $C$ satisfying $\mathcal L^{\otimes N}\cong\mathcal O_C$. To relate the class of this line bundle in $K_0(C)$ to the class of the corresponding point in $\CH_0(J)$, we first express the class of the origin of $J$ in terms of the Poincar\'e bundle.

\begin{lemma}
\label{lem:origin}
Let $(C,o)$ be a smooth projective geometrically connected pointed curve of genus $r\geq1$ over a field $K$. Let $J=\Pic^0(C/K)$ and let $\mathcal P$ be the Poincar\'e bundle on $C\times J$, rigidified along $o\times J$. For the projection $q:C\times J\rightarrow J$,
\[
  [0_J]=c_r(-Rq_*\mathcal P)\quad\text{in }\CH^r(J).
\]
\end{lemma}

\begin{proof}
Choose an integer $n>2r-2$, let $D=n\cdot o$, and set
\[
  \mathcal U=q_*\mathcal P(D),\qquad
  \mathcal W=q_*\bigl(\mathcal P(D)|_{D\times J}\bigr).
\]
Since every fiber of $\mathcal P(D)$ has degree $n>2r-2$, its first cohomology vanishes. Thus $\mathcal U$ and $\mathcal W$ are vector bundles. Tensoring
\[
  0\rightarrow\mathcal O_{C\times J}(-D)
  \rightarrow\mathcal O_{C\times J}
  \rightarrow\mathcal O_{D\times J}
  \rightarrow0
\]
with $\mathcal P(D)$ gives the exact sequence
\[
  0\rightarrow\mathcal P\rightarrow\mathcal P(D)
  \rightarrow\mathcal P(D)|_{D\times J}\rightarrow0,
\]
and so
\[
  -[Rq_*\mathcal P]=[\mathcal W]-[\mathcal U]\quad\text{in }K_0(J).
\]
The filtration of $D=n\,o$ by its successive infinitesimal neighborhoods gives a filtration of $\mathcal W$ where each quotient is the trivial line bundle, because $\mathcal P$ is rigidified along $o\times J$. Consequently $c(\mathcal W)=1$.

We now apply the Segre-class identity from \cite[Example~14.4.5, using Example~4.3.3]{Fulton}. Fulton's genus $g$ is our $r$, his base point $P_0$ is our $o$, and we take his divisor degree to be $0$. With this, the two bundles in his formula are $\mathcal U$ and $\mathcal W$. The cited identity is
\[
  s_i(\mathcal U)=[W_{r-i}]\quad\text{in }\CH(J),
\]
where $s(\mathcal U)=c(\mathcal U)^{-1}$ and $W_j\subseteq J$ is the image of $C^{(j)}$ under $D'\mapsto\mathcal O_C(D'-j\,o)$. For $i=r$, the variety $W_0$ is the reduced origin, since $C^{(0)}=\Spec K$. Hence, using $c(\mathcal W)=1$, we obtain
\[
  \begin{aligned}
    c_r(-Rq_*\mathcal P)
    &=c_r([\mathcal W]-[\mathcal U])\\
    &=[z^r]\frac{c_z(\mathcal W)}{c_z(\mathcal U)}
    =[z^r]\frac1{c_z(\mathcal U)}\\
    &=s_r(\mathcal U)=[W_0]=[0_J]\quad\text{in }\CH(J),
  \end{aligned}
\]
where $[z^r]f(z)$ denotes the coefficient of $z^r$ in $f$.
\end{proof}

\begin{lemma}
\label{lem:jacobian-torsion}
In the setting of \Cref{lem:origin}, if $t\in J(K)$ satisfies $Mt=0$, then
\[
  [t]=[0_J]\quad\text{in }\CH_0(J;\mathbb Z[1/M]).
\]
\end{lemma}

\begin{proof}
The point $t$ corresponds to a rigidified line bundle $\mathcal L$ on $C$ with $\mathcal L^M\cong\mathcal O_C$. Let $x=[\mathcal L]-1\in K_0(C)$. Since $\mathcal L=\mathcal O_C(\sum n_ip_i)$, $x$ is just an integral combination of skyscraper-sheaf classes. Tensoring such a skyscraper sheaf by $\mathcal L$ preserves its class, so $x^2=0$. Hence
\[
  0=[\mathcal L]^M-1=(1+x)^M-1=Mx.
\]

Let $p:C\times J\rightarrow C$ be the projection. Then
\[
  0=p^*(M([\mathcal L]-[\mathcal O_C]))=M([p^*\mathcal L]-[\mathcal O_{C\times J}]).
\]
Multiplying by the class of $\mathcal P$ and pushing along $q$ gives
\[
  M(Rq_*(p^*\mathcal L\otimes\mathcal P)-Rq_*\mathcal P)=0.
\]
Consider the following cartesian diagram, where $\tau$ is translation by $t$.
\[
  \begin{tikzcd}
    C\times J\arrow[r, "\widetilde{\tau}"]\arrow[d, "q"']\arrow[dr, phantom, "\square" description]
    & C\times J \arrow[d, "q"] \\
    J \arrow[r, "\tau"'] & J
  \end{tikzcd}
\]
Using $\tilde\tau^*\mathcal P=\mathcal P\otimes p^*\mathcal L$ and $Rq_*\tilde\tau^*\mathcal P=\tau^* Rq_*\mathcal P$ we have $M(\tau^*Rq_*\mathcal P-Rq_*\mathcal P)=0$. Now set $z=\tau^*(-Rq_*\mathcal P)-(-Rq_*\mathcal P)$. Then the above equation says that $Mz=0$.

Consider $c(z)^M$. We have
\[
  (1+c_1(z)+c_2(z)+\dots)^M=c(z)^M=c(Mz)=1\in\CH(J).
\]
Applying $-\otimes\mathbb Z[\frac1M]$, we inductively deduce that $c_i(z)=0$ for all $i\geq 1$, which shows $c(z)=1\in\CH(J;\mathbb Z[\frac1M])$. Now,
\[
  \begin{aligned}
    \tau^*c(-Rq_*\mathcal P)
    &=c(\tau^*(-Rq_*\mathcal P))\\
    &=c((-Rq_*\mathcal P)+z)\\
    &=c(-Rq_*\mathcal P)c(z)=c(-Rq_*\mathcal P).
  \end{aligned}
\]
By \Cref{lem:origin}, $[-t]=\tau^*[0_J]=[0_J]$. We conclude that $[t]=[0_J]$ using symmetry.
\end{proof}

\begin{lemma}
\label{lem:torsion-lifts}
Let $f:J\rightarrow B$ be a surjective homomorphism of abelian varieties over a field $K$, and let $N>1$. There is an integer $M$ with the same prime divisors as $N$ such that every geometric point of $B[N]$ lifts to $J[M]$. For $b\in B[N](K)$, the scheme $T_b=J[M]\times_B\{b\}$ is nonempty and finite flat over $K$, with degree invertible in $\mathbb Z[1/N]$.
\end{lemma}

\begin{proof}
Let $D=\ker f$, and let $D^0$ be its identity component. Since $D_{\overline K}$ has finitely many connected components, we can choose $d>0$ such that
\[
  dy\in D^0(\overline K)\qquad\text{for every }y\in D(\overline K).
\]
Write $d=d_Nd'$ with all prime divisors of $d_N$ dividing $N$ and $(d',N)=1$, and set $M=Nd_N$.

Choose a geometric lift $x$ of $b\in B[N]$. Then $dNx\in D^0$. Since multiplication by $dN$ is surjective we can pick a $y\in(D^0_{\overline K})_{\mathrm{red}}$ such that $dNy=dNx$. Then $x'=x-y$ is a lift of $b$ which is killed by $dN=Md'$. Choose an integer $a$ divisible by $d'$ with $a\equiv 1\pmod M$. Then $ax'$ is a geometric lift of $b$ which is killed by $M$, as desired.

Lastly, the fiber $T_b$ is a torsor under $\ker(J[M]\rightarrow B[M])$. Its degree divides $M^{2\dim J}$, and hence is invertible in $\mathbb Z[1/N]$.
\end{proof}

\begin{proposition}
\label{prop:field-translation}
Let $B/K$ be an abelian variety over a field and let $b\in B(K)$ satisfy $Nb=0$. Then
\[
  [b]=[0_B]\quad\text{in }\CH(B;\mathbb Z[1/N]).
\]
Moreover, translation by $b$ acts trivially on $\CH(B;\mathbb Z[1/N])$.
\end{proposition}

\begin{proof}
If the dimension of $B$ is $0$ this is immediate, so we may assume that $\dim B>0$. Use \cite[Theorem~11]{Katz1999} to choose a smooth projective geometrically connected curve $C/K$ with a point $o\in C(K)$ and a surjection $f:J=J(C)\rightarrow B$. Consider the scheme $T_b$ of \Cref{lem:torsion-lifts}, and write $T_b=\coprod_iT_i$ where each $T_i$ is local Artinian of length $e_i$ with residue field $K_i$.

Each $K_i$ provides a lift $u_i$ of $b$, and \Cref{lem:jacobian-torsion} tells us that $[u_i]=[0_{J_{K_i}}]$ in $\CH(J_{K_i};\mathbb Z[1/N])$. Now we push to $B_{K_i}$:
\[
  (f_{K_i})_*([u_i]-[0_{J_{K_i}}])=[b_{K_i}]-[0_{B_{K_i}}]=0;
\]
then to $B$ along $\pi:B_{K_i}\rightarrow B$:
\[
  \pi_*([b_{K_i}]-[0_{B_{K_i}}])=[K_i:K]([b]-[0_B]);
\]
then multiply by $e_i$ and sum:
\[
  \left(\sum_i e_i[K_i:K]\right)\left([b]-[0_B]\right)=0.
\]
This sum is exactly $\deg(T_b/K)$, which is invertible in $\mathbb Z[1/N]$ by \Cref{lem:torsion-lifts}. Therefore $[b]=[0_B]\in\CH(B;\mathbb Z[1/N])$.

To see that translation by $b$ acts trivially, let $m:B\times_K B\rightarrow B$ be the addition map. The Pontryagin product is defined as
\[
  *:\CH_i(B)\times\CH_j(B)
  \rightarrow\CH_{i+j}(B),
  \qquad
  \alpha*\beta=m_*(\alpha\times\beta).
\]
If $V\subseteq B$ is an integral subvariety, the restriction of $m$ to $\{b\}\times_K V$ is the isomorphism $V\rightarrow b+V$ given by translation by $b$. Hence
\[
  [b]*[V]=m_*[\{b\}\times_K V]=[b+V]=(t_b)_*[V].
\]
The equality $[b]=[0_B]$ proved above therefore gives
\[
  (t_b)_*\alpha=[b]*\alpha=[0_B]*\alpha=\alpha
  \qquad
  \text{for every }\alpha\in
  \CH_j(B;\mathbb Z[1/N]).\qedhere
\]
\end{proof}

\begin{remark}
\cite[Corollary~3]{Huibregtse1988} proves a stronger version of this over algebraically
closed fields, but we require this slightly weaker version over arbitrary fields.
\end{remark}

To pass from the case of an abelian variety over a field to a family of abelian varieties,
we filter cycles by the dimension of their images in the base.

\begin{lemma}
\label{lem:filtration}
Let $p:X\rightarrow S$ be a morphism of separated schemes of finite type over a field or over $\mathbb Z$, and let $u$ be an $S$-automorphism satisfying $u^N=1$. Suppose that, for every integral closed subscheme $Z\subseteq S$, the induced automorphism acts trivially on $\CH(X_{K(Z)};\mathbb Z[1/N])$. Then $u$ acts trivially on $\CH(X;\mathbb Z[1/N])$.
\end{lemma}

\begin{proof}
Filter $\CH(X;\mathbb Z[1/N])$ by the subgroups $F_d$ generated by integral cycles whose images in $S$ have closures of dimension at most $d$.

Let $W\subseteq X$ be an integral cycle and let $Z$ be the reduced closure of its image in $S$. The cycles $W$ and $u(W)$ lie in $X_Z$. Their difference, by hypothesis, restricts to $0$ in $\CH(X_{K(Z)};\mathbb Z[1/N])$. The Chow group of the fiber over $K(Z)$ is the limit of Chow groups over opens in $Z$, and so $u_*[W]-[W]$ must vanish on some open in $Z$. That is, it is the pushforward of cycles supported on a proper closed subset of $Z$. Hence the operator $u_*-1$ lowers the filtration.

Now, the averaging operator $P=\frac1N\sum_{j=0}^{N-1}u_*^j$ is idempotent. Since every $u_*^j-1$ lowers the filtration, so does $1-P$. Thus the operator $1-P$ is both nilpotent and idempotent, and hence $1-P=0$. Since $u_*P=P$, using $P=1$ gives $u_*=1$, as desired.
\end{proof}

\begin{proof}[Proof of \Cref{thm:translation}]
For every integral closed subscheme $Z\subseteq S$, the generic fiber $A_{K(Z)}$ is an abelian variety and the induced section is killed by $N$. Apply \Cref{prop:field-translation} over $K(Z)$, followed by \Cref{lem:filtration}.
\end{proof}

\subsection{The upper bound}

We now return to our goal of proving
\[
  [A[N]]=N^{2g}[e(S)]
  \quad\text{in }\CH^g(A;\mathbb Z[1/N]).
\]

\begin{proposition}
\label{prop:isogeny-transfer}
Let $A/S$ and $B/S$ be abelian schemes of relative dimension $g$, where $S$ is a smooth separated scheme of finite type over a field or over $\mathbb Z$. Let $f:A\rightarrow B$ be an isogeny of degree $d$ whose kernel is killed by an integer $N\geq2$. For their zero sections $e_A,e_B$, one has
\[
  f^*[e_B(S)]=d[e_A(S)]\quad\text{in }\CH^g(A;\mathbb Z[1/N]).
\]
Consequently
\[
  c_g(\mathbb E_B)=d\,c_g(\mathbb E_A)\quad\text{in }\CH^g(S;\mathbb Z[1/N]).
\]
\end{proposition}

\begin{proof}
Let $T=\ker f$, with structure map $q:T\rightarrow S$ and inclusion $j:T\rightarrow A$. Let $\pi:A_T=A\times_S T\rightarrow A$ be the projection. The map $q$ is finite locally free of degree $d$, so $q_*[T]=d[S]$. Besides its zero section $e_T$, the abelian scheme $A_T/T$ has the section $s_T:t\mapsto(j(t),t)$, which is killed by $N$. Let $\tau$ denote translation by $s_T$. This translation moves $e_T$ to $s_T$, so  we have
\[
  \begin{aligned}
    (s_T)_*[T]&=(\tau_{s_T}\circ e_T)_*[T]\\
    &=(\tau_{s_T})_*\left((e_T)_*[T]\right)\\
    &=(e_T)_*[T]\quad\text{in }\CH(A_T;\mathbb Z[1/N]).
  \end{aligned}
\]

Since $f$ is finite flat and $T=f^{-1}(e_B(S))$, we have $f^*[e_B(S)]=j_*[T]$. Using $\pi\circ s_T=j$ and $\pi\circ e_T=e_A\circ q$, pushing the above equality along $\pi$ gives
\[
  \begin{aligned}
    f^*[e_B(S)]&=j_*[T]=\pi_*(s_T)_*[T]\\
    &=\pi_*(e_T)_*[T]=(e_A)_*q_*[T]\\
    &=d[e_A(S)].
  \end{aligned}
\]

To see the last equation, we use $f\circ e_A=e_B$ and self-intersection for the zero sections, whose normal bundles are $\mathbb E_A^\vee$ and $\mathbb E_B^\vee$, to obtain
\[
  \begin{aligned}
    (-1)^g c_g(\mathbb E_B)
    &=e_B^*[e_B(S)]
    =e_A^*f^*[e_B(S)]\\
    &=d\,e_A^*[e_A(S)]
    =d(-1)^g c_g(\mathbb E_A).
  \end{aligned}
\]
We then cancel the $(-1)^g$ to obtain the second identity.
\end{proof}

\begin{corollary}
\label{cor:family-upper}
Let $A/S$ be an abelian scheme of relative dimension $g$ as above. Let $N\geq2$. Then
\[
  (N^{2g}-1)c_g(\mathbb E_A)=0\quad\text{in }\CH^g(S;\mathbb Z[1/N]).
\]
\end{corollary}

\begin{proof}
Let $f:A\rightarrow A$ be multiplication by $N$. The kernel of $f$ is killed by $N$ and the degree of $f$ is $N^{2g}$. Then \Cref{prop:isogeny-transfer} says $c_g(\mathbb E_A)=N^{2g}c_g(\mathbb E_A)$.
\end{proof}

\begin{lemma}
\label{lem:arithmetic}
Let $M$ be an abelian group, and let $x\in M$. If
\[
  (N^{2g}-1)x=0\quad\text{in }M\otimes\mathbb Z[1/N]\qquad\text{for every }N\geq2,
\]
then $n_gx=0$ in $M$.
\end{lemma}

\begin{proof}
Fix a prime $\ell$ and choose $B>\max\{2g+1,\ell\}$. For every prime $p>B$, the hypothesis implies $(p^{2g}-1)x=0 $ in $M\otimes\mathbb Z_{(\ell)}$, since $p$ is invertible in $\mathbb Z_{(\ell)}$. By \cite[Definition--Lemma~3.3]{EkedahlVanDerGeer2004},
\[
  \gcd_{\substack{p>B\\p\text{ prime}}}(p^{2g}-1)=n_g.
\]
Note that this $\gcd$ must be obtained after some finite amount of primes $p$. Therefore we may express $n_g$ as a $\mathbb Z$-linear combination of $p^{2g}-1$. Hence $n_gx=0$ in $M\otimes\mathbb Z_{(\ell)}$. Since this holds for every prime $\ell$, we obtain $n_gx=0$ in $M$.
\end{proof}

This allows us to establish an upper bound for the order of $\lambda_g$ on $\mathscr A_g.$

\begin{corollary}
\label{cor:universal-upper}
For every $g\geq1$, one has
\[
  n_g\lambda_g=0\quad\text{in }\CH(\mathscr A_{g,\mathbb Z}).
\]
For every field $k$ and every $g\geq2$, we have $n_g\lambda_g=0$ in $\CH^g(\mathscr A_{g,k})$.
Consequently, $n_g\lambda_g^m=0$ for every $m\geq1$ in both cases. For every abelian scheme $A\rightarrow S$ of relative dimension $g$ over a smooth separated scheme of finite type over a field or over $\mathbb Z$, we have
\[
  n_gc_g(\mathbb E_A)=0\quad\text{in }\CH^g(S).
\]
\end{corollary}

\begin{proof}
Combining \Cref{cor:family-upper} for every $N\geq2$ and \Cref{lem:arithmetic} on
$c_g(\mathbb E_A)\in\CH(S)$ gives $n_gc_g(\mathbb E_A)=0$.
\end{proof}

\subsection{Improved upper bounds in positive characteristic}
\label{subsec:five-torsion-upper-bound}
By \Cref{cor:universal-upper}, the order of every positive power of $\lambda_g$ divides $n_g$. In this subsection, we improve this bound to $n_g/2$ for $\lambda_g$ in characteristic $2$ and to $D_{g,p}$ for $\lambda_g^m$, $m\geq2$, in characteristic $p>0$.

We begin with the first improvement. By \Cref{cor:family-upper}, taking $N=5$ gives
\[
  (5^{2g}-1)\lambda_g=0
  \quad\text{in }\CH^g(\mathscr A_{g,k};\mathbb Z[1/5]).
\]
Since
\[
  v_2(5^{2g}-1)=3+v_2(g)=v_2(n_g),
\]
it suffices to show that in characteristic $2$ we have
\[
  \frac{5^{2g}-1}{2}\lambda_g=0
  \quad\text{in }\CH^g(\mathscr A_{g,k};\mathbb Z[1/5]).
\]

Let $A\rightarrow S$ be a principally polarized abelian scheme of relative dimension $g$ over a smooth scheme $S$ over a field of characteristic different from $5$. The degree of
the finite \'etale cover $T=A[5]\setminus0$ is $5^{2g}-1$. Let
\[
  R=T/\{\pm1\},\qquad q: T\rightarrow R,\qquad f: R\rightarrow S,
\]
so that $q$ is a $C_2$-torsor and $f$ has degree $d=(5^{2g}-1)/2$.

Over $T$, the abelian scheme $A_T$ has a tautological nonzero $5$-torsion section. This section does not descend to $A_R$, since replacing $t$ by $-t$ replaces the section by its inverse. However, it becomes equivariant if we also let $C_2$ act on $A$ by inversion. Since inversion acts by $-1$ on invariant differentials, this changes the descent of the Hodge bundle by the sign character of $C_2$.

Let $\mathcal L$ be the line bundle on $R$ associated to the sign character of the $C_2$-torsor $q$. For $j>0$, let
\[
  a_j=f_*c_1(\mathcal L)^j\in\CH^j(S;\mathbb Z[1/5]).
\]
Since $\mathcal L^{\otimes2}\cong\mathcal O_R$, we have $2a_j=0$.

\begin{lemma}
\label{lem:signed-pairing}
Let $\lambda_i=c_i(\mathbb E_A)$ for $0\leq i\leq g$. Then
\begin{equation}
  \label{eq:signed-pairing}
  d\lambda_g=-\sum_{j=1}^g\lambda_{g-j}a_j
  \qquad\text{in }\CH^g(S;\mathbb Z[1/5]).
\end{equation}
\end{lemma}

\begin{proof}
Let $B=(A\times_S T)/C_2$, where the nontrivial element of $C_2$ acts by $(a,t)\mapsto(-a,-t)$. By descent, $B\rightarrow R$ is an abelian scheme with Hodge bundle
\[
  \mathbb E_B\cong f^*\mathbb E_A\otimes\mathcal L.
\]
The zero section $t\mapsto(0,t)$ and the tautological $5$-torsion section $t\mapsto(t,t)$ descend to disjoint sections $e,s: R\rightarrow B$.

Since $5s=e$, \Cref{thm:translation} gives $[s(R)]=[e(R)]$ in $\CH^g(B;\mathbb Z[1/5])$. By the self-intersection formula and the disjointness of $e$ and $s$, we obtain
\[
  \begin{aligned}
    (-1)^gc_g(\mathbb E_B)
    &=e^*[e(R)]\\
    &=e^*[s(R)]\\
    &=0.
  \end{aligned}
\]
Thus, by the projection formula,
\[
  \begin{aligned}
    0
    &=f_*c_g(\mathbb E_B)\\
    &=f_*c_g(f^*\mathbb E_A\otimes\mathcal L)\\
    &=f_*\left(\sum_{j=0}^g f^*\lambda_{g-j}c_1(\mathcal L)^j\right)\\
    &=d\lambda_g+\sum_{j=1}^g\lambda_{g-j}f_*c_1(\mathcal L)^j\\
    &=d\lambda_g+\sum_{j=1}^g\lambda_{g-j}a_j.
  \end{aligned}
  \qedhere
\]
\end{proof}

\begin{corollary}
\label{cor:characteristic-two-upper}
Let $k$ be a field of characteristic $2$. Then
\[
  \frac{n_g}{2}\lambda_g=0
  \qquad\text{in }\CH^g(\mathscr A_{g,k}).
\]
\end{corollary}

\begin{proof}
In characteristic $2$, the sign character is trivial. Hence, $\mathcal L\cong\mathcal O_R$ and $a_j=0$ for every $j>0$. By \eqref{eq:signed-pairing}, we obtain
\[
  \frac{5^{2g}-1}{2}\lambda_g=0
  \qquad\text{in }\CH^g(\mathscr A_{g,k};\mathbb Z[1/5]).
\]
Since $v_2(5^{2g}-1)=v_2(n_g)$, it follows that $\frac{n_g}{2}\lambda_g$ vanishes after localizing at $2$. By \Cref{cor:universal-upper}, this class is annihilated by $2$ and hence vanishes integrally.
\end{proof}

We now return to arbitrary positive characteristic.

\begin{proposition}
\label{prop:frobenius-powers}
Let $k$ be a field of characteristic $p>0$. In $\CH^\bullet(\mathscr A_{g,k})$ we have
\[
  (p^{2g}-1)\lambda_g^2=0,\qquad D_{g,p}\lambda_g^m=0\quad(m\geq2).
\]
\end{proposition}

\begin{proof}
Using the Hodge and conjugate filtrations from \cite[\S3.1]{EkedahlVanDerGeer2009},
we have
\[
  0\rightarrow\mathbb E_g\rightarrow \mathcal H^1_{\mathrm{dR}}\rightarrow\mathbb E_g^\vee
  \rightarrow0
\]
and
\[
  0\rightarrow F_S^*(\mathbb E_g^\vee)\rightarrow \mathcal H^1_{\mathrm{dR}}\rightarrow
  F_S^*\mathbb E_g\rightarrow0,
\]
where $F_S$ is absolute Frobenius on the base. Taking the top Chern class yields
\[
  (-1)^g\lambda_g^2=c_{2g}(\mathcal H^1_{\mathrm{dR}})=(-1)^g p^{2g}\lambda_g^2.
\]
Since $p^{2g}-1$ is coprime to $p$, the $p$-primary component of $\lambda_g^2$ is $0$. \Cref{cor:universal-upper} bounds each other $\ell$-primary component by $\ell^{v_\ell(n_g)}$, and so $D_{g,p}\lambda_g^2=0$. Note that the first equality also follows from \cite[Example~2.4.5]{BrokemperBT} and \cite[Proposition~3.1]{Moonen2026}.
\end{proof}

\section{The order of $\lambda_g$ away from the characteristic in $\mathscr A_g$}
\label{sec:prime-to-characteristic-lower-bounds}

In this section, we determine the $\ell$-primary order of $\lambda_g^m$ on $\mathscr A_g$ for every $m\geq1$ and every prime $\ell$ different from the characteristic.

\begin{theorem}
\label{thm:hodge-order-away-from-characteristic}
Let $k$ be a field, let $g\geq2$ and $m\geq1$, and let $\ell\mid n_g$ be a prime different from $\operatorname{char}(k)$. Let $q=\ell^{v_\ell(n_g)}$ and let $\bar k$ be an algebraic closure of $k$. The images of $\lambda_g^m$ have order $q$ in both
\[
  \CH^{gm}(\mathscr A_{g,k})/q
  \quad\text{and}\quad
  H^{2gm}_{\textup{\'{e}t}}
  \bigl(\mathscr A_{g,\bar k},\mathbb Z/q(gm)\bigr).
\]
The $\ell$-primary component of the integral Chow class $\lambda_g^m$ has order $q$.
\end{theorem}

It suffices to exhibit a family on which the pullback of $\lambda_g^m$ has order $q$ in cohomology with $\mathbb Z/q$ coefficients. As we will see, we may construct this family in any characteristic different from $\ell$.
A natural place to look for such a family is among abelian varieties with automorphisms. For a finite group $G$, the classifying stack $\mathscr B G$ parametrizes $G$-torsors, and vector bundles on it correspond to representations of $G$. A polarization-preserving action of $G$ on a principally polarized abelian variety $A/k$ of dimension $g$ defines $f:\mathscr B G\rightarrow\mathscr A_{g,k}$. The pullback $f^*\mathbb E_g$ is the vector bundle associated with the action of $G$ on $H^0(A,\Omega^1_{A/k})$, and its top Chern class is therefore $f^*\lambda_g$ \cite[Proposition~4.2]{EkedahlVanDerGeer2004}.

A $G$-equivariant principally polarized abelian scheme $B\rightarrow T$ of relative dimension $g$ descends to a family over $[T/G]$ and defines $f:[T/G]\rightarrow\mathscr A_g$. The pullback $f^*\mathbb E_g$ is the descent of $\mathbb E_B$.

\subsection{Cyclic covers}

We use cyclic covers of $\mathbb P^1$ to obtain a lower bound on both $\mathscr M_g$ and $\mathscr A_g$, following \cite[\S5.2, proof of the TOR-Theorem]{Mislin1994} and \cite[proof of Proposition~4.2]{EkedahlVanDerGeer2004}.

By the Betti cohomology of a complex algebraic stack $\mathscr X$, we mean the singular cohomology of its topological realization \cite[\S1 and Theorem~7.1]{Simpson1996}.
We write $\mathscr B G$ for the algebraic classifying stack of a group
scheme $G$ and $B\Gamma$ for the topological classifying space of a
discrete group $\Gamma$. For a finite group $G$, the topological
realization of $\mathscr B G_{\mathbb C}$ has the homotopy type of $BG$.

Let $C$ be a smooth projective curve of genus $g$ over $\mathbb C$ with an action of $\mu_q$, where $q$ is a positive power of a prime $\ell$. The action defines a morphism $f:\mathscr B\mu_q\rightarrow\mathscr M_g$. Taking the Jacobian gives the composite
\[
  \mathscr B\mu_q\xrightarrow{f}\mathscr M_g
  \xrightarrow{\tau_g}\mathscr A_{g,\mathbb C}.
\]
The Hodge bundle on $\mathscr M_g$ is the pullback of the Hodge bundle on $\mathscr A_{g,\mathbb C}$, and its pullback along $f$ is $H^0(C,\omega_C)$. If $C/\mu_\ell\cong\mathbb P^1$, then
\[
  H^0(C,\omega_C)^{\mu_\ell}
  \cong H^0(C/\mu_\ell,\omega_{C/\mu_\ell})=0,
\]
so none of the weights $w_1,\ldots,w_g$ is divisible by $\ell$. Let $z$ be the first Chern class of the standard character of $\mu_q$. For every $m\geq1$ we have
\begin{equation}
  \label{eq:cyclic-hodge-weights}
  (\tau_g\circ f)^*(\lambda_g^m)=f^*(\lambda_g^m)
  =(w_1\cdots w_g)^m z^{gm}
  \quad\text{in }H^{2\bullet}(\mathscr B\mu_q,\mathbb Z)=\mathbb Z[z]/(qz).
\end{equation}

The coefficient is a unit modulo $q$, so this class has order $q$.

For an abelian group $A$, write $A/q=A/qA$ and $A[q]=\ker(q: A\rightarrow A)$ for $q$-torsion of $A$. The sequence
\[
  0\rightarrow\mathbb Z\xrightarrow{q}\mathbb Z\rightarrow\mathbb Z/q\rightarrow0
\]
induces a short exact sequence \cite[\S3.E]{Hatcher2002}

\begin{equation}
  \label{eq:hodge-coefficient-sequence}
  0\rightarrow H^j(\mathscr X,\mathbb Z)/q
  \rightarrow H^j(\mathscr X,\mathbb Z/q)
  \rightarrow H^{j+1}(\mathscr X,\mathbb Z)[q]
  \rightarrow0,
\end{equation}
and so integral cohomology modulo $q$ injects into cohomology with coefficients $\mathbb Z/q$. These cohomologies agree when $H^{j+1}(\mathscr X,\mathbb Z)[q]=0$, that is, when the next integral cohomology group has no $q$-torsion.

Since $H^{2gm}(\mathscr B\mu_q,\mathbb Z)$ is killed by $q$, \eqref{eq:hodge-coefficient-sequence} shows that its reduction modulo $q$ also has order $q$.

\begin{proposition}
\label{prop:cyclic-hodge-order}
Let $g\geq2$, let $\ell$ be a prime with $\ell-1\mid 2g$, and let
\[
  q=\begin{cases}
    \ell^{1+v_\ell(g)},&\ell>2,\\
    2^{2+v_2(g)},&\ell=2.
  \end{cases}
\]
There is a map $f:\mathscr B\mu_q\rightarrow\mathscr M_g$ such that, for every $m\geq1$, the pullbacks of $\lambda_g^m$ along $f$ and $\tau_g\circ f$ have order $q$ in both $H^{2gm}(\mathscr B\mu_q,\mathbb Z)$ and $H^{2gm}(\mathscr B\mu_q,\mathbb Z/q)$.
\end{proposition}

\begin{proof}
It suffices to find a smooth projective genus $g$ curve as described above.
Let $s=2g/(\ell-1)$ and let $C$ be the smooth projective model of
\[
  y^\ell=x(x^s-1)^c,\qquad
  c=\begin{cases}
    1&\text{if }\ell\nmid 1+s,\\
    2&\text{if }\ell\mid 1+s.
  \end{cases}
\]
This is a connected degree-$\ell$ cover due to the simple zero at $x=0$.
The second case occurs only for odd $\ell$, since for $\ell=2$ we have $s=2g$. Either way,
$c$ and $1+cs$ are prime to $\ell$, and so the cover is totally ramified at $0$,
infinity, and the $s$th roots of unity, and unramified elsewhere. Riemann--Hurwitz then
gives
\[
  2g(C)-2=-2\ell+(s+2)(\ell-1)=2g-2.
\]

Let a primitive $q$th root $\zeta$ act by $(x,y)\longmapsto(\zeta^\ell x,\zeta y)$.
Since $(\zeta^\ell)^s=1$, this preserves the equation of the curve. The subgroup
$\mu_\ell$ is generated by $\zeta^{q/\ell}$, which acts by
$(x,y)\mapsto(x,\zeta^{q/\ell}y)$. Hence $C/\mu_\ell$ is the $x$-line, and
\eqref{eq:cyclic-hodge-weights} gives the claimed orders.
\end{proof}

The integer $q$ is the $\ell$-primary part of $n_g/2$. Thus the order of every positive
power of $\lambda_g$ in integral Betti cohomology on $\mathscr M_g$ is divisible by
$n_g/2$. In particular, at $2$ the hyperelliptic curve $y^2=x^{2g+1}-x$ detects order
$2^{2+v_2(g)}$. To get our desired order of $n_g$ on $\mathscr A_g$, we still need one
more factor of $2$.

\subsection{Communicating between different characteristics}

Since the cyclic covers we just constructed give the lower bounds at all odd primes over
$\mathbb C$, we will use specialization to pass to characteristic $p$.

When $q$ is an integer invertible in the base field, we use \'etale cohomology with coefficients $\mathbb Z/q(i)=\mu_q^{\otimes i}$ in degree $2i$, so that Chern classes and cycle classes have their usual Tate twists. Over $\mathbb C$, the Betti--\'etale isomorphism \cite[\S3.4]{Sun2017} identifies the \'etale Chern and cycle classes with the reductions modulo $q$ of their integral Betti counterparts \cite[Cycle, \S\S2.1--2.2]{SGA4.5}.

For any field $k$ and integer $q\geq 2$ invertible in $k$, extension to an algebraic closure $\bar k$ followed by the cycle class map gives a graded ring homomorphism
\begin{equation}
  \label{eq:hodge-cycle-map}
  \CH^\bullet(\mathscr A_{g,k})/q
  \rightarrow
  \bigoplus_{i\geq 0}
  H^{2i}_{\textup{\'et}}\bigl(\mathscr A_{g,\bar k},\mathbb Z/q(i)\bigr)
\end{equation}
which preserves Chern classes \cite[Cycle, 2.1.2, 2.2.10, and 2.3.9--10]{SGA4.5}.

\begin{lemma}
\label{lem:hodge-finite-coefficient-comparison}
Let $q\geq2$, and let $k$ be an algebraically closed field whose characteristic does not divide $q$. The relations among the Hodge Chern classes $\lambda_1,\ldots,\lambda_g$ in the graded ring
\[
  \bigoplus_{d\geq0}H^{2d}_{\textup{\'{e}t}}
  \bigl(\mathscr A_{g,k},\mathbb Z/q(d)\bigr)
\]
are independent of $k$. Over $\mathbb C$, these are also the relations in Betti cohomology with coefficients $\mathbb Z/q$.
\end{lemma}

\begin{proof}
We follow the specialization strategy indicated in \cite[\S4, top of p.~104]{EkedahlVanDerGeer2004}.

By the Chinese remainder theorem, it suffices to work with coefficients $\mathbb Z/\ell^a$ for each prime power $\ell^a$ dividing $q$. Since \'etale cohomology, in characteristic different than $\ell$, with $\mathbb Z/\ell^a$ coefficients is invariant under extensions $L/K$ of algebraically closed fields,  it suffices to show that the relations for the $\lambda_i$ are the same over $\overline{\mathbb Q}$ and over $\overline{\mathbb F}_p$, $p\neq\ell$. Hence we take $R$ to be the strict henselization of $\mathbb Z_{(p)}$, so that we can compare the cohomology of $\mathscr A_{g,R}$ over the (geometric) generic and special points $\Spec\overline{\mathbb Q}$ and $\Spec\overline{\mathbb F}_p$ of $\Spec R$.

To apply specialization, we pass to a level cover of $\mathscr A_g$. Let $N\geq3$ be invertible on a scheme $S$, and fix a primitive $N$th root of unity on $S$. For a principally polarized abelian scheme $A/S$ of relative dimension $g$, a \emph{full symplectic level-$N$ structure} is an isomorphism $(\mathbb Z/N)^{2g}_S\cong A[N]$ identifying the standard alternating pairing with the Weil pairing of the polarization. Here the chosen root of unity identifies $\mu_N$ with $\mathbb Z/N$ \cite[Definition~1.7.1(iii)]{Chai1985}.

The moduli stack $\mathscr A_g[N]_S$ of abelian varieties with these structures is a smooth quasi-projective scheme over $S$ \cite[Theorem~1.7.2(b)]{Chai1985}, \cite[Chapter~7, Theorem~7.9 and the remark following its proof]{Mumford1965}. The group $\Sp_{2g}(\mathbb Z/N)$ acts by changing the symplectic basis, and forgetting the basis is a finite \textup{\'etale} $\Sp_{2g}(\mathbb Z/N)$-torsor. Consequently, $\mathscr A_{g,S}\cong[\mathscr A_g[N]_S/\Sp_{2g}(\mathbb Z/N)]$.

Choose $N\geq3$ prime to $p$, and let $X=\mathscr A_g[N]_R$ be the full symplectic level-$N$ cover of $\mathscr A_{g,R}$. Thus $X$ is a smooth scheme over $R$ and $\mathscr A_{g,R}=[X/\Sp_{2g}(\mathbb Z/N)]$. By \cite[Theorems~6.4.1.1 and 7.3.3.4]{Lan2013} there is a toroidal compactification $\overline X$ that is smooth and proper over $R$ with $\overline X\setminus X$ a relative normal-crossings divisor.

Let $\bar\eta=\Spec\overline{\mathbb Q}$ and $\bar s=\Spec\overline{\mathbb F}_p$, as above. Since the coefficient sheaf $\mathbb Z/\ell^a(d)$ is pulled back from $\Spec R$, it extends as a locally constant sheaf over $\overline X$. As $\overline X$ is smooth and proper over $R$ with relative normal-crossings boundary, specialization gives the isomorphism \cite[Expos\'e~XIII, 2.1.5 and Proposition~2.1.9]{SGA7II}
\begin{equation}
  \label{eq:hodge-specialization}
  R\Gamma(X_{\bar\eta},\mathbb Z/\ell^a(d))\xrightarrow{\sim}R\Gamma(X_{\bar s},
  \mathbb Z/\ell^a(d)).
\end{equation}

For $t=\bar\eta,\bar s$, we have $\mathscr A_{g,t}=[X_t/\Sp_{2g}(\mathbb Z/N)]$. Thus cohomological descent, as in \cite[(1.3.1) and (2.2.2)--(2.2.3)]{Illusie2015}, gives
\begin{equation}
  \label{eq:hodge-level-descent}
  R\Gamma\left(\mathscr A_{g,t},\mathbb Z/\ell^a(d)\right)\cong
  R\Gamma\left(\Sp_{2g}(\mathbb Z/N),R\Gamma(X_t,\mathbb Z/\ell^a(d))\right).
\end{equation}
By functoriality, the specialization isomorphism in \eqref{eq:hodge-specialization} is $\Sp_{2g}(\mathbb Z/N)$-equivariant. Hence applying $R\Gamma(\Sp_{2g}(\mathbb Z/N),-)$ and using \eqref{eq:hodge-level-descent} on each fiber gives an isomorphism
\[
  R\Gamma\left(\mathscr A_{g,\bar\eta},\mathbb Z/\ell^a(d)\right)\xrightarrow{\sim}
  R\Gamma\left(\mathscr A_{g,\bar s},\mathbb Z/\ell^a(d)\right),
\]
and so specialization is an isomorphism on cohomology. For a class $\alpha$ on $\mathscr A_{g,R}$, specialization has the property that $\operatorname{sp}(\alpha|_{\bar\eta})=\alpha|_{\bar s}$ by \cite[Expos\'e~XIII, (2.1.8.5)]{SGA7II}, and functoriality of Chern classes then gives
\[
  \operatorname{sp}\left(c_i(\mathbb E_g|_{\bar\eta})\right)=c_i(\mathbb E_g|_{\bar s}).
\]
Since specialization is an isomorphism, we see that any relations between these Chern
classes must be the same over $\overline{\mathbb Q}$ and $\overline{\mathbb F}_p$,
and so the relations are the same over any algebraically closed field where $q$ is
invertible.
\end{proof}

\subsection{The prime \texorpdfstring{$2$}{2} in even genus}

For even $g$, we construct a family with an action of a quaternion group of order $2^{3+v_2(g)}$ to prove the bound at $2$.

Let $n\geq2$ be a power of $2$, and let
\[
  Q_{4n}=\langle a,b\mid
  a^{2n}=1,\ b^2=a^n,\ bab^{-1}=a^{-1}\rangle.
\]
Over an algebraically closed field of characteristic different from $2$, choose a primitive $2n$th root $\zeta$ and the faithful representation
\begin{equation}
  \label{eq:hodge-quaternion-representation}
  \rho(a)=\begin{pmatrix}\zeta&0\\0&\zeta^{-1}\end{pmatrix},
  \qquad
  \rho(b)=\begin{pmatrix}0&1\\-1&0\end{pmatrix}.
\end{equation}
This representation has determinant $1$. The element $z=a^n$ is the unique element of order $2$ in $Q_{4n}$, and $\rho(z)=-I_2$.

Over $\mathbb C$, the action of $Q_{4n}$ on $\rho$ is free away from the origin. As we will see, $c_2(\rho)^{gm/2}$ therefore generates $H^{2gm}(BQ_{4n},\mathbb Z)\cong\mathbb Z/4n$. Since $4n$ is a power of $2$, any class in this group which restricts nontrivially to $\langle z\rangle$ must be a generator.

This suggests that we should look for an action of $Q_{4n}$ on a principally polarized abelian variety on which $z$ acts as $[-1]$. The Hodge bundle would then restrict to a sum of copies of the sign representation, so $\lambda_g^m$ would restrict nontrivially.

\subsubsection{Quaternion actions on supersingular abelian surfaces}

We begin with a $Q_{16}$-action on a polarized supersingular surface.

An ample line bundle $\mathcal N$ on an abelian variety $A$ gives a polarization $\lambda_{\mathcal N}: A\rightarrow A^\vee$ by $x\mapsto t_x^*\mathcal N\otimes\mathcal N^{-1}$, where $t_x$ is translation by $x$. A polarization is called \textit{principal} when this homomorphism is an isomorphism. Fix a principal polarization $\lambda_0$ and let $D:A\rightarrow A$ be an endomorphism. The \textit{Rosati involution} is $D\mapsto D^\dagger=\lambda_0^{-1}D^\vee\lambda_0$. Given a polarization $\eta: A\rightarrow A^\vee$, set $P=\lambda_0^{-1}\circ\eta\in\End(A)$. An automorphism $D$ of $A$ preserves $\eta$ precisely when $D^\dagger P D=P$ \cite[Proposition~7.6, Definition~11.6, and (12.23)]{EdixhovenVanDerGeerMoonen}.

The endomorphisms of a product of elliptic curves $E^r$ are matrices with entries in $\End(E)$. For an endomorphism $D$, its $(i,j)$-entry is the composite $E\hookrightarrow E^r\xrightarrow{D}E^r\rightarrow E$ of the inclusion of the $j$th factor, $D$, and the projection to the $i$th factor. Relative to the principal polarization of the product, the Rosati involution is conjugate transpose of these matrices. Over an algebraically closed field, polarizations on $E^2$ where $E$ is supersingular therefore correspond to positive definite Hermitian matrices in this description \cite[\S4.1]{Pieper2022}.

Over $k=\overline{\mathbb F}_3$, let $E: y^2=x^3-x$ and choose $\iota\in k$ with $\iota^2=-1$. This curve is supersingular \cite[Example~4.9]{Pieper2022}. Its endomorphisms $i(x,y)=(-x,\iota y)$ and $\pi(x,y)=(x^3,y^3)$ satisfy
\[
  i^2=-1,\qquad \pi^2=-3,\qquad \pi i=-i\pi.
\]
For $x\in \End(E)$, let $\overline x$ denote the Rosati involution for $\mathcal O_E(0)$, which sends $i$ and $\pi$ to $-i$ and $-\pi$. Since $E[2]$ is rational over $\mathbb F_3$, Frobenius fixes $E[2]$, so $1+\pi$ vanishes on $E[2]$ and factors through $[2]$. Thus $w=(1+\pi)/2$ is an endomorphism, and
\begin{equation}
  \label{eq:hodge-integral-endomorphism-w}
  \bar w=1-w,\qquad w\bar w=1,\qquad w^2=w-1,\qquad wi=i\bar w.
\end{equation}

Relative to the product principal polarization, the polarization $\eta$ of \cite[\S4.1 and Example~4.9]{Pieper2022} is represented by
\begin{equation}
  \label{eq:hodge-supersingular-polarization}
  P=\begin{pmatrix}3&\alpha\\-\alpha&3\end{pmatrix},
  \qquad \alpha=(1+i)\pi,
\end{equation}
with $\ker\eta=E^2[F]$, where $F$ is the relative Frobenius.

\begin{proposition}
The polarized surface $(E^2,\eta)$ admits an action of $Q_{16}$ in which the unique element of order $2$ acts as $[-1]$.
\end{proposition}

\begin{proof}
Define
\begin{equation}
  \label{eq:hodge-quaternion-matrices}
  A=\begin{pmatrix}-i&w\\-w&0\end{pmatrix},
  \qquad
  B=\begin{pmatrix}0&i\\i&0\end{pmatrix}.
\end{equation}
The relations in \eqref{eq:hodge-integral-endomorphism-w} give $A^4=B^2=-I_2$ and $BA=A^{-1}B$. Since $A$ has order $8$ and $B\notin\langle A\rangle$, these matrices generate $Q_{16}$.

For the matrix $P$ in \eqref{eq:hodge-supersingular-polarization}, the identities $\alpha i=-i\alpha$ and $w\alpha-\alpha w=3i$ give $PA=(A^{-1})^\dagger P$ and $B^\dagger PB=P$. Thus $A^\dagger PA=B^\dagger PB=P$, so both generators preserve $\eta$.
\end{proof}

\subsubsection{The Moret--Bailly family}

To obtain a principal polarization, we take the quotient of $E^2$ by a subgroup of $\ker\eta=E^2[F]$ isomorphic to $\alpha_3$. We recall why these subgroups are parametrized by $\mathbb P(\Lie(E^2))$.

Let $k$ be of characteristic $p>0$. For a $k$-scheme $X$, the \textit{absolute Frobenius} $F_X:X\rightarrow X$ fixes the underlying topological space of $X$ and sends each function to its $p$th power. If $X^{(p)}=X\times_{k,F_k} \Spec k$, the \textit{relative Frobenius} is the unique map $F_{X/k}: X\rightarrow X^{(p)}$ making the following diagram commute \cite[Tag~0CC6]{StacksProject}
\[
  \begin{tikzcd}[row sep=3em, column sep=4em]
    X \arrow[r, "F_{X/k}"']\arrow[rr, bend left=16, "F_X"]\arrow[dr]
    & X^{(p)} \arrow[r] \arrow[d] & X \arrow[d] \\
    & \Spec k \arrow[r, "F_k"] & \Spec k.
  \end{tikzcd}
\]
For an abelian variety $A$ of dimension $g$ over $k$, the relative Frobenius $F_{A/k}:A\rightarrow A^{(p)}$ is an isogeny of degree $p^g$ \cite[Tag~0CCF]{StacksProject}. When $k=\mathbb F_p$, we have $A^{(p)}=A$, so the relative Frobenius is an endomorphism of $A$.

For a group scheme $G$ over $k$, we write $G[F]=\ker F_{G/k}$ for the kernel of relative Frobenius. For the additive group $\mathbb G_a$, we have $\mathbb G_a[F]=\alpha_p=\Spec k[t]/(t^p)$. Notice that although $\alpha_p$ has only the identity as a geometric point, it has length $p$ and a $1$-dimensional Lie algebra.

Over an algebraically closed field, an elliptic curve $E$ is \emph{supersingular} if $E[p](k)=0$. A supersingular elliptic curve has $E[F]\cong\alpha_p$, and hence $E^r[F]\cong\alpha_p^r$ \cite[\S4.2]{Pieper2022}. Since the differential of $F_{E^r/k}$ is $0$, the inclusion $E^r[F]\hookrightarrow E^r$ gives an isomorphism of their Lie algebras.

For a line bundle $\mathcal L$ on a $k$-scheme $S$, we write $\alpha(\mathcal L)$ for the kernel of relative Frobenius $\operatorname{Tot}(\mathcal L)\rightarrow\operatorname{Tot}(\mathcal L^{\otimes p})$ viewed as a group scheme over $S$. Subgroup schemes of $\alpha_p^r$ isomorphic to $\alpha_p$ correspond to lines in $\Lie(\alpha_p^r)$ \cite[Theorem~2.2]{Pieper2022}. This correspondence also works in families: a line subbundle determines a subgroup locally isomorphic to $\alpha_p$. Thus, for supersingular $E$, a family of $\alpha_p$-subgroups of $E^r[F]$ over $S$ corresponds to a line subbundle of $\Lie(E^r)\otimes_k\mathcal O_S$, or equivalently to a map $S\rightarrow P=\mathbb P(\Lie(E^r))$. The tautological line $\mathcal O_P(-1)$ corresponds to the universal subgroup $\alpha(\mathcal O_P(-1))\subseteq E^r[F]\times_k P$.
Our $\alpha(\mathcal L)$ is denoted $\alpha(\mathcal L^\vee)$ in
\cite[Theorem~2.2 and Definition~2.3]{Pieper2022}.

We now form the Moret--Bailly family for $(E^2,\eta)$ \cite[Expos\'e~VIII, \S1.4]{MoretBailly1981}. Let $V=\Lie(E^2)$ and $\mathcal L=\mathcal O_{\mathbb P(V)}(-1)$. Thus the tautological line bundle defines a subgroup $\alpha(\mathcal L)\subseteq E^2\times\mathbb P(V)$. The quotient
\[
  B_*=(E^2\times\mathbb P(V))/\alpha(\mathcal L)
\]
is an abelian scheme of relative dimension $2$, and $\eta$ descends to a principal polarization on it \cite[\S4.2, especially Lemma~4.2]{Pieper2022}.

The $Q_{16}$-action on $E^2$ acts on $V$ and carries each $\alpha_3$-subgroup to the one corresponding to its image line, so it acts on $B_*\rightarrow\mathbb P(V)$. Since the quotient map is $Q_{16}$-equivariant and $Q_{16}$ preserves $\eta$, uniqueness of the descended polarization implies that $Q_{16}$ preserves it as well. The element $-I_2$ fixes $\mathbb P(V)$ and acts as $[-1]$ on every quotient. The next lemma constructs an action of a larger group on a product of pullbacks of the original family, provided that group already acts on the base.

\begin{lemma}
\label{lem:hodge-family-induction}
Let a finite group $G$ act on a scheme $T$, let $H\subseteq G$, and let $B\rightarrow T$ be an $H$-equivariant principally polarized abelian scheme of relative dimension $e$. There is a $G$-equivariant principally polarized abelian scheme $\operatorname{Ind}_H^G B\rightarrow T$ of relative dimension $e[G:H]$. If $z\in H$ is central in $G$, fixes $T$, and acts as $[-1]$ on $B$, then $z$ acts as $[-1]$ on $\operatorname{Ind}_H^G B$.
\end{lemma}

\begin{proof}
Choose representatives $t_1,\ldots,t_{[G:H]}$ for the left cosets of $H$ and form
\[
  \operatorname{Ind}_H^G B
  =\prod_{j=1}^{[G:H]}(t_j^{-1})^*B
  \quad\text{over }T,
\]
with the product principal polarization.

For $\gamma\in G$, write $\gamma t_j=t_{\sigma_\gamma(j)}h_{\gamma,j}$, where $h_{\gamma,j}\in H$. On the fiber over $x\in T$, use $h_{\gamma,j}$ to send $B_{t_j^{-1}x}$ to $B_{t_{\sigma_\gamma(j)}^{-1}\gamma x}$. The coset identities give the group law, and the factor maps preserve the polarization. If $z$ satisfies the hypotheses, then $zt_j=t_jz$, so it fixes every factor and acts on each as $[-1]$.
\end{proof}

In the Moret--Bailly family of abelian surfaces, $-I_2\in Q_{16}$ acts as $[-1]$ on each fiber, so it acts by $-1$ on the Hodge bundle. When we induce this abelian scheme to a larger quaternion group, \Cref{lem:hodge-family-induction} preserves this action of the element of order $2$.

\begin{lemma}
\label{lem:hodge-quaternion-central-restriction}
Let $g\geq2$ be even, let $k=\overline{\mathbb F}_3$, and let $G$ be the quaternion group of order $2^{3+v_2(g)}$ with central involution $z$. For a choice of the primitive root $\zeta$ in \eqref{eq:hodge-quaternion-representation}, there is a principally polarized abelian scheme of relative dimension $g$ over $\mathscr Y=[\mathbb P(\rho)/G]$. For each $k$-point of $\mathbb P(\rho)$, the pullback of its Hodge bundle along $\mathscr B\langle z\rangle\rightarrow\mathscr Y$ is the direct sum of $g$ copies of the sign representation.
\end{lemma}

\begin{proof}
Let $r=2^{v_2(g)-1}$ and write $g=2rs$ with $s$ odd. Then $G=Q_{16r}$, with generators $a,b$ as in \eqref{eq:hodge-quaternion-representation}. The subgroup $H=\langle a^r,b\rangle$ is $Q_{16}$ and has index $r$. We identify its generators with $A,B$ from \eqref{eq:hodge-quaternion-matrices}.

On $V=\Lie(E^2)$, an eigenvalue $\xi$ of $a^r$ is a primitive eighth root, since $(a^r)^4$ acts as $-1$. The generator $b$ interchanges the eigenspaces for $\xi$ and $\xi^{-1}$ and satisfies $b^2=-I_2$. Choose eigenvectors so that $b$ has the matrix in \eqref{eq:hodge-quaternion-representation}, and choose a primitive $8r$th root $\zeta$ with $\zeta^r=\xi$. Using $\zeta$ in \eqref{eq:hodge-quaternion-representation} defines a faithful representation $\rho$ of $G$ with determinant $1$ extending the action on $V$.

Since $\rho|_H\simeq V$, the Moret--Bailly abelian scheme $B_*\rightarrow\mathbb P(V)$ is $H$-equivariant over $T=\mathbb P(\rho)$. By \Cref{lem:hodge-family-induction}, the abelian scheme $\operatorname{Ind}_H^G B_*$ is $G$-equivariant and has relative dimension $2r$. The product of $s$ copies, with diagonal $G$-action and product principal polarization, descends to an abelian scheme of relative dimension $g$ over $\mathscr Y=[T/G]$. Let $f:\mathscr Y\rightarrow\mathscr A_{g,k}$ be its classifying morphism.

The central involution $z=a^{4r}$ fixes $T$ and acts as $[-1]$ on every factor, so it acts by $-1$ on every fiber of $f^*\mathbb E_g$.
\end{proof}

\subsubsection{The cohomology of the quaternion group}

We first recall how the Gysin sequence gives the periodicity of the cohomology of $G$.

For a line bundle $\mathcal L$ on $\mathscr X$, we let $\mathcal L^\times$ denote $\operatorname{Tot}(\mathcal L)$ with its zero section removed. For $R=\mathbb Z$ or $\mathbb Z/q$, the Gysin sequence \cite[\S4.D]{Hatcher2002} contains
\begin{equation}
  \label{eq:hodge-gysin-sequence}
  H^{j-2}(\mathscr X,R)\xrightarrow{\,c_1(\mathcal L)\smile-\,}H^j(\mathscr X,R)
  \rightarrow H^j(\mathcal L^\times,R)\rightarrow H^{j-1}(\mathscr X,R),
\end{equation}
and so the kernel of $H^\bullet(\mathscr X,R)\rightarrow H^\bullet(\mathcal L^\times,R)$ is the ideal generated by $c_1(\mathcal L)$.

For a complex vector bundle of rank $2$, the corresponding map in the Gysin sequence is multiplication by the second Chern class. When a finite group acts freely away from the origin of a $2$-dimensional representation, this gives the following calculation.

\begin{lemma}
\label{lem:free-plane-cohomology}
Let $G$ be a finite group acting freely away from the origin of a $2$-dimensional complex representation $V$. Then $c_2(V)$ generates $H^4(BG,\mathbb Z)\cong\mathbb Z/|G|$, and multiplication by $c_2(V)$ induces isomorphisms
\[
  H^i(BG,\mathbb Z)\xrightarrow{\ \smile c_2(V)\ }H^{i+4}(BG,\mathbb Z)
  \qquad(i>0).
\]
Moreover, $H^2(BG,\mathbb Z)\cong G^{\mathrm{ab}}$ and $H^i(BG,\mathbb Z)=0$ for odd $i$.
\end{lemma}

\begin{proof}
Choose a $G$-invariant Hermitian metric on $V$. Since $G$ acts freely on the unit sphere $S^3\subseteq V$, projection onto the second factor induces a homotopy equivalence $EG\times_G S^3\simeq S^3/G$. Under this equivalence, the inclusion of a fiber of the unit sphere bundle over $BG$ corresponds to the quotient map $S^3\rightarrow S^3/G$.

Since this quotient map has degree $|G|$, integration over the fiber sends the orientation class of $S^3/G$ to $|G|$. Thus, the Gysin sequence gives an exact sequence
\[
  0\rightarrow H^3(BG,\mathbb Z)
  \rightarrow \mathbb Z\xrightarrow{\ \times |G|\ }\mathbb Z
  \xrightarrow{\ \smile c_2(V)\ } H^4(BG,\mathbb Z)
  \rightarrow 0.
\]
In particular, $H^3(BG,\mathbb Z)=0$ and $c_2(V)$ generates $H^4(BG,\mathbb Z)\cong\mathbb Z/|G|$. For $i>0$, both $H^{i+3}(S^3/G,\mathbb Z)$ and $H^{i+4}(S^3/G,\mathbb Z)$ vanish by dimension, so multiplication by $c_2(V)$ is an isomorphism in degree $i$.

Since $G$ is finite, $H^1(BG,\mathbb Z)=0$. Together with the vanishing of $H^3(BG,\mathbb Z)$, periodicity gives the vanishing in all odd degrees. Finally, by the Gysin sequence and Poincar\'e duality,
\begin{align*}
  H^2(BG,\mathbb Z)&\cong H^2(S^3/G,\mathbb Z)\\
  &\cong H_1(S^3/G,\mathbb Z)\\
  &\cong G^{\mathrm{ab}}.\qedhere
\end{align*}
\end{proof}

\begin{proposition}
\label{prop:hodge-even-primary-order}
Let $g\geq2$ be even and let $f:\mathscr Y\rightarrow\mathscr A_{g,\overline{\mathbb F}_3}$ be the classifying morphism of the abelian scheme in \Cref{lem:hodge-quaternion-central-restriction}. For every $m\geq1$,
\[
  \ord\bigl(f^*(\lambda_g^m)\bigr)
  =2^{3+v_2(g)}
\]
in $H^{2gm}_{\textup{\'{e}t}}(\mathscr Y,\mathbb Z/|G|(gm))$.
\end{proposition}

\begin{proof}
Choose compatible roots of unity in $\overline{\mathbb F}_3$ to identify the Tate twists. The \'etale cohomology of $\mathscr B G$ with $\mathbb Z/|G|$ coefficients is the group cohomology of $G$. Lifting the primitive root in \eqref{eq:hodge-quaternion-representation} to characteristic $0$ identifies $c_2(\rho)$ with the reduction of the second Chern class of the complex representation given by the same matrices.

Since the complex representation is faithful and has determinant $1$, $G$ acts freely away from the origin. By \Cref{lem:free-plane-cohomology}, its second Chern class generates $H^4(BG,\mathbb Z)\cong\mathbb Z/|G|$ and induces $4$-periodicity in positive degrees. Moreover, the integral cohomology of $BG$ vanishes in odd degrees. Hence, by \eqref{eq:hodge-coefficient-sequence}, reduction modulo $|G|$ gives
\[
  H^{2i}(BG,\mathbb Z)/|G|\xrightarrow{\ \sim\ }H^{2i}(G,\mathbb Z/|G|).
\]
In particular, $c_2(\rho)^j$ generates $H^{4j}(G,\mathbb Z/|G|)\cong\mathbb Z/|G|$ for every $j\geq1$.

Let $u=c_1(\mathcal O_{\mathscr Y}(-1))$. Since $g$ is even, the projective-bundle theorem gives
\begin{equation}
  \label{eq:hodge-quaternion-projective-bundle}
  H^{2gm}_{\textup{\'{e}t}}(\mathscr Y,\mathbb Z/|G|)
  =(\mathbb Z/|G|)\,c_2(\rho)^{gm/2}
  \oplus uH^{2gm-2}(G,\mathbb Z/|G|).
\end{equation}
Every class in $H^2(G,\mathbb Z)$ is the first Chern class of a character. Since $z$ maps to the identity in the abelianization of $G$, every such class restricts to $0$ on $\langle z\rangle$. By periodicity, the same holds in degree $2gm-2\equiv2\pmod4$, so the second summand restricts to $0$ on $\mathscr B\langle z\rangle$.

Let $x$ be the first Chern class of the sign representation of $\langle z\rangle$. Since $\rho(z)=-I_2$, $c_2(\rho)$ restricts to $x^2$. By \Cref{lem:hodge-quaternion-central-restriction}, $c_g(f^*\mathbb E_g)^m$ restricts to $x^{gm}$, the nonzero element of $H^{2gm}(\langle z\rangle,\mathbb Z/|G|)$. Thus its coefficient of $c_2(\rho)^{gm/2}$ in \eqref{eq:hodge-quaternion-projective-bundle} is odd. Since $|G|$ is a power of $2$, $f^*(\lambda_g^m)$ has order $|G|=2^{3+v_2(g)}$.
\end{proof}

\subsection{The prime \texorpdfstring{$2$}{2} in odd genus}

When $g$ is odd, we have $3+v_2(g)=3$, and so we only need to show that the order of $\lambda_g^m$ is divisible by $8$, which we achieve by showing that the order of $\lambda_g^m$ is $8$ in cohomology modulo $8$.

Since $[-1]$ acts by $-1$ on $\det\mathbb E_g$, we can realize $\mathscr A_g$ as a root gerbe over its rigidification. We will express $\lambda_g^m$ as a monic polynomial in $c_1(\det\mathbb E_g)$ and apply the Gysin sequence.

Let $\mathscr X$ be an algebraic stack over a field of characteristic different from $2$, with a central $\mu_2$ in its stabilizers. The process of \textit{rigidification} replaces the stabilizers of $\mathscr X$ with their quotients by $\mu_2$ and gives a $\mu_2$-gerbe $q:\mathscr X\rightarrow\mathscr X\rigidify\mu_2$ \cite[Theorem~5.1.5]{AbramovichCortiVistoli2003}.

For a line bundle $\mathcal L$ on $X$, the \textit{root gerbe} $\sqrt[2]{\mathcal L/X}$ parametrizes square roots of $\mathcal L$. Forgetting the line bundle gives a $\mu_2$-gerbe $\sqrt[2]{\mathcal L/X}\rightarrow X$, and the root gerbe has a universal line bundle $\mathcal M$, on which $\mu_2$ acts nontrivially. Conversely, suppose $q:\mathscr X\rightarrow X$ is a $\mu_2$-gerbe with a line bundle $\mathcal M$ on which $\mu_2$ acts nontrivially. An isomorphism $\mathcal M^{\otimes2}\cong q^*\mathcal L$ then yields an isomorphism $\mathscr X\xrightarrow{[\mathcal M]}\sqrt[2]{\mathcal L/X}$.

We give another useful description of root gerbes. If $\mathcal T$ is the universal line bundle on $\mathscr B\mathbb G_m$, the root gerbe is also the complement of the zero section in $\mathcal L\boxtimes\mathcal T^{-2}$ over $X\times\mathscr B\mathbb G_m$, and under this identification $\mathcal T$ pulls back to the universal $\mathcal M$.

\begin{proposition}
\label{prop:hodge-odd-dimensional-order}
Let $g\geq3$ be odd and let $m\geq1$. The image of $\lambda_g^m$ has order $8$ in $H^{2gm}(\mathscr A_{g,\mathbb C}^{\mathrm{an}},\mathbb Z/8)$.
\end{proposition}

\begin{proof}
We work over $\mathbb C$ and rigidify the subgroup generated by $[-1]$, yielding the $\mu_2$-gerbe
\[
  q:\mathscr A_{g,\mathbb C}\rightarrow\mathscr X=\mathscr A_{g,\mathbb C}
  \rigidify\{\pm1\}.
\]
The automorphism $[-1]$ acts on $\mathcal M=\det\mathbb E_g$ by $(-1)^g=-1$. Thus $\mathcal M^{\otimes2}$ descends to a line bundle $\mathcal L$ on $\mathscr X$. The isomorphism $\mathcal M^{\otimes2}\simeq q^*\mathcal L$ gives an equivalence
\[
  \mathscr A_{g,\mathbb C}\cong\sqrt[2]{\mathcal L/\mathscr X}.
\]

The automorphism $[-1]$ acts trivially on $\mathbb E_g\otimes\mathcal M^{-1}$, so this bundle descends to a rank-$g$ bundle $\mathcal V$ on $\mathscr X$. Let $t=c_1(\mathcal M)$. The identity $\mathbb E_g\cong q^*\mathcal V\otimes \mathcal M$ and the splitting principle give
\begin{equation}
  \label{eq:hodge-monic-polynomial}
  \lambda_g=t^g+q^*c_1(\mathcal V)t^{g-1}+\cdots+q^*c_g(\mathcal V).
\end{equation}

\cite[\S1.2]{FGV22} says
\[
  \mathscr A_{g,\mathbb C}^{\mathrm{an}}\cong[\mathfrak H_g/\Sp_{2g}(\mathbb Z)].
\]
Since the central subgroup $\{\pm I\}$ acts trivially on $\mathfrak H_g$, rigidification by this subgroup gives
\[
  \mathscr X^{\mathrm{an}}
  \cong[\mathfrak H_g/\PSp_{2g}(\mathbb Z)].
\]
Siegel upper half space $\mathfrak H_g$ is contractible, so this quotient stack has homotopy type $B\PSp_{2g}(\mathbb Z)$. The mapping class group is perfect for $g\geq3$ \cite[Theorem~1]{Powell1978} and surjects onto $\Sp_{2g}(\mathbb Z)$, so its quotient $\PSp_{2g}(\mathbb Z)$ is perfect. In particular, $\mathscr X^{\mathrm{an}}$ is connected and $H_1(\mathscr X^{\mathrm{an}},\mathbb Z)=0$.

Choose an elliptic curve $E/\mathbb C$ with $j(E)=1728$ and let $\mu_4$ act diagonally on $E^g$. The square of a generator of $\mu_4$ acts as $[-1]$, so the induced morphism $\mathscr B\mu_4\rightarrow\mathscr A_{g,\mathbb C}$ rigidifies to $\mathscr B\mu_2\rightarrow \mathscr X$. On $\mathcal M=\det\mathbb E_g$, the generator acts by a primitive fourth root raised to the odd power $g$. Consequently, $\mathcal L$ restricts to the line bundle $\mathcal L_{\operatorname{sgn}}$ associated with the sign representation of $\mu_2$. Since $c_1(\mathcal L_{\operatorname{sgn}})^2\neq 0$ in $H^4(\mathscr B\mu_2,\mathbb Z/2)$, we have
\begin{equation}
  \label{eq:L-squared-nonvanishing}
  c_1(\mathcal L)^2\neq0\text{ in }H^4(\mathscr X^{\mathrm{an}},\mathbb Z/2).
\end{equation}

Using the description of the root gerbe above, we may identify $\mathscr A_{g,\mathbb C}$ with the complement of the zero section in $\mathcal L\boxtimes\mathcal T^{-2}$. Let $\pi: \mathscr A_{g,\mathbb C}\rightarrow \mathscr X\times\mathscr B\mathbb G_m$ be $q$ on the first component and the morphism corresponding to $\mathcal M$ on the second, so that $\pi^*\mathcal T=\mathcal M$. Abusing notation, we also write $\pi^*t=t$. The product has Betti cohomology
\[
  H^\bullet((\mathscr X\times\mathscr B\mathbb G_m)^{\mathrm{an}},\mathbb Z/8)
  =H^\bullet(\mathscr X^{\mathrm{an}},\mathbb Z/8)[t].
\]
Using \eqref{eq:hodge-monic-polynomial}, the class $\lambda_g^m$ is the pullback of some polynomial of the form
\[
  P(t)=t^d+a_1t^{d-1}+\cdots+a_d,
  \qquad d=gm,\quad a_i\in H^{2i}(\mathscr X^{\mathrm{an}},\mathbb Z/8).
\]
If $4\lambda_g^m$ vanished, then $4P(t)$ would lie in the kernel of $\pi^*$. By exactness of \eqref{eq:hodge-gysin-sequence}, this kernel is the ideal generated by $c_1(\mathcal L)-2t$. Thus we could write
\[
  4P(t)=(c_1(\mathcal L)-2t)Q(t),\qquad
  Q(t)=q_0t^{d-1}+q_1t^{d-2}+\cdots,
\]
where $q_i\in H^{2i}(\mathscr X^{\mathrm{an}},\mathbb Z/8)$. Since $d=gm\geq3$, comparison of the $3$ highest coefficients gives
\begin{equation}
  \label{eq:hodge-gerbe-coefficients}
  \begin{aligned}
    -2q_0&=4,\\
    c_1(\mathcal L)q_0-2q_1&=4a_1,\\
    c_1(\mathcal L)q_1-2q_2&=4a_2.
  \end{aligned}
\end{equation}
Since $H^0(\mathscr X^{\mathrm{an}},\mathbb Z/8)=\mathbb Z/8$, the first equation gives $q_0=-2+4e$ for some $e\in\mathbb Z/2$. The second equation then gives
\[
  q_1=(-1+2e)c_1(\mathcal L)-2a_1+\tau,
  \qquad 2\tau=0.
\]

The vanishing of $H_1(\mathscr X^{\mathrm{an}},\mathbb Z)$ and the universal coefficient theorem \cite[Theorem~3.2]{Hatcher2002} give a natural identification
\[
  H^2(\mathscr X^{\mathrm{an}},\mathbb Z/8)
  =\Hom(H_2(\mathscr X^{\mathrm{an}},\mathbb Z),\mathbb Z/8).
\]
A homomorphism annihilated by $2$ takes values in $\{0,4\}$, which reduce to $0$ in $\mathbb Z/2$. Thus $q_1$ and $c_1(\mathcal L)$ have the same reduction modulo $2$.

Hence viewing the third equation of \eqref{eq:hodge-gerbe-coefficients} modulo $2$ forces $c_1(\mathcal L)^2=0$, which contradicts \eqref{eq:L-squared-nonvanishing}. Thus $4\lambda_g^m\ne0$ in $H^{2gm}(\mathscr A_{g,\mathbb C}^{\mathrm{an}},\mathbb Z/8)$, and so $\lambda_g^m$ has order $8$.
\end{proof}

\subsection{The order in Chow and Betti cohomology}

\begin{proof}[Proof of \Cref{thm:hodge-order-away-from-characteristic}]
When $\ell$ is odd we apply \Cref{prop:cyclic-hodge-order}, and for $\ell=2$ we apply \Cref{prop:hodge-even-primary-order} when $g$ is even and \Cref{prop:hodge-odd-dimensional-order} when $g$ is odd. In any case, $\lambda_g^m$ has order $q$ in cohomology with $\mathbb Z/q$ coefficients over $\mathbb C$ or $\overline{\mathbb F}_3$. These cohomology groups are annihilated by $q$, so a pullback of order $q$ forces $\lambda_g^m$ to have order $q$. Since \Cref{lem:hodge-finite-coefficient-comparison} shows that relations among Hodge classes are independent of the (algebraically closed) base field, we see that $\lambda_g^m$ also has order $q$ over $\bar k$ in cohomology with $\mathbb Z/q$ coefficients.

Then the cycle map from \eqref{eq:hodge-cycle-map} gives order $q$ in $\CH^{gm}(\mathscr A_{g,k})/q$, and so the order in $\CH^{gm}(\mathscr A_{g,k})$ is divisible by $q$. Since $n_g\lambda_g^m=0$ by \Cref{cor:universal-upper}, and $q=\ell^{v_\ell(n_g)}$, we conclude that the $\ell$-primary component of the order of $\lambda_g^m$ is $q$.
\end{proof}

\begin{corollary}
\label{cor:hodge-order-consequences}
Let $g\geq2$, $m\geq1$, and $k$ a characteristic 0 field. Then the class $\lambda_g^m$ has
order $n_g$ in $\CH^{gm}(\mathscr A_{g,k})$ and after reducing mod $n_g$. The same holds
in integral Betti cohomology over $\mathbb C$.
\end{corollary}

\begin{proof}
By \Cref{thm:hodge-order-away-from-characteristic} and the Chinese remainder theorem, $\lambda_g^m$ has order $n_g$ in Chow modulo $n_g$. Over $\mathbb C$, the same argument gives order $n_g$ in Betti cohomology with $\mathbb Z/n_g$ coefficients by the Betti--\'etale isomorphism. Since $n_g\lambda_g^m=0$ in integral Chow by \Cref{cor:universal-upper}, and hence also in integral Betti cohomology by the cycle class map, both orders must be $n_g$.
\end{proof}

\section{The order of $\lambda_g$ at the characteristic in $\mathscr A_g$}

Let $k$ be a field of characteristic $p>0$. By \Cref{prop:frobenius-powers} and \Cref{thm:hodge-order-away-from-characteristic}, we only need to determine the $p$-primary order of $\lambda_g$.

\begin{proposition}
\label{prop:characteristic-primary}
For $p\mid n_g$, there is an additive homomorphism
\[
  \CH^g(\mathscr A_{g,k})\rightarrow\mathbb Z/q,
  \qquad
  q=\begin{cases}
    p^{1+v_p(g)},&p>2,\\
    2^{2+v_2(g)},&p=2,
  \end{cases}
\]
sending $\lambda_g$ to a unit.
\end{proposition}

Together with the upper bounds we've already proved, this will determine its $p$-primary
order.

\subsection{Weierstrass families}

We recall some standard facts about Weierstrass families \cite{Liu2022}. Let
\[
  (d,h,b)=
  \begin{cases}
    (p,(p-1)/2,1),&p>2,\\
    (3,1,2),&p=2.
  \end{cases}
\]
Note that $d=2h+1$. For odd $p$, the condition $p\mid n_g$ gives $p-1\mid 2g$, so in either case $h\mid g$. Set $r=g/h$. Since $p\nmid h$, we have $v_p(r)=v_p(g)$, which
means the integer $q$ from \Cref{prop:characteristic-primary} is $p^{b+v_p(r)}$.

\begin{definition}
Let $W$ be the representation of $\mathbb G_m$ parametrizing
\[
  \begin{split}
    P(x)&=x^d+a_2x^{d-1}+a_4x^{d-2}+\dots+a_{2d},\\
    Q(x)&=b_1x^h+b_3x^{h-1}+\dots+b_d,
  \end{split}
\]
where the subscripts denote the weights of the $\mathbb G_m$ action. Under the $\mathbb G_m$ action $x\mapsto s^2x$, $P(x)$ has weight $2d$ and $Q(x)$ has weight $d$. Therefore the family
\begin{equation}
  \label{eq:uniform-double-cover}
  y^2+Q(x)y=P(x)
\end{equation}
is compatible with the action $(x,y)\mapsto(s^2x,s^dy)$.
\end{definition}

Its chart at infinity, with $u=x^{-1}$ and $w=yu^{h+1}$, is
\[
  w^2+u^{h+1}Q(u^{-1})w=u^{2h+2}P(u^{-1}).
\]
The unique point over $u=0$ is $w=0$, where the derivative with respect to $u$ of the
equation is $-1$. Thus infinity is smooth over every base.

Let $C'\rightarrow W$ be the universal curve. The two charts we just constructed give a
finite flat double cover $\nu:C'\rightarrow\mathbb P_W^1$ with
$\nu_*\mathcal O_{C'}=\mathcal O_{\mathbb P^{1}}\oplus\mathcal O_{\mathbb P^1}(-h-1)$,
of arithmetic genus $h$.
Let $U\subseteq W$ be the locus where the fibers are smooth, let $D=W\setminus U$, and
let $C$ be the restriction of $C'$ to $U$. Let $J$ be the relative Jacobian of this
family. Then $[J/\mathbb G_m]\rightarrow[U/\mathbb G_m]$ is a principally polarized family.

\begin{lemma}
\label{lem:characteristic-hodge}
Let $t$ be the first Chern class of the standard character of $\mathbb G_m$. The Hodge bundle extends to a $\mathbb G_m$-equivariant vector bundle on $W$, and its top Chern class is
\begin{equation}
  \label{eq:weierstrass-top-hodge}
  \lambda_h=\eta_h t^h,\qquad
  \eta_h=\prod_{j=1}^h(d-2j).
\end{equation}
\end{lemma}

\begin{proof}
Adjunction gives that the Hodge bundle of $C/U$ is free with basis
\[
  \frac{x^{j-1}dx}{2y+Q(x)},\qquad 1\leq j\leq h.
\]
Their weights under the $\mathbb G_m$ action are $d-2j$. The corresponding sum of characters defines an equivariant bundle on $W$ restricting to the Hodge bundle on $U$.
\end{proof}

Each of the weights $d-2j$ is prime to $p$, so $\eta_h$ is a unit in $\mathbb Z_{(p)}$. To determine the $p$-primary order of $\lambda_h$ on $[U/\mathbb G_m]$, we are therefore led to study the kernel of the restriction map
\[
  \CH^\bullet([W/\mathbb G_m])_{(p)}=\mathbb Z_{(p)}[t]
  \rightarrow \CH^\bullet([U/\mathbb G_m])_{(p)}.
\]
By localization, this kernel is generated by classes of cycles supported on the discriminant $D$. We begin by marking a singular point.

\begin{definition}
Let $Z\subseteq W\times\mathbb A^2$ be the incidence subscheme parametrizing curves in the family \eqref{eq:uniform-double-cover} with a marked singular point.
\end{definition}

\begin{lemma}
The scheme $Z$ is a representation of $\mathbb G_m$, and the projection $\phi:Z\rightarrow W$ is finite with image $D$. We have the following pushforward
\begin{equation}
  \label{eq:uniform-incidence}
  \phi_*1
  =\frac{(2d-2)(2d)d}{2\cdot d}\,t
  =2d(d-1)t.
\end{equation}
Note that $v_p(2d(d-1))=1$ when $p$ is odd and $v_p(2d(d-1))=2$ when $p=2$.
\end{lemma}

\begin{proof}
Consider a singular $F=y^2+Qy-P$. Since it is singular, we have $F(x,y)=F_x(x,y)=F_y(x,y)=0$. In order, we can solve these equations to eliminate $a_{2d}$, $a_{2d-2}$, and $b_d$. Therefore $Z$ is parametrized by $x,y$ and the same variables as $W$, except for $a_{2d}, a_{2d-2}$, and $b_d$, and hence is a representation of $\mathbb G_m$ with weights
\[
  (2,4,\ldots,2d-4),\qquad(1,3,\ldots,d-2),\qquad(2,d).
\]

Each geometric fiber of $C'$ is reduced: a repeated irreducible factor of $y^2+Q(x)y-P(x)$ would force it to be a square, which contradicts the fact that the degree of $P$ is odd. Since each geometric fiber is a reduced curve, it has only finitely many singular points. Hence projection $\phi:Z\rightarrow W$ has finite geometric fibers and, being proper, is finite. Its image $D$ is a divisor because $\dim Z=\dim W-1$.

Let $e(Z)$ and $e(W)$ denote the equivariant top Chern classes of the representations $Z$ and $W$. We list their weights again for convenience:
\[
  \begin{aligned}
    W &: \quad (2,4,\ldots,2d),\quad (1,3,\ldots,d),\\
    Z &: \quad (2,4,\ldots,2d-4),\quad
    (1,3,\ldots,d-2),\quad (2,d).
  \end{aligned}
\]
Since $\phi$ maps the origin of $Z$ identically onto the origin of $W$, the projection formula gives
\[
  e(Z)\,\phi_*1=\phi_*(e(Z))=\phi_*[0_{Z}]=[0_{W}]=e(W),
\]
and so $\phi_*1=\frac{e(W)}{e(Z)}$. Each equivariant top Chern class is the product of the weights times $t^{\dim}$, where $\dim$ is the dimension of the representation, and so the claimed formula follows from cancelling the denominator.
\end{proof}

Since the image of $\phi$ is contained in $D$, \eqref{eq:uniform-incidence} gives
\[
  2d(d-1)t=0\qquad\text{in }\CH^1([U/\mathbb G_m]).
\]
Since $v_p(2d(d-1))=b$, localizing at $p$ gives $p^bt=0$.
Hence, by \eqref{eq:weierstrass-top-hodge},
\[
  p^b\lambda_h=p^b\eta_ht^h=0
  \qquad\text{in }\CH^h([U/\mathbb G_m])_{(p)}.
\]

\subsection{Products of Jacobians and cyclic permutations}

Let $T=\mathbb G_m^r$. Note that $\CH([W^r/T])_{(p)}=\mathbb Z_{(p)}[t_1,\ldots,t_r]$. Over $[U^r/T]$, the top Hodge class of $J^r$ is the product of the classes $\eta_h t_i^h$, each of which is annihilated by $p^b$ after localizing at $p$. Since we are trying
to show the order is $p^{b+v_p(r)}$, we are still missing a factor of $p^{v_p(r)}$.

Consider an integral subvariety of $[W^r/T]$ whose general point parametrizes a tuple
of curves with exactly $1$ singular member. If we translate it by the cyclic group
permuting the factors, each translate is distinct. This suggests taking the quotient
by this cyclic subgroup.

Let $H=T\rtimes C_r$ and $\mathscr Y=[U^r/H]$, where $C_r$ cycles the $r$ factors. The product $J^r$ is equivariant under this action and descends to a principally polarized abelian scheme of dimension $hr=g$ over $\mathscr Y$, giving
\begin{equation}
  \label{eq:F-definition}
  F:\mathscr Y\rightarrow\mathscr A_{g,k}.
\end{equation}
Since the Hodge bundle on each component extends to all of $W$, the Hodge bundle on $\mathscr Y$ extends to $[W^r/H]$. Restricting to $T$, its top Chern class is
\begin{equation}
  \label{eq:producthodge}
  \eta_h^r t_1^h\cdots t_r^h
\end{equation}
by \Cref{lem:characteristic-hodge}.

Since $\eta_h^r$ is a unit modulo $q$, this leads us to the following definition.

\begin{definition}
Define
\[
  \Lambda:\CH^g([W^r/H])_{(p)}\rightarrow\mathbb Z/q
\]
by restricting to $\CH^g([W^r/T])_{(p)}$ then taking the coefficient of $t_1^h\cdots t_r^h$ mod $q$.
\end{definition}

It remains to show that $\Lambda$ descends to the open substack $\mathscr Y$.

\subsection{Descent to the smooth locus}

By excision, we must show that $\Lambda$ vanishes on cycles supported over $W^r\setminus U^r$.

\begin{lemma}
\label{lem:characteristic-exceptional}
There is an invariant closed locus $E\subseteq D$ with
\[
  e:=\codim(E,W)>h,
\]
such that every fiber of $\phi$ over $D\setminus E$, over any extension field of $k$, has length prime to $p$.
\end{lemma}

\begin{proof}
For odd $p$, the change of variables $f=P+Q^2/4$ replaces \eqref{eq:uniform-double-cover} by $(y+Q/2)^2=f(x)$ and identifies $W$ with the affine space parametrizing monic degree-$p$ polynomials $f$ and the coefficients of $Q$. Take $E=\{f'=0\}$. The terms in $f$ which must be trivial in order for $f'$ to vanish are precisely $x,x^2,\ldots,x^{p-1}$. Hence $E$ is the bundle where these coordinates vanish and is codimension $p-1=2h>h$. It parametrizes singular curves and thus lies in $D$: geometrically, $f=x^p+\gamma$ has a multiple root. At a $K$-point of $D\setminus E$, the singular-point scheme is exactly
\[
  \Spec K[x]/(f,f'),
  \qquad
  \delta=\dim_K K[x]/(f,f')=\deg\gcd(f,f').
\]
Since $f$ is monic of degree $p$, its derivative has degree at most $p-2$. Consequently $1\le\delta\le p-2$, and so $p\nmid\delta$.

For $p=2$, the family is
\[
  y^2+(b_1x+b_3)y=x^3+a_2x^2+a_4x+a_6.
\]
Take $E=\{b_1=b_3=0\}$, a linear subspace of codimension $2>h=1$. Every curve parametrized by $E$ is singular and thus $E\subseteq D$, since (geometrically) $x^2+a_4=0$ has a root and $y^2=P(x)$ then has a solution. Outside $E$, a singular point forces $b_1\ne0$, and its equations include
\[
  b_1x+b_3=0,\qquad b_1y+x^2+a_4=0,
\]
which we can solve for $x$ and $y$. At a point of $D\setminus E$ the remaining equation
is satisfied, so the singular-point scheme is a reduced rational point, of length $1$.
\end{proof}

When needed, we can work in an equivariant approximation so that we may assume the Chow
rings of our spaces are generated by integral subvarieties.

\begin{lemma}
\label{lem:characteristic-boundary-divisibility}
Let $C$ be an integral codimension-$g$ subvariety in $[W^r/T]$ supported over $W^r\setminus U^r$, and let $I$ be the set of indices $i$ for which the $i$th coordinate of $C$ lies in $D$. Let $k=|I|$.

Then the coefficient of $t_1^h\cdots t_r^h$ in $[C]$ is divisible by $p^{bk}$.
\end{lemma}

\begin{proof}
Let $E_i$ be the locus where the $i$th coordinate lies in $E$:
$E_i=W^{i-1}\times E\times W^{r-i}$. If $C$ is contained in $[E_i/T]$, then $[C]$ is
divisible by $t_i^e$. Indeed $[E_i/T]\subseteq[W^r/T]$ is a subbundle, and so homotopy
invariance says we may express $[C]$ in terms of the $t_j$. Pushing forward multiplies by
the top Chern class of the normal bundle, which is an integer multiple of $t_i^e$. But
$e>h$, which means that the fundamental class of $C$ cannot contain a $t_1^h\cdots t_r^h$
term.

So we may assume that $C$ is not contained in any $[E_i/T]$. Now, over the generic point of $C$, every coordinate indexed by $I$ lies in $D\setminus E$. The finite map
\[
  \phi_I:\left[\left(Z^I\times W^{I^c}\right)/T\right]\rightarrow[W^r/T]
\]
has generic fiber over $C$ of length $\delta=\prod_{i\in I}\delta_i$, which is prime to $p$ by \Cref{lem:characteristic-exceptional}. Let $\widetilde C$ be the scheme-theoretic closure of this generic fiber. Then $(\phi_I)_*[\widetilde C]=\delta\cdot[C]$.
We take the product of the pushforwards from \eqref{eq:uniform-incidence}, then apply the
projection formula, to obtain
\[
  \delta\cdot[C]=(\phi_I)_*[\widetilde C]=(2d(d-1))^k\left(\prod_{i\in I}t_i\right)R(t_1,\ldots,t_r)
\]
for some polynomial $R\in\mathbb Z_{(p)}[t_1,\ldots,t_r]$. Because $\delta$ is a unit in
$\mathbb Z_{(p)}$ and $v_p(2d(d-1))=b$, the coefficient of $[C]$ which we are after is
divisible by $p^{bk}$, as claimed.
\end{proof}

We now combine this divisibility with the size of the orbit of each component.

\begin{lemma}
The homomorphism $\Lambda$ descends to $\CH^g(\mathscr Y)_{(p)}$.
\end{lemma}

\begin{proof}
It suffices to show that $\Lambda$ kills every integral codimension-$g$ subvariety $V$ in (an equivariant approximation of) $[W^r/H]$ supported over $W^r\setminus U^r$.

The map $\pi:[W^r/T]\rightarrow[W^r/H]$ is a $C_r$-torsor. The inverse image $\pi^{-1}(V)$ is reduced, and its irreducible components form a single $C_r$-orbit. Let $m$ be the number of components. The fundamental class of each component has the same coefficient of $t_1^h\cdots t_r^h$ since they are permuted by $C_r$, which preserves $t_1^h\cdots t_r^h$. Choose one component, $C$, and let $I$ and $k$ be as in \Cref{lem:characteristic-boundary-divisibility}. The stabilizer of $C$ has order $r/m$ and acts freely on $I$. Hence
\[
  \frac rm\mid k,\qquad\text{and therefore}\qquad r\mid mk.
\]

By \Cref{lem:characteristic-boundary-divisibility}, the coefficient of $t_1^h\cdots t_r^h$ in $[C]$ is divisible by $p^{bk}$.

Pullback along $\pi$ sums up the $m$ components, each with multiplicity $1$. Therefore the valuation of the $t_1^h\cdots t_r^h$ coefficient of $\pi^*[V]$ is at least
\[
  v_p(mp^{bk})=v_p(m)+bk\geq v_p(r)-v_p(k)+bk\geq v_p(r)+b=v_p(q),
\]
where the first inequality is since $\frac rm$ divides $k$ and the second is since $v_p(k)\leq k-1$ and $b\geq 1$. Therefore this coefficient vanishes modulo $q=p^{v_p(r)+b}$, and so $\Lambda$ kills every boundary cycle and thus descends to $\CH^g(\mathscr Y)_{(p)}\xrightarrow{\Lambda}\mathbb Z/q$.
\end{proof}

\begin{proof}[Proof of \Cref{prop:characteristic-primary}]
If $F:\mathscr Y\rightarrow\mathscr A_{g,k}$ is as in \eqref{eq:F-definition}, then
\[
  \CH^g(\mathscr A_{g,k})
  \xrightarrow{F^*}
  \CH^g(\mathscr Y)
  \rightarrow
  \CH^g(\mathscr Y)_{(p)}
  \xrightarrow{\Lambda}
  \mathbb Z/q
\]
takes $\lambda_g$ to $\eta_h^r$, a unit modulo $q$, by \eqref{eq:producthodge}.
\end{proof}

We are now ready to compute the order of powers of the Hodge and de Rham classes.

\begin{proof}[Proof of \Cref{thm:main}]
The upper bounds in the table follow from \Cref{cor:universal-upper,cor:characteristic-two-upper,prop:frobenius-powers}. In characteristic $0$, the Chow and cohomology results are \Cref{cor:hodge-order-consequences}. Over $\mathbb Z$, pullback to $\mathbb C$ establishes $n_g$ as a lower bound, which matches the upper bound in \Cref{cor:universal-upper}, hence showing the order is $n_g$ over $\mathbb Z$.

Now let $k$ have characteristic $p>0$, and let $N$ be the entry of the table in \Cref{thm:main} corresponding to $k$ and $m$.
For every prime $\ell\mid N$ different from $p$, \Cref{thm:hodge-order-away-from-characteristic} gives order $\ell^{v_\ell(N)}$ for the image of $\lambda_g^m$ modulo $\ell^{v_\ell(N)}$. When $m=1$ and $p\mid N$, \Cref{prop:characteristic-primary} gives the $p$-primary bound, also modulo $p^{v_p(N)}$, since the homomorphism constructed in the proof takes $\lambda_g$ to a unit in $\mathbb Z/p^{v_p(N)}$. For $m\geq2$, the integer $N$ is prime to $p$, so the prime-to-$p$ result from \Cref{thm:hodge-order-away-from-characteristic} is sufficient. Hence the order is $N$ modulo $N$. By \Cref{cor:universal-upper,cor:characteristic-two-upper,prop:frobenius-powers}, $N$ is also an upper bound for the order in $\CH^{gm}(\mathscr A_{g,k})$, and so the order must be $N$.

The direct-summand statements are due to the following fact about abelian groups. Let $M$ be an abelian group and $x\in M$ an element annihilated by $N$ whose image $\bar x$ in $M/NM$ has order $N$. The homomorphism
\[
  \langle\bar x\rangle\rightarrow\mathbb Q/\mathbb Z,\qquad
  \bar x\longmapsto 1/N+\mathbb Z,
\]
extends to $M/NM$ because $\mathbb Q/\mathbb Z$ is injective. Its image lies in $(\mathbb Q/\mathbb Z)[N]\cong\mathbb Z/N$, so composing with $M\rightarrow M/NM$ gives a homomorphism $M\rightarrow\mathbb Z/N$ taking $x$ to $1$. This splits the inclusion $\langle x\rangle\subseteq M$.
\end{proof}

Recall that $\mathcal H_g=\mathcal H^1_{\mathrm{dR}}(\mathscr X_g/\mathscr A_{g,\mathbb C})$ denotes the de Rham bundle.

\begin{proof}[Proof of \Cref{cor:de-rham}]
By \cite[Theorem~4.4]{EkedahlVanDerGeer2004}, the order of $c_{2i}(\mathcal H_g)$ is either $n_i/2$ or $n_i$. For $h<g$, taking the product with a fixed principally polarized abelian variety of dimension $g-h$ gives a map $\mathscr A_{h,\mathbb C}\rightarrow\mathscr A_{g,\mathbb C}$ under which $\mathcal H_g$ pulls back to the sum of $\mathcal H_h$ and a trivial bundle. It therefore suffices to prove the result in genus $i$ for $i\geq2$, and in genus $2$ for $i=1$.

For $i\geq2$, the Hodge filtration gives
\[
  0\rightarrow\mathbb E_i
  \rightarrow\mathcal H_i
  \rightarrow\mathbb E_i^\vee
  \rightarrow0,
\]
and so $c_{2i}(\mathcal H_i)=(-1)^i\lambda_i^2$. This has order $n_i$ by \Cref{thm:main}.

For $i=1$, it remains to distinguish the two possible orders, $12$ and $24$, for $c_2(\mathcal H_2)=2\lambda_2-\lambda_1^2$. Consider the family of \Cref{prop:hodge-even-primary-order},
\[
  f: \mathscr Y=[\mathbb P(\rho)/Q_{16}]
  \rightarrow \mathscr A_{2,\overline{\mathbb F}_3}.
\]
We work in \'etale cohomology with $\mathbb Z/16$ coefficients, where the proposition gives $\ord(f^*\lambda_2)=16$. We claim that $4(f^*\lambda_1)^2=0$.

Write $f^*\det\mathbb E_2=\mathcal O(d)\otimes\chi$, where $\chi$ is a character of $Q_{16}$. The central involution acts by $-1$ on $f^*\mathbb E_2$, hence trivially on its determinant. It acts by $-1$ on $\mathcal O(1)$ and trivially on every character of $Q_{16}$, so $d$ is even. Also, $Q_{16}^{\mathrm{ab}}\cong(\mathbb Z/2)^2$, so $2c_1(\chi)=0$. Thus, writing $u=c_1(\mathcal O(1))$, we have
\[
  \begin{aligned}
    4(f^*\lambda_1)^2&=4(du+c_1(\chi))^2=4d^2u^2=0,\\
    4f^*(2\lambda_2-\lambda_1^2)&=8f^*\lambda_2\ne0.
  \end{aligned}
\]
By \Cref{lem:hodge-finite-coefficient-comparison}, the reduction of $4c_2(\mathcal H_2)$ modulo $16$ is therefore nonzero in Betti cohomology over $\mathbb C$. If $c_2(\mathcal H_2)$ had order $12$, then $4c_2(\mathcal H_2)$ would be $0$ modulo $16$. Hence $c_2(\mathcal H_2)$ has order $24=n_1$, as desired.
\end{proof}

\section{The order of $\lambda_g^m$ in $\mathscr M_g$, $m\geq 2$}

Let $k$ be a field of characteristic $0$. We first consider a smooth projective family $\pi:C\rightarrow S$ of geometrically connected curves of genus $g\geq2$ over a smooth separated finite-type $k$-scheme $S$. Let $\mathbb E=\pi_*\Omega^1_{C/S}$ be the Hodge bundle and let $\lambda_i=c_i(\mathbb E)$. Our goal is to prove that
\[
  \frac{n_g}{2}\lambda_g^2=0\qquad\text{in }\CH^{2g}(S).
\]
Since $\mathcal H^0_{\mathrm{dR}}(C/S)$ and $\mathcal H^2_{\mathrm{dR}}(C/S)$ are trivial line bundles, the Hodge filtration on $\mathcal H^1_{\mathrm{dR}}(C/S)$ gives
\[
  -E_\pi=[\mathbb E]+[\mathbb E^\vee]-2[\mathcal O_S],
  \qquad c_{2g}(-E_\pi)=(-1)^g\lambda_g^2,
\]
where $E_\pi$ is the alternating sum of the relative de Rham cohomology bundles.

There is a natural advantage to working with the alternating sum. For an arbitrary smooth projective morphism $f:X\rightarrow S$, the class
\[
  E_f=\sum_{i\geq0}(-1)^i[\mathcal H^i_{\mathrm{dR}}(X/S)]
  \in K_0(S)
\]
is the image of the relative motivic Euler characteristic of $X$ over $S$ under the unit map to algebraic $K$-theory. This allows us to compare the Chern classes of $E_f$ with those arising from finite \'etale morphisms.

Indeed, suppose that $f:X\rightarrow S$ is finite \'etale of degree $d$. Then its relative de Rham cohomology is concentrated in degree $0$, so $E_f=[f_*\mathcal O_X]$. The bundle $f_*\mathcal O_X$ is associated to the permutation representation of the symmetric group $\Sigma_d$ on $k^d$. The orders of the Chern classes of such bundles have been studied by Fulton and MacPherson \cite{FultonMacPherson1987}. Combining their bounds over $\mathbb C$ with Totaro's comparison theorem for the Chow rings of symmetric groups \cite[\S13]{Totaro1999} gives
\[
  \frac{n_i}{2}c_{2i}(f_*\mathcal O_X)=0
  \qquad(i\geq1).
\]
It is therefore natural to ask which relations among the Chern classes of finite \'etale algebra bundles over $k$ hold for $E_f$ and $-E_f$ for a general smooth projective morphism $f$.

\begin{theorem}
\label{thm:derham-polynomial-relations}
Let $k$ be a field of characteristic $0$, and let $P\in\mathbb Z[c_1,c_2,\ldots]$ be homogeneous of weight $j>0$, where $c_i$ has weight $i$. The following are equivalent.
\begin{enumerate}[label=\textup{(\roman*)}]
\item For every finite \'etale morphism $p:Z\rightarrow S$ over a smooth quasi-projective $k$-scheme $S$, we have $P(p_*\mathcal O_Z)=0$ in $\CH^j(S)$.
\item For every smooth projective morphism $f:X\rightarrow S$ over a smooth separated finite-type $k$-scheme $S$, we have $P(E_f)=P(-E_f)=0$ in $\CH^j(S)$.
\end{enumerate}
\end{theorem}

Applying \Cref{thm:derham-polynomial-relations} to $P=(n_g/2)c_{2g}$ and the family of curves $\pi:C\rightarrow S$, we obtain the desired
\[
  0=\frac{n_g}{2}c_{2g}(-E_\pi)=(-1)^g\frac{n_g}{2}\lambda_g^2.
\]

\begin{remark}
\label{rem:betti-motivation}
The proof of \Cref{thm:derham-polynomial-relations} was motivated by the smooth index
theorem of Dwyer, Weiss, and Williams \cite[Corollary~8.12]{DWW}.
Let $p: X\rightarrow S$ be a smooth bundle of closed manifolds over a CW
complex $S$, and let $\mathcal V_i$ be the local system with fiber
$H_i(X_s,\mathbb F_5)$. Then the classifying map of
$\sum_i(-1)^i[\mathcal V_i]$ factors up to homotopy as
\[
  S\xrightarrow{\tau_p} QS^0\xrightarrow{u_5} K(\mathbb F_5),
\]
where $\tau_p$ is the parametrized Euler characteristic.
In the case of a smooth bundle of closed, connected,
oriented surfaces with orientation-preserving monodromy, the zeroth and
second homology are trivial rank-$1$ local systems, so the alternating
sum is $2-[\mathcal V_{1}]$.

The advantage of this factorization is that, by the
Barratt--Priddy--Quillen theorem \cite[Proposition~3.5]{Segal}, $QS^0$ is
the group completion of $\coprod_{d\geq0}B\Sigma_d$ under disjoint union.
Moreover, the restriction of $u_5$ to $B\Sigma_d$ classifies the permutation
representation of $\Sigma_d$ on $\mathbb F_5^d$.
For $i>0$, Evens and Kahn \cite[\S4, p.~319]{EvensKahn} prove that $2^{1+v_2(i)}c_i(\mathbb C^d)=0$ in cohomology with $\mathbb Z_{(2)}$-coefficients, where
$\mathbb C^d$ is the complex permutation representation. Although their result is stated
for $d$ a power of $2$, the general case follows by restricting along the inclusion
$\Sigma_d\hookrightarrow\Sigma_{2^a}$ fixing the remaining $2^a-d$ letters. For $i=2g$,
$2^{1+v_2(i)}=2^{2+v_2(g)}$, which is the $2$-primary part of $n_g/2$.
\end{remark}

It is natural to pursue an analogous argument in motivic homotopy theory. Indeed, as observed above, the motivic Gauss--Bonnet formula \cite[Theorem~4.6.1]{DegliseJinKhan2021} gives $E_f=u(\chi(X/S))$, where $\chi(X/S)$ is the relative motivic Euler characteristic of $X$ over $S$ and $u$ is induced by the unit map from the motivic sphere spectrum to algebraic $K$-theory. Moreover, there is a motivic analogue of the Barratt--Priddy--Quillen theorem in which the role of finite sets is played by finite syntomic schemes equipped with a framing \cite[Theorem~1.5]{BachmannEtAl2021}. Recall that a morphism is \textit{finite syntomic} if it is finite locally free and its fibers are local complete intersections. Such a morphism $p:Z\rightarrow S$ has degree $d$ if $p_*\mathcal O_Z$ has rank $d$. Under $u$, a framed finite syntomic morphism $p:Z\rightarrow S$ gives the class $[p_*\mathcal O_Z]$ \cite[\S5 and Proposition~6.2]{HoyoisEtAl2025}.

There is, however, a difficulty in applying this argument. The fibers of $p$ can be nonreduced, whereas the relations among the Chern classes of $p_*\mathcal O_Z$ are only assumed to hold when $p$ is \'etale. We are thus led to study the restriction map on Chow groups from the normally framed Hilbert scheme of points in affine space to its open subscheme parametrizing finite \'etale schemes. To that end, we begin the body of this section by reviewing a bit of background.

\subsection{Background: Normally framed Hilbert schemes and the motivic sphere}
\label{subsec:chow-motivic-background}

\subsubsection{Normally framed Hilbert schemes and framed transfers}

For $d,N\geq1$, let $X_{d,N}$ denote the normally framed Hilbert scheme of $d$ points in $\mathbb A_k^N$ \cite[Definition~5.1.7]{ElmantoEtAl2021}. More precisely, for a $k$-scheme $S$, an $S$-point of $X_{d,N}$ consists of a closed subscheme $Z\subseteq\mathbb A_S^N$ which is finite syntomic of degree $d$ over $S$, together with an isomorphism
\[
  \mathcal I_Z/\mathcal I_Z^2\xrightarrow{\sim}\Omega^1_{\mathbb A_S^N/S}|_Z\cong\mathcal O_Z^{\oplus N},
\]
where $\mathcal I_Z$ is the ideal sheaf of $Z$ and the second isomorphism is given by the coordinate differentials. The scheme $X_{d,N}$ is smooth and quasi-projective over $k$. Let $p:Z\rightarrow X_{d,N}$ denote the universal family of finite syntomic schemes of degree $d$, and let $X_{d,N}^{\et}\subseteq X_{d,N}$ denote the open subscheme over which $p$ is \'etale. Set $X_{0,N}=\Spec k$, which parametrizes the empty scheme with its unique normal framing.

Let $\mathsf{SH}(k)$ denote the stable motivic homotopy category over $k$, and let $\mathbf1_k$ denote the motivic sphere spectrum. Throughout, $\mathbb P^1$ is pointed at $\infty$. For a smooth separated finite-type $k$-scheme $S$, the unit map from $\mathbf1_k$ to the motivic spectrum $KGL$ representing algebraic $K$-theory induces by composition a homomorphism
\[
  \begin{aligned}
    u: [\Sigma_{\mathbb P^1}^\infty S_+,\mathbf1_k]_{\mathsf{SH}(k)}
    &\rightarrow [\Sigma_{\mathbb P^1}^\infty S_+,KGL]_{\mathsf{SH}(k)}\\
    &\cong K_0(S),
  \end{aligned}
\]
where $S_+$ denotes $S$ with a disjoint base point and $K_0(S)$ denotes the Grothendieck group of perfect complexes on $S$. By the adjunction between $\Sigma_{\mathbb P^1}^\infty$ and $\Omega_{\mathbb P^1}^\infty$, an element of the source is equivalently a morphism $S\rightarrow\Omega_{\mathbb P^1}^\infty\mathbf1_k$ in the unstable motivic homotopy category.

Let $p:Z\rightarrow S$ be a finite syntomic morphism. A \textit{framing} of $p$ is a path from the class of the relative cotangent complex $L_{Z/S}$ to $0$ in the algebraic $K$-theory space $K(Z)$ \cite[\S2.2]{ElmantoEtAl2021}. A normal framing of a closed immersion $Z\hookrightarrow\mathbb A^N_S$ induces such a path. Indeed, the relative cotangent complex is represented in degrees $-1$ and $0$ by
\[
  \bigl[\mathcal I_Z/\mathcal I_Z^2\rightarrow
  \Omega^1_{\mathbb A^N_S/S}|_Z\bigr].
\]
By additivity in algebraic $K$-theory, there is a canonical path in $K(Z)$ from $[L_{Z/S}]$ to $[\Omega^1_{\mathbb A^N_S/S}|_Z]-[\mathcal I_Z/\mathcal I_Z^2]$. The normal framing identifies the two bundles and hence gives a path from this difference to $0$.

Together with a framing of $p$, the diagram $S\xleftarrow{p}Z\xrightarrow{q}\Spec k$, where $q$ is the structure morphism, defines a \textit{framed correspondence} from $S$ to $\Spec k$. By \cite[\S\S2.1, 2.2, and 3.1]{ElmantoEtAl2020}, the fundamental class of $p$ induces a Gysin homomorphism
\[
  p_!:
  [\mathbf1_Z,\Sigma^{L_{Z/S}}\mathbf1_Z]_{\mathsf{SH}(Z)}
  \rightarrow
  [\mathbf1_S,\mathbf1_S]_{\mathsf{SH}(S)}
  \cong
  [\Sigma_{\mathbb P^1}^\infty S_+,\mathbf1_k]_{\mathsf{SH}(k)}.
\]
Here $\mathbf1_Z$ and $\mathbf1_S$ are the motivic sphere spectra over $Z$ and $S$, respectively, and the last isomorphism is given by smooth adjunction for the structure morphism $S\rightarrow\Spec k$.

The motivic $J$-homomorphism assigns to each point $\xi$ of $K(Z)$ its Thom spectrum $\Sigma^\xi\mathbf1_Z$, with $\Sigma^0\mathbf1_Z=\mathbf1_Z$. A path between $2$ points of $K(Z)$ induces an isomorphism between their Thom spectra. Thus the reverse of the path defining the framing gives an isomorphism $\mathbf1_Z\xrightarrow{\sim}\Sigma^{L_{Z/S}}\mathbf1_Z$. Applying $p_!$ to this isomorphism gives the morphism $\Sigma_{\mathbb P^1}^\infty S_+\rightarrow\mathbf1_k$ associated to the framed correspondence \cite[Remark~3.1.4 and Theorem~3.3.10]{ElmantoEtAl2020}.

Since framed transfers in algebraic $K$-theory agree with pushforward along finite locally free morphisms \cite[\S5 and Proposition~6.2]{HoyoisEtAl2025}, the image of this morphism under $u$ is
\[
  p_*q^*[\mathcal O_{\Spec k}]=[p_*\mathcal O_Z]\in K_0(S).
\]
In particular, by adjunction, the universal normally framed family $p:Z\rightarrow X_{d,N}$ determines a morphism $X_{d,N}\rightarrow\Omega_{\mathbb P^1}^\infty\mathbf1_k$ whose image under $u$ is $[p_*\mathcal O_Z]\in K_0(X_{d,N})$.

\subsubsection{Motivic localization and the motivic recognition principle}

Let $L_{\mathbb A^1}$ denote $\mathbb A^1$-localization of presheaves of spaces on smooth $k$-schemes. Motivic localization $L_{\mathrm{mot}}$ imposes both $\mathbb A^1$-invariance and Nisnevich descent \cite[\S1.5]{ElmantoEtAl2021}.

By the motivic analogue of the Barratt--Priddy--Quillen theorem \cite[Proposition~2.2.11 and Theorem~5.1.8]{ElmantoEtAl2021}, the morphisms $X_{d,N}\rightarrow\Omega_{\mathbb P^1}^\infty\mathbf1_k$ induced by the universal normally framed families give an equivalence
\[
  L_{\mathrm{Zar}}\left(
  \left(L_{\mathbb A^1}
  \operatorname*{colim}_{N}
  \coprod_{d\geq0}X_{d,N}\right)^{\mathrm{gp}}
  \right)
  \simeq\Omega_{\mathbb P^1}^\infty\mathbf1_k.
\]
Here the colimit is taken in presheaves of spaces. After $\mathbb A^1$-localization, disjoint union of framed finite syntomic schemes gives a commutative monoid, and $(-)^{\mathrm{gp}}$ denotes its sectionwise group completion. Since $\Omega_{\mathbb P^1}^\infty\mathbf1_k$ is $\mathbb A^1$-invariant and satisfies Nisnevich descent, Zariski sheafification $L_{\mathrm{Zar}}$ of this group completion agrees with its motivic localization.

For fixed $d$, the transition maps $X_{d,N}\rightarrow X_{d,N+1}$ are induced by the standard closed immersion
\[
  \mathbb A_k^N\hookrightarrow\mathbb A_k^{N+1},
  \qquad (x_1,\ldots,x_N)\longmapsto(x_1,\ldots,x_N,0).
\]
Indeed, let $Z\subseteq\mathbb A_S^N$ be a normally framed finite syntomic scheme over $S$, and let $\mathcal I_Z'$ denote its ideal sheaf in $\mathbb A_S^{N+1}$. Then
\[
  \mathcal I_Z'/(\mathcal I_Z')^2
  \cong\mathcal I_Z/\mathcal I_Z^2\oplus\mathcal O_Z,
\]
where the last summand is generated by the class of $x_{N+1}$. Thus the normal framing extends by sending the class of $x_{N+1}$ to $dx_{N+1}$. This adds the acyclic complex $[\mathcal O_Z\xrightarrow{\mathrm{id}}\mathcal O_Z]$ to the $2$-term presentation of $L_{Z/S}$, and hence preserves the induced framing of $Z\rightarrow S$.

Let $\mathcal F\mathrm{Syn}^{\mathrm{fr}}_d$ denote the presheaf assigning to a smooth $k$-scheme $S$ the space of finite syntomic morphisms $Z\rightarrow S$ of degree $d$ equipped with a framing. Forgetting the embedding and retaining the induced framing gives a morphism $\operatorname*{colim}_N X_{d,N} \rightarrow\mathcal F\mathrm{Syn}^{\mathrm{fr}}_d$. By \cite[Corollary~2.3.25]{ElmantoEtAl2021}, this morphism induces an equivalence
\[
  L_{\mathrm{mot}}\left(\operatorname*{colim}_N X_{d,N}\right)
  \simeq L_{\mathrm{mot}}\mathcal F\mathrm{Syn}^{\mathrm{fr}}_d.
\]

Disjoint union of framed finite syntomic schemes induces a commutative monoid structure on $\coprod_{d\geq0}\mathcal F\mathrm{Syn}^{\mathrm{fr}}_d$, where the coproduct is taken in Nisnevich sheaves so that the degree may vary among the connected components of the base. Under the framed transfer, disjoint union corresponds to addition of morphisms in $\mathsf{SH}(k)$. More generally, the motivic recognition principle identifies the presheaf of framed correspondences to a smooth $k$-scheme $Y$, after group completion and motivic localization, with $\Omega_{\mathbb P^1}^\infty\Sigma_{\mathbb P^1}^\infty Y_+$ \cite[Corollary~3.5.16]{ElmantoEtAl2021}. For $Y=\Spec k$ this gives the equivalence of \cite[Theorem~3.5.18]{ElmantoEtAl2021}
\[
  \begin{aligned}
    L_{\mathrm{mot}}\left(\left(\coprod_{d\geq0}\mathcal F\mathrm{Syn}^{\mathrm{fr}}_d\right)^{\mathrm{gp}}\right)
    &\simeq\Omega_{\mathbb P^1}^\infty\Sigma_{\mathbb P^1}^\infty(\Spec k)_+\\
    &\simeq\Omega_{\mathbb P^1}^\infty\mathbf1_k.
  \end{aligned}
\]

\subsubsection{The hyperbolic plane and the plus construction}

For the purpose of studying Chern classes, there is a difficulty with this description. Given $2$ framed finite syntomic morphisms $p:Z\rightarrow S$ and $q:W\rightarrow S$, the difference of their classes maps under $u$ to $[p_*\mathcal O_Z]-[q_*\mathcal O_W]$. A polynomial relation among the Chern classes of each of these bundles need not hold for their virtual difference. On the other hand, subtracting a trivial bundle preserves all positive Chern classes. In this respect, a more explicit description of the group completion due to Bachmann, Elmanto, Hoyois, Khan, Sosnilo, and Yakerson \cite{BachmannEtAl2021} is particularly useful.

Let $\GW(k)$ denote the Grothendieck--Witt ring of nondegenerate symmetric bilinear forms over $k$. By Morel's theorem \cite[Corollary~4.11]{Morel2006}, we have
\[
  \pi_0\bigl((\Omega_{\mathbb P^1}^\infty\mathbf1_k)(k)\bigr)
  \cong \End_{\mathsf{SH}(k)}(\mathbf1_k)
  \cong \GW(k).
\]
For $a\in k^\times$, let $\langle a\rangle$ denote $\Spec k$ with the framing induced by multiplication by $a$. Under these identifications, its framed transfer corresponds to the rank-$1$ form $(x,y)\mapsto axy$ \cite[Corollary~3.3.11]{ElmantoEtAl2020}. In particular, $h=\langle1\rangle+\langle-1\rangle$ corresponds to the hyperbolic plane.

The relation $\langle a\rangle+\langle-a\rangle=h$ in $\GW(k)$ already holds up to $\mathbb A^1$-homotopy before group completion \cite[Lemma~4.3 and Remark~4.4]{BachmannEtAl2021}.

Consequently, upon adjoining an additive inverse of $h$, every $\langle a\rangle$ admits an additive inverse given by $\langle-a\rangle-h$. More generally, Bachmann et al.\ show that adjoining an additive inverse of $h$ suffices to make every framed finite syntomic scheme additively invertible in the Nisnevich sheaf of connected components after motivic localization \cite[Proposition~4.8]{BachmannEtAl2021}.

Taking disjoint union with $h$ gives a sequence
\[
  \mathcal F\mathrm{Syn}^{\mathrm{fr}}_0
  \xrightarrow{+h}
  \mathcal F\mathrm{Syn}^{\mathrm{fr}}_2
  \xrightarrow{+h}
  \mathcal F\mathrm{Syn}^{\mathrm{fr}}_4
  \xrightarrow{+h}\cdots.
\]
In the group completion, a framed finite syntomic scheme of degree $2d$ with class $x$ determines the class $x-dh$ of degree $0$. This assignment is compatible with the transition maps, since $(x+h)-(d+1)h=x-dh$. More generally, for every $n\in\mathbb Z$, the assignment $x\longmapsto x-dh+n\langle1\rangle$ gives a compatible family of maps to the part of degree $n$ of the group completion.

Recall that a morphism $f:X\rightarrow Y$ of Nisnevich sheaves of spaces is \textit{acyclic} if the square
\[
  \begin{tikzcd}
    X \arrow[r,"f"] \arrow[d,"f"'] & Y \arrow[d,"\mathrm{id}"] \\
    Y \arrow[r,"\mathrm{id}"'] & Y
  \end{tikzcd}
\]
is a homotopy pushout. The \textit{plus construction} $X\rightarrow X^+$ is the terminal acyclic morphism with source $X$ \cite[\S3]{BachmannEtAl2021}. For ordinary spaces, this recovers Quillen's plus construction.

Since adjoining an additive inverse of $h$ suffices to obtain a group on the Nisnevich sheaf of connected components after motivic localization, the preceding maps induce the first of the following equivalences by \cite[Corollary~3.4 and Proposition~4.8]{BachmannEtAl2021}. The second follows from the motivic recognition principle.
\[
  \begin{aligned}
    &\left(L_{\mathrm{mot}}\left(\mathbb Z\times\operatorname*{colim}_{d\geq0}\mathcal F\mathrm{Syn}^{\mathrm{fr}}_{2d}\right)\right)^+\\
    &\qquad\simeq L_{\mathrm{mot}}\left(\left(\coprod_{d\geq0}\mathcal F\mathrm{Syn}^{\mathrm{fr}}_d\right)^{\mathrm{gp}}\right)\\
    &\qquad\simeq\Omega_{\mathbb P^1}^\infty\mathbf1_k.
  \end{aligned}
\]

\subsubsection{The decomposition of the integral motive}

Let $M(-)$ denote the integral motive in $\mathsf{DM}(k,\mathbb Z)$. Since $M(-)$ preserves homotopy colimits, it sends the above square defining acyclicity to a homotopy pushout square. By stability of $\mathsf{DM}(k,\mathbb Z)$, this is also a homotopy pullback square. Hence, $M(f)$ is an equivalence. In particular, the plus construction preserves integral motives.

Since motivic localization and the plus construction preserve integral motives, and since $M(-)$ preserves homotopy colimits, we have
\[
  \begin{aligned}
    M(\Omega_{\mathbb P^1}^\infty\mathbf1_k)
    &\simeq M\left(\mathbb Z\times\operatorname*{colim}_{d\geq0}\mathcal F\mathrm{Syn}^{\mathrm{fr}}_{2d}\right)\\
    &\simeq\bigoplus_{n\in\mathbb Z}\operatorname*{hocolim}_{d\geq0}M(\mathcal F\mathrm{Syn}^{\mathrm{fr}}_{2d}).
  \end{aligned}
\]
Here the direct sum arises from writing the product with $\mathbb Z$ as a disjoint union indexed by the virtual degree $n$.

On the other hand, for each $d$, forgetting the embedding induces an equivalence
\[
  \operatorname*{hocolim}_{N}M(X_{2d,N})
  \simeq M(\mathcal F\mathrm{Syn}^{\mathrm{fr}}_{2d}).
\]
Combining these identifications gives
\begin{equation}
  \label{eq:chow-sphere-telescope}
  M(\Omega_{\mathbb P^1}^\infty\mathbf1_k)
  \simeq
  \bigoplus_{n\in\mathbb Z}
  \operatorname*{hocolim}_{d\geq0}
  \operatorname*{hocolim}_{N}
  M(X_{2d,N}).
\end{equation}
The transition maps in $N$ are induced by the standard inclusions $\mathbb A^N\hookrightarrow\mathbb A^{N+1}$. After taking the homotopy colimit in $N$, the transition maps in $d$ correspond to disjoint union with $h$ under the equivalence induced by forgetting the embedding.

Let $x:X_{2d,N}\rightarrow\Omega_{\mathbb P^1}^\infty\mathbf1_k$ be the morphism induced by the universal normally framed finite syntomic morphism $p:Z\rightarrow X_{2d,N}$. By construction, the canonical map
\[
  M(X_{2d,N})\rightarrow M(\Omega_{\mathbb P^1}^\infty\mathbf1_k)
\]
arising from the $n$th summand in \eqref{eq:chow-sphere-telescope} is induced by $x-dh+n\langle1\rangle$, where $h$ and $\langle1\rangle$ are pulled back from $\Spec k$.

Recall that $u(x)=[p_*\mathcal O_Z]$. Moreover, over $\Spec k$, the unit map $u:\GW(k)\rightarrow K_0(k)\cong\mathbb Z$ is the rank homomorphism, since every framed point $\langle a\rangle$ maps to $[k]$. Hence, we have
\[
  \begin{aligned}
    u(x-dh+n\langle1\rangle)
    &=u(x)-d\,u(h)+n\,u(\langle1\rangle)\\
    &=[p_*\mathcal O_Z]+(n-2d)[\mathcal O_{X_{2d,N}}]
  \end{aligned}
\]
in $K_0(X_{2d,N})$. Since the total Chern class of a trivial bundle is $1$, the Chern classes of this virtual bundle agree with those of $p_*\mathcal O_Z$.

\subsection{Chow groups of normally framed Hilbert schemes}

Let $p:Z\rightarrow X_{d,N}$ denote the universal normally framed finite syntomic morphism. Suppose that a polynomial relation among the Chern classes of $p_*\mathcal O_Z$ holds upon restriction to the finite \'etale locus $X_{d,N}^{\et}$. To deduce that the same relation holds on $X_{d,N}$, it suffices to prove that restriction to the finite \'etale locus is injective on Chow groups. In fact, we have the following result.

\begin{theorem}
\label{thm:framed-hilbert-chow}
For every $d,N\geq1$, restriction to the finite \'etale locus induces an isomorphism
\[
  \CH^\bullet(X_{d,N})\xrightarrow{\sim}\CH^\bullet(X_{d,N}^{\et}).
\]
Moreover, for $j<N$, we have $\CH^j(X_{d,N})\cong\CH^j(\mathscr B\Sigma_d)$.
\end{theorem}

\begin{remark}
The normal framing is essential in \Cref{thm:framed-hilbert-chow}. Indeed, Hoyois--Jelisiejew--Nardin--Totaro--Yakerson \cite[Theorem~7.1]{HoyoisEtAl2025} compute the Chow ring of $\Hilb^{\mathrm{lci}}_3(\mathbb A^\infty)$ and show that the first Chern class of the universal algebra bundle has infinite order. On the finite \'etale locus, the trace pairing identifies this bundle with its dual, so twice its first Chern class vanishes. Thus, without a normal framing, restriction to the finite \'etale locus can fail to be injective even in codimension $1$.
\end{remark}

By the localization sequence, the restriction map is surjective, and its kernel is generated by the classes of cycles supported on the complement of $X_{d,N}^{\et}$. If $Z\subseteq\mathbb A_k^N$ is a nonreduced finite scheme of length $d$, then its reduction is a closed subscheme of strictly smaller length. It is therefore natural to consider the incidence of closed subschemes of length $r\leq d$ in normally framed finite schemes of length $d$.

Fix $d,N\geq1$. For $1\leq r\leq d$, let $Y_r=\Hilb^r(\mathbb A_k^N)$, and let $Y_r^{\mathrm{lci}}\subseteq Y_r$ denote the open subscheme parametrizing local complete intersections.

The local complete intersection locus $Y_d^{\mathrm{lci}}$ is smooth of dimension $dN$. Since a normal framing is a basis of the conormal bundle, $X_{d,N}$ is open in the vector bundle over $Y_d^{\mathrm{lci}}$ with fiber $H^0(Z,\mathcal I_Z/\mathcal I_Z^2)^{\oplus N}$ at $[Z]$. Thus, the forgetful morphism is smooth of relative dimension $dN^2$ \cite[Lemma~5.1.3 and the discussion following Definition~5.1.7]{ElmantoEtAl2021}.

To obtain defining equations for the incidence of a closed subscheme of length $r$ in the universal normally framed scheme, we would like to lift the basis of the conormal bundle given by the framing to global sections of the ideal sheaf. Such lifts exist locally, but need not exist globally over a quasi-projective base.

By Jouanolou's trick \cite[Lemme~1.5]{Jouanolou1973}, there is a torsor $q:X\rightarrow X_{d,N}$ under a vector bundle with $X$ affine. By homotopy invariance \cite[Lemma~2.2]{Totaro2014}, the pullback $q^*:\CH^\bullet(X_{d,N})\rightarrow\CH^\bullet(X)$ is an isomorphism. Let $Z\subseteq\mathbb A_X^N$ be the pullback of the universal family. Since $\mathbb A_X^N$ is affine, we may lift the framing to global sections $F_1,\ldots,F_N$ of $\mathcal I_Z$. By Nakayama's lemma, they cut out $Z$ scheme-theoretically on an open neighborhood $U_Z$ of $Z$.

For $1\leq r\leq d$, let $\Hilb^r(Z/X)$ denote the relative Hilbert scheme parametrizing length-$r$ closed subschemes of the fibers of $Z\rightarrow X$. We have an incidence correspondence
\[
  X\xleftarrow{p_r}\Hilb^r(Z/X)\xrightarrow{u_r}Y_r,
\]
where $p_r$ sends $(x,R)$ to $x$ and $u_r$ sends $(x,R)$ to the point of $Y_r$ represented by $R\subseteq\mathbb A^N$. Since $Z\rightarrow X$ is finite, the morphism $p_r$ is projective.

Let $\pi_r:R_r\rightarrow Y_r$ denote the universal family of length-$r$ subschemes of $\mathbb A^N$. Since $\pi_r$ is finite locally free of degree $r$, the sheaf $(\pi_r)_*\mathcal O_{R_r}$ is locally free of rank $r$. Restricting the functions $F_1,\ldots,F_N$ to $X\times R_r$ gives a section
\[
  \sigma\in\Gamma\bigl(X\times Y_r,\operatorname{pr}_2^*\bigl((\pi_r)_*\mathcal O_{R_r}\bigr)^{\oplus N}\bigr)
\]
of a vector bundle of rank $rN$, where $\operatorname{pr}_2:X\times Y_r\rightarrow Y_r$ denotes the second projection.

Let $V_r\subseteq X\times Y_r$ be the open locus of $(x,R)$ with $R\subseteq(U_Z)_x$. Since the $F_i$ generate $\mathcal I_Z$ on $U_Z$, the zero scheme of $\sigma|_{V_r}$ is $\Hilb^r(Z/X)$.

\begin{lemma}
\label{lem:framed-incidence-smooth}
The morphism $u_r$ is smooth of relative dimension $\dim X-rN$.
\end{lemma}

\begin{proof}
Since $V_r\rightarrow Y_r$ is smooth of relative dimension $\dim X$ and $\Hilb^r(Z/X)$ is cut out by a section of a vector bundle of rank $rN$, it suffices by the relative Jacobian criterion to show that the differential of $\sigma$ in the $X$-directions is surjective at every geometric point of $\Hilb^r(Z/X)$.

Fix a geometric point $(x,R)\in \Hilb^r(Z/X)$. A tangent vector $v\in T_xX$ induces a first-order embedded deformation of $Z_x$ in $\mathbb A^N$. Write $F_i+\epsilon G_i$ for the pullback of the $i$th defining equation along $v$, where $\epsilon^2=0$ and $F_i$ denotes its restriction to the fiber over $x$. Since $R\subseteq Z_x$, we have
\[
  d_X\sigma_{(x,R)}(v)=(G_1|_R,\ldots,G_N|_R).
\]
On the other hand, under the identification
\[
  T_{[Z_x]}Y_d\cong\Hom(\mathcal I_{Z_x}/\mathcal I_{Z_x}^2,\mathcal O_{Z_x}),
\]
the embedded deformation corresponds, up to sign, to the homomorphism sending $\overline F_i$ to $G_i|_{Z_x}$ \cite[Theorems~10.1--10.2]{Stromme1996}. Since the $\overline F_i$ form a basis of the conormal bundle, the differential of $\sigma$ in the $X$-directions is, up to sign, the composite
\[
  T_xX\rightarrow T_{[Z_x]}Y_d
  \cong\Gamma(Z_x,\mathcal O_{Z_x})^{\oplus N}
  \rightarrow\Gamma(R,\mathcal O_R)^{\oplus N}.
\]
The first map is surjective since both the Jouanolou torsor $X\rightarrow X_{d,N}$ and the forgetful morphism $X_{d,N}\rightarrow Y_d^{\mathrm{lci}}$ are smooth. The last map is surjective since $R\subseteq Z_x$ is a closed subscheme and $Z_x$ is affine. This proves the lemma.
\end{proof}

Since $u_r$ is smooth of relative dimension $\dim X-rN$ and $p_r$ is projective, the incidence correspondence induces a homomorphism
\[
  (p_r)_*u_r^*:\CH_i(Y_r)\rightarrow\CH_{i+\dim X-rN}(X).
\]
For an integral closed subscheme $W\subseteq Y_r$, the image of $[W]$ is $(p_r)_*[u_r^{-1}(W)]$. For $r=d$, the projection $p_d$ is an isomorphism since a surjection of locally free sheaves of equal rank is an isomorphism. Thus, $(p_d)_*u_d^*$ is pullback along $X\rightarrow Y_d$, $x\mapsto[Z_x]$.

For $1\leq r\leq d$, let $Y_r^{\et}\subseteq Y_r$ denote the open subscheme parametrizing finite \'etale schemes, and let $D_r=Y_r\setminus Y_r^{\et}$ denote the locus of nonreduced schemes with its reduced structure. To study the pullback of cycles supported on $D_d$, we prove the following more general vanishing result.

\begin{lemma}
\label{lem:framed-boundary-vanishing}
For every $1\leq r\leq d$ and every integral closed subscheme $W\subseteq D_r$, we have
\[
  (p_r)_*u_r^*[W]=0\qquad\text{in }\CH_\bullet(X).
\]
\end{lemma}

\begin{proof}
We induct on $r$. The assertion is vacuous for $r=1$. Let $W\subseteq D_r$ be an integral closed subscheme, and let $R\rightarrow W$ be the restriction of the universal family over $Y_r$. Write $K=k(W)$. Since $R_K$ is nonreduced and $K$ has characteristic $0$, its reduction $(R_K)_{\mathrm{red}}$ is finite \'etale of degree $s$ for some $1\leq s<r$.

The inclusion $(R_K)_{\mathrm{red}}\subseteq R_K$ determines a $K$-point of the relative Hilbert scheme $\Hilb^s(R/W)$. Let $\widetilde W$ denote the closure of this point with its reduced structure. Since $R\rightarrow W$ is finite, $\Hilb^s(R/W)$ is projective over $W$. Hence, the projection $\widetilde W\rightarrow W$ is projective. Since $(R_K)_{\mathrm{red}}$ is defined over $K$, we have $k(\widetilde W)=K=k(W)$, so this projection is birational. Denoting its composite with $W\hookrightarrow Y_r$ by $\rho_r$, we have
\begin{equation}
  \label{eq:framed-degree-one}
  (\rho_r)_*[\widetilde W]=[W]\qquad\text{in }\CH_\bullet(Y_r).
\end{equation}

Denote the pullback of $R$ to $\widetilde W$ again by $R$, and let $R_0\subseteq R$ be the universal closed subscheme of degree $s$ over $\widetilde W$. We obtain morphisms
\[
  Y_r\xleftarrow{\rho_r}\widetilde W\xrightarrow{\rho_s}Y_s,
\]
where $\rho_r$ and $\rho_s$ classify the families $R$ and $R_0$, respectively. Although $R_0$ agrees generically with the reduction of $R$, its special fibers need not be reduced.

We claim that $\rho_s$ is projective. Let $\mathcal A_R$ and $\mathcal A_{R_0}$ denote the finite locally free algebras on $\widetilde W$ associated to $R$ and $R_0$, respectively. The inclusion $R_0\subseteq R$ gives an exact sequence
\[
  0\rightarrow\mathcal J\rightarrow\mathcal A_R\rightarrow\mathcal A_{R_0}\rightarrow0,
\]
where the ideal $\mathcal J$ of functions on $R$ vanishing on $R_0$ is locally free of rank $r-s$ over $\widetilde W$. Over the generic point of $\widetilde W$, the ideal $\mathcal J_K$ is the nilradical of the $r$-dimensional $K$-algebra $\mathcal A_{R,K}$. Hence, the multiplication map $\mathcal J^{\otimes r}\rightarrow\mathcal A_R$ vanishes generically. Since $\widetilde W$ is integral and $\mathcal A_R$ is locally free, this map vanishes everywhere. Consequently,
\[
  \mathcal I_{R_0}^r\subseteq\mathcal I_R\subseteq\mathcal I_{R_0}
  \qquad\text{on }\mathbb A_{\widetilde W}^N.
\]

Let $R_s\subseteq\mathbb A^N_{Y_s}$ denote the universal family of length-$s$ subschemes. The thickening $V(\mathcal I_{R_s}^r)$ is finite over $Y_s$. Indeed, its structure sheaf admits a filtration with successive quotients $\mathcal I_{R_s}^j/\mathcal I_{R_s}^{j+1}$ for $0\leq j<r$, each of which is a coherent sheaf on $R_s$. Since $R_s$ is finite over $Y_s$, the assertion follows.

By construction, we have closed immersions \cite[Tag~0B97]{StacksProject}
\[
  \widetilde W\hookrightarrow\Hilb^s(R/W)\hookrightarrow W\times Y_s\hookrightarrow Y_r\times Y_s.
\]
Since $\mathcal I_{R_0}^r\subseteq\mathcal I_R$, their composite factors through the closed immersion
\[
  \Hilb^r\bigl(V(\mathcal I_{R_s}^r)/Y_s\bigr)\hookrightarrow Y_r\times Y_s.
\]
Thus, $\widetilde W$ is a closed subscheme of a projective $Y_s$-scheme, proving the claim.

Let
\[
  \begin{aligned}
    I_s&=\widetilde W\times_{Y_s}\Hilb^s(Z/X),\\
    I_r&=\widetilde W\times_{Y_r}\Hilb^r(Z/X),
  \end{aligned}
\]
with projections $v_s$ and $v_r$ to $\widetilde W$, respectively. As closed subschemes of $\widetilde W\times X$, the incidence schemes $I_s$ and $I_r$ are defined by the conditions $R_0\subseteq Z$ and $R\subseteq Z$, respectively, where we pull back all $3$ families to $\widetilde W\times X$. The inclusion $R_0\subseteq R$ therefore induces a closed immersion $i:I_r\hookrightarrow I_s$.

Since the ideal defining $R_0$ in $R$ is nilpotent, the two schemes have the same support after any base change. Thus, over $I_s$, the pullback of $U_Z$ contains $R$. As each $F_j$ vanishes on $R_0$, its restriction to $R$ is a section of $v_s^*\mathcal J$. Together these restrictions define a section of $v_s^*(\mathcal J^{\oplus N})$. For every morphism $S\rightarrow I_s$, the pullback of this section to $S$ vanishes if and only if $R_S\subseteq Z_S$, since $F_1,\ldots,F_N$ cut out $Z$ on $U_Z$. Hence, its zero scheme is $I_r$.

By \Cref{lem:framed-incidence-smooth} and base change, $I_s$ and $I_r$ are smooth over $\widetilde W$ of relative dimensions $\dim X-sN$ and $\dim X-rN$, respectively. Thus, $i$ is a regular immersion of codimension $N(r-s)$ \cite[Tag~0FUE]{StacksProject}. Since this equals the rank of $v_s^*(\mathcal J^{\oplus N})$, the section is regular. The formula for the top Chern class of a vector bundle admitting a regular section \cite[Tag~0FA9]{StacksProject} gives
\[
  i_*v_r^*[\widetilde W]
  =c_{N(r-s)}\bigl(v_s^*(\mathcal J^{\oplus N})\bigr)\cap v_s^*[\widetilde W].
\]

For $j=r,s$, let $\widetilde\rho_j$ denote the second projection in the Cartesian square
\[
  \begin{tikzcd}
    I_j \arrow[r,"\widetilde\rho_j"] \arrow[d,"v_j"'] & \Hilb^j(Z/X) \arrow[d,"u_j"] \\
    \widetilde W \arrow[r,"\rho_j"'] & Y_j.
  \end{tikzcd}
\]
Since $\rho_j$ is proper and $u_j$ is flat, we have $(\widetilde\rho_j)_*v_j^*=u_j^*(\rho_j)_*$ by base change. To compare the pushforwards to $X$, observe that the following diagram commutes.
\[
  \begin{tikzcd}[column sep=2em,row sep=2em]
    I_r \arrow[rr,hook,"i"] \arrow[d,"\widetilde\rho_r"'] && I_s \arrow[d,"\widetilde\rho_s"]\\
    \Hilb^r(Z/X) \arrow[dr,"p_r"'] && \Hilb^s(Z/X) \arrow[dl,"p_s"]\\
    & X &
  \end{tikzcd}
\]
Thus, by \eqref{eq:framed-degree-one}, we can express $(p_r)_*u_r^*[W]$ as a pushforward from $I_s$. Using the formula for $i_*v_r^*[\widetilde W]$, compatibility of Chern classes with flat pullback, and proper-flat base change again, we obtain
\begin{equation}
  \label{eq:framed-length-descent}
  \begin{aligned}
    (p_r)_*u_r^*[W]
    &=(p_r)_*u_r^*(\rho_r)_*[\widetilde W]\\
    &=(p_r)_*(\widetilde\rho_r)_*v_r^*[\widetilde W]\\
    &=(p_s)_*(\widetilde\rho_s)_*i_*v_r^*[\widetilde W]\\
    &=(p_s)_*(\widetilde\rho_s)_*
    \bigl(c_{N(r-s)}(v_s^*(\mathcal J^{\oplus N}))\cap v_s^*[\widetilde W]\bigr)\\
    &=(p_s)_*(\widetilde\rho_s)_*v_s^*
    \bigl(c_{N(r-s)}(\mathcal J^{\oplus N})\cap[\widetilde W]\bigr)\\
    &=(p_s)_*u_s^*(\rho_s)_*
    \bigl(c_{N(r-s)}(\mathcal J^{\oplus N})\cap[\widetilde W]\bigr).
  \end{aligned}
\end{equation}

Since $s<r$, by the induction hypothesis and \eqref{eq:framed-length-descent}, it suffices to show that
\[
  (\rho_s)_*\bigl(c_{N(r-s)}(\mathcal J^{\oplus N})\cap[\widetilde W]\bigr)
\]
is represented by a cycle supported on $D_s$. To this end, we construct a nowhere-vanishing section of $\mathcal J^{\oplus N}$ over $\rho_s^{-1}(Y_s^{\et})$.

Over this open subscheme, $R_0$ is finite \'etale. Since $\mathcal J$ is nilpotent, formal \'etaleness gives a unique algebra section $\sigma:\mathcal A_{R_0}\rightarrow\mathcal A_R$ of the quotient map. Let $z_1,\ldots,z_N$ denote the coordinates of $\mathbb A^N$. The differences $z_i|_R-\sigma(z_i|_{R_0})$ vanish on $R_0$ and hence define a section of $\mathcal J^{\oplus N}$. If this section vanished at a geometric point $t$, the image of $\sigma_t$ would contain the restrictions of all the coordinates to $R_t$. Since these generate the algebra of functions on $R_t$, the map $\sigma_t$ would be surjective, contradicting $s<r$.

Thus, $c_{N(r-s)}(\mathcal J^{\oplus N})$ vanishes over $\rho_s^{-1}(Y_s^{\et})$. Since proper pushforward commutes with restriction to open subschemes, the above class restricts to $0$ on $Y_s^{\et}$. The localization sequence now completes the induction.
\end{proof}

\begin{proof}[Proof of \Cref{thm:framed-hilbert-chow}]
Recall that $p_d$ is an isomorphism and that $(p_d)_*u_d^*$ agrees with pullback along the composite
\[
  X\xrightarrow{q}X_{d,N}\rightarrow Y_d,
\]
where the second morphism forgets the normal framing. By \Cref{lem:framed-boundary-vanishing}, every cycle supported on $D_d$ pulls back to $0$ on $X$. Since $q^*$ is an isomorphism, every such cycle pulls back to $0$ on $X_{d,N}$.

By flat base change, we have a commutative diagram
\[
  \begin{tikzcd}
    \CH_\bullet(D_d) \arrow[r] \arrow[d] & \CH_\bullet(Y_d) \arrow[d] \\
    \CH_\bullet(X_{d,N}\setminus X_{d,N}^{\et}) \arrow[r] & \CH_\bullet(X_{d,N}),
  \end{tikzcd}
\]
where the horizontal maps are proper pushforwards and the vertical maps are flat pullbacks. We claim that the left vertical map is surjective. Indeed, restriction to $D_d\cap Y_d^{\mathrm{lci}}$ is surjective by localization. Moreover, $X_{d,N}\setminus X_{d,N}^{\et}$ is open in the vector bundle of $N$ conormal sections over $D_d\cap Y_d^{\mathrm{lci}}$. Hence, pullback from $D_d\cap Y_d^{\mathrm{lci}}$ is surjective by homotopy invariance and localization.

By the preceding paragraph, the composite of the upper horizontal map and the right vertical map is $0$. Thus, the lower horizontal map is $0$. The localization sequence gives the desired isomorphism
\[
  \CH^\bullet(X_{d,N})\xrightarrow{\sim}\CH^\bullet(X_{d,N}^{\et}).
\]

We now consider the forgetful morphism $X_{d,N}^{\et}\rightarrow Y_d^{\et}$. As above, pullback is surjective by homotopy invariance and localization. For any closed subscheme $Z\subseteq\mathbb A_S^N$ finite \'etale over $S$, the differential induces an isomorphism
\[
  \mathcal I_Z/\mathcal I_Z^2\xrightarrow{\sim}\Omega^1_{\mathbb A_S^N/S}|_Z.
\]
Hence, the coordinate differentials give a canonical normal framing of $Z$. Applying this construction to the universal finite \'etale scheme gives a section of the forgetful morphism. Thus, pullback is also injective.

Let $\operatorname{Conf}_d(\mathbb A^N)$ denote the open subscheme of $(\mathbb A^N)^d$ parametrizing ordered configurations of $d$ distinct points. We have
\[
  Y_d^{\et}\cong\operatorname{Conf}_d(\mathbb A^N)/\Sigma_d.
\]
The action of $\Sigma_d$ on $\operatorname{Conf}_d(\mathbb A^N)$ is free, and the complement of this open subscheme in $(\mathbb A^N)^d$ is the union of the diagonals, each of codimension $N$. Hence, by equivariant approximation \cite[Definition--Proposition~1]{EdidinGraham1998}, for $j<N$, we have
\[
  \begin{aligned}
    \CH^j(X_{d,N})
    &\cong\CH^j(X_{d,N}^{\et})\\
    &\cong\CH^j(Y_d^{\et})\\
    &\cong\CH^j(\mathscr B\Sigma_d).
  \end{aligned}\qedhere
\]
\end{proof}

\subsection{Chern class relations in the image of the unit map}

Recall from \Cref{subsec:chow-motivic-background} that the unit map from the motivic sphere spectrum to algebraic $K$-theory induces a homomorphism
\[
  u:[\Sigma_{\mathbb P^1}^\infty S_+,\mathbf1_k]_{\mathsf{SH}(k)}\rightarrow K_0(S)
\]
for every smooth separated finite-type $k$-scheme $S$. To apply the decomposition \eqref{eq:chow-sphere-telescope} to the Chern classes of elements in the image of $u$, we express polynomials in Chern classes as morphisms of motives.

Let $\mathsf H(k)$ denote the unstable motivic homotopy category over $k$. For every smooth $k$-scheme $S$, we have natural identifications
\[
  \begin{aligned}
    K_0(S)&\cong[S,\mathbb Z\times\Gr]_{\mathsf H(k)},\\
    \CH^j(S)&\cong[S,K(\mathbb Z(j),2j)]_{\mathsf H(k)},
  \end{aligned}
\]
where $\Gr$ denotes the infinite Grassmannian and $K(\mathbb Z(j),2j)$ denotes the motivic Eilenberg--Mac Lane space representing integral motivic cohomology in bidegree $(2j,j)$. By a theorem of Riou \cite[Theorem~6.2.1.2]{Riou2010}, composition induces a bijection
\[
  \begin{aligned}
    &[\mathbb Z\times\Gr,K(\mathbb Z(j),2j)]_{\mathsf H(k)}\\
    &\qquad\cong\operatorname{Nat}(K_0(-),\CH^j(-)),
  \end{aligned}
\]
where the right-hand side consists of natural transformations of presheaves of sets on smooth $k$-schemes.

Let $P\in\mathbb Z[c_1,c_2,\ldots]$ be homogeneous of weight $j>0$, where $c_i$ has weight $i$. Since Chern classes commute with pullback, the operation $v\mapsto P(c_1(v),c_2(v),\ldots)$ is represented by a morphism $\mathbb Z\times\Gr\rightarrow K(\mathbb Z(j),2j)$, even when this operation is not additive. For any motivic space $X$, we have
\[
  \begin{aligned}
    &[X,K(\mathbb Z(j),2j)]_{\mathsf H(k)}\\
    &\qquad\cong H^{2j,j}(X,\mathbb Z)\\
    &\qquad\cong\Hom_{\mathsf{DM}(k,\mathbb Z)}(M(X),\mathbb Z(j)[2j]).
  \end{aligned}
\]
Hence, the morphism representing $P$ determines a morphism of motives $p_P:M(\mathbb Z\times\Gr)\rightarrow\mathbb Z(j)[2j]$.

Let $\bar u:\Omega_{\mathbb P^1}^\infty\mathbf1_k\rightarrow\mathbb Z\times\Gr$ denote the morphism induced by the unit $\mathbf1_k\rightarrow KGL$. The composite
\[
  a_P=p_P\circ M(\bar u):M(\Omega_{\mathbb P^1}^\infty\mathbf1_k)\rightarrow\mathbb Z(j)[2j]
\]
restricts on each $M(X_{2d,N})$ in \eqref{eq:chow-sphere-telescope} to the class
\[
  P(c_1(p_*\mathcal O_Z),c_2(p_*\mathcal O_Z),\ldots)
  \in\CH^j(X_{2d,N}),
\]
where $p:Z\rightarrow X_{2d,N}$ is the universal normally framed finite syntomic morphism.

\begin{proposition}
\label{prop:chow-etale-detection}
Let $P\in\mathbb Z[c_1,c_2,\ldots]$ be homogeneous of weight $j>0$. Suppose that $P(p_*\mathcal O_Z)=0$ for every finite \'etale morphism $p:Z\rightarrow S$ over a smooth quasi-projective $k$-scheme $S$. Then, for every smooth separated finite-type $k$-scheme $S$ and every class $x\in K_0(S)$ in the image of $u$, we have
\[
  P(x)=0\qquad\text{in }\CH^j(S).
\]
\end{proposition}

\begin{proof}
Write $x=u(\alpha)$ and regard $\alpha$ as a morphism $S\rightarrow\Omega_{\mathbb P^1}^\infty\mathbf1_k$. By construction, $P(x)=a_P\circ M(\alpha)$. The motive $M(S)$ is compact \cite[Theorem~11.1.13]{CisinskiDeglise2019}. Thus, $\Hom(M(S),-)$ commutes with direct sums and sends sequential homotopy colimits to direct limits \cite[Tag~0CRK]{StacksProject}. Applying this to \eqref{eq:chow-sphere-telescope}, we obtain the commutative diagram
\[
  \begin{tikzcd}[column sep=1em,row sep=2em]
    & \displaystyle\bigoplus_{r=1}^m M(X_{2d_r,N_r}) \arrow[dr,"\kappa"] &\\
    M(S) \arrow[ur] \arrow[rr,"M(\alpha)"] \arrow[drr,"P(x)"'] && M(\Omega_{\mathbb P^1}^\infty\mathbf1_k) \arrow[d,"a_P"]\\
    && \mathbb Z(j)[2j].
  \end{tikzcd}
\]
Here $\kappa$ restricts on the $r$th summand to the canonical map from the stage $(d_r,N_r)$ of the summand of virtual degree $n_r$ in \eqref{eq:chow-sphere-telescope}. Thus, $a_P\circ\kappa$ restricts on $M(X_{2d_r,N_r})$ to $P(p_*\mathcal O_Z)$ for the universal normally framed family $p:Z\rightarrow X_{2d_r,N_r}$.

By assumption, this class vanishes upon restriction to $X_{2d_r,N_r}^{\et}$. Hence, by \Cref{thm:framed-hilbert-chow}, it vanishes on $X_{2d_r,N_r}$ for $d_r\geq1$. The same holds for $d_r=0$, since $j>0$. Thus, $a_P\circ\kappa=0$, and therefore $P(x)=0$.
\end{proof}

\Cref{prop:chow-etale-detection} also holds with coefficients in $\mathbb Z_{(\ell)}$ for any prime $\ell$. Indeed, after clearing denominators prime to $\ell$, we may assume that $P$ has integral coefficients. In the above proof, the restriction of $a_P\circ\kappa$ to each summand vanishes after localization at $\ell$. Since there are only finitely many summands, some integer prime to $\ell$ annihilates $a_P\circ\kappa$ and hence $P(x)$.

\begin{proof}[Proof of \Cref{thm:derham-polynomial-relations}]
Assume \textup{(i)}, and let $f:X\rightarrow S$ be as in \textup{(ii)}. By \Cref{prop:chow-etale-detection}, it suffices to show that $E_f$ lies in the image of $u$.

Since $S$ is smooth over $k$, we have by adjunction
\[
  \End_{\mathsf{SH}(S)}(\mathbf1_S)
  \cong[\Sigma_{\mathbb P^1}^\infty S_+,\mathbf1_k]_{\mathsf{SH}(k)}.
\]
Under this identification, the image of the relative motivic Euler characteristic $\chi(X/S)$ in $K_0(S)$ is given by
\begin{equation}
  \label{eq:motivic-euler-derham}
  \begin{aligned}
    u(\chi(X/S))
    &=\sum_{p,q}(-1)^{p+q}[R^qf_*\Omega^p_{X/S}]\\
    &=\sum_i(-1)^i[\mathcal H^i_{\mathrm{dR}}(X/S)]\\
    &=E_f.
  \end{aligned}
\end{equation}
The first equality is the motivic Gauss--Bonnet formula in algebraic $K$-theory due to Levine and Raksit \cite[Theorem~8.3]{LevineRaksit2020}. The second follows from degeneration of the relative Hodge-to-de Rham spectral sequence in characteristic $0$ and local freeness of the Hodge cohomology sheaves \cite[Theorem~2.2]{MaillotRosslerGaussManin}. Since both $E_f$ and $-E_f$ lie in the image of $u$, \textup{(ii)} follows from \Cref{prop:chow-etale-detection}.

Conversely, every finite \'etale morphism $p:Z\rightarrow S$ as in \textup{(i)} is smooth and projective, and $E_p=[p_*\mathcal O_Z]$. Thus, \textup{(ii)} implies \textup{(i)}.
\end{proof}

\subsection{The ideal of universal Chern class relations}

Recall that $I_{\mathrm{dR}}\subseteq\mathbb Z[c_1,c_2,\ldots]$ denotes the ideal of polynomial relations among the Chern classes of $E_f$ that hold for every smooth projective morphism $f:X\rightarrow S$ over a smooth quasi-projective $k$-scheme $S$. By \Cref{thm:derham-polynomial-relations}, $I_{\mathrm{dR}}$ is also the ideal of polynomial relations among the Chern classes of finite \'etale algebra bundles.

For every $d\geq1$, Totaro \cite[\S13]{Totaro1999} proves that extension of scalars induces isomorphisms
\[
  \CH^\bullet((\mathscr B\Sigma_d)_k)
  \xleftarrow{\sim}\CH^\bullet((\mathscr B\Sigma_d)_{\mathbb Q})
  \xrightarrow{\sim}\CH^\bullet((\mathscr B\Sigma_d)_{\mathbb C}).
\]
Since the permutation bundle $\mathcal V_d$ is defined over $\mathbb Q$, its Chern classes satisfy the same integral polynomial relations over every field of characteristic $0$. For a finite \'etale morphism $g:T\rightarrow S$ of degree $d$, the classifying morphism $S\rightarrow\mathscr B\Sigma_d$ pulls back $\mathcal V_d$ to $g_*\mathcal O_T$.

Recall the integers $D_j$ of \eqref{eq:definition-of-Dj}. For every finite \'etale morphism $g:T\rightarrow S$ over a smooth quasi-projective $k$-scheme $S$, we have
\begin{equation}
  \label{eq:etale-chern-annihilator}
  D_jc_j(g_*\mathcal O_T)=0\qquad\text{in }\CH^j(S)\qquad(j>0).
\end{equation}
For even $j$, Fulton and MacPherson \cite[Corollary~19.3]{FultonMacPherson1987} prove this over $\mathbb C$ with the coefficient given above \cite[p.~791]{MaillotRosslerGaussManin}. Applying their result to the universal degree-$d$ finite \'etale cover on smooth quasi-projective approximations to $(\mathscr B\Sigma_d)_{\mathbb C}$ gives $D_jc_j(\mathcal V_d)=0$. The comparison above then gives \eqref{eq:etale-chern-annihilator} over $k$. For odd $j$, we have $D_j=2$, and the assertion follows from the self-duality of $g_*\mathcal O_T$ under the trace pairing.

\begin{proof}[Proof of \Cref{thm:intro-derham-annihilator}]
By \eqref{eq:etale-chern-annihilator} and \Cref{thm:derham-polynomial-relations}, we have
\[
  (D_jc_j\mid j\geq1)\subseteq I_{\mathrm{dR}}.
\]
For the reverse inclusion, let $P=\sum_\alpha b_\alpha x^\alpha\notin(D_jx_j\mid j\geq1)$, where $x_j$ represents $c_j$. We seek a finite \'etale cover $g:T\rightarrow S$ for which $P(g_*\mathcal O_T)\ne0$. By grading, we may assume that $P$ is homogeneous of weight $n>0$, since a nonzero constant remains nonzero on a point. A monomial $b_\alpha x^\alpha$ belongs to this ideal if and only if $\gcd\{D_j:\alpha_j>0\}$ divides $b_\alpha$.
Hence, we may choose a prime $\ell$ such that $v_\ell(b_\alpha)<\min_{\alpha_j>0}v_\ell(D_j)$ for some $\alpha$. By \eqref{eq:etale-chern-annihilator}, the terms for which this inequality fails vanish on every finite \'etale algebra bundle in Chow groups with $\mathbb Z_{(\ell)}$-coefficients. Discarding these terms, write the remaining polynomial as $\ell^aQ$, where $a$ is the least $\ell$-adic valuation of its nonzero coefficients. Thus, $Q$ is nonzero modulo $\ell$.

Every variable $x_j$ occurring in $Q$ satisfies $v_\ell(D_j)>a$. By \eqref{eq:definition-of-Dj}, this is equivalent to $(\ell-1)\ell^a\mid j$. Let $d=(\ell-1)\ell^a$. Since $Q$ is homogeneous of weight $n$, we have $d\mid n$. Let $m=n/d$. Then $Q\in\mathbb Z[x_d,x_{2d},\ldots,x_{md}]$.

We seek a finite \'etale morphism $g:T\rightarrow S$ for which $\ell^aQ(g_*\mathcal O_T)\ne0$. Let $q=\ell^{a+1}$, so that $\varphi(q)=d$. Recall that
\[
  \CH^\bullet(\mathscr B\mu_q)=\mathbb Z[t]/(qt),
\]
where $t$ is the first Chern class of the standard character. Consider the regular representation of $\mu_q$. Since each residue modulo $\ell$ occurs $\ell^a$ times among the weights $0,\ldots,q-1$, its Chern polynomial satisfies
\[
  \begin{aligned}
    \prod_{b=0}^{q-1}(1+btz)
    &\equiv\left(\prod_{b=0}^{\ell-1}(1+btz)\right)^{\ell^a}\\
    &\equiv\bigl(1-(tz)^{\ell-1}\bigr)^{\ell^a}\\
    &\equiv1-(tz)^d\pmod\ell.
  \end{aligned}
\]
In particular, its $d$th Chern class has order $q$.

To obtain nonzero Chern classes in degrees $d,2d,\ldots,md$, let $L>n$ and let $S=((\mathbb A_k^L\setminus\{0\})/\mu_q)^m$, where $\mu_q$ acts by scalars on $\mathbb A_k^L$. By localization,
\begin{equation}
  \label{eq:surface-test-chow}
  \CH^\bullet(S)=\mathbb Z[t_1,\ldots,t_m]/(qt_1,\ldots,qt_m,t_1^L,\ldots,t_m^L),
\end{equation}
where $t_\nu$ is the first Chern class of the line bundle associated to the standard character on the $\nu$th factor.

Let $g:T\rightarrow S$ be the disjoint union of the $m$ finite \'etale covers obtained by pulling back
\[
  \mathbb A^L_k\setminus\{0\}\rightarrow(\mathbb A^L_k\setminus\{0\})/\mu_q
\]
along the projections. Since each summand of $g_*\mathcal O_T$ is associated to the regular representation of $\mu_q$, the preceding computation gives
\[
  \begin{aligned}
    c_z(g_*\mathcal O_T)
    &\equiv\prod_{\nu=1}^m(1-t_\nu^dz^d)\\
    &\equiv\sum_{i=0}^m(-1)^i e_i(t_1^d,\ldots,t_m^d)z^{id}
    \pmod\ell,
  \end{aligned}
\]
where $e_i$ denotes the $i$th elementary symmetric polynomial.

Since $e_1(t_1^d,\ldots,t_m^d),\ldots,e_m(t_1^d,\ldots,t_m^d)$ are algebraically independent in $\mathbb F_\ell[t_1,\ldots,t_m]$ and $L>n$, the class $Q(g_*\mathcal O_T)$ is nonzero modulo $\ell$. Moreover, $\CH^n(S)$ is a free $\mathbb Z/\ell^{a+1}$-module with basis the monomials $t^\alpha$ of degree $n$. Thus, $Q(g_*\mathcal O_T)$ has order $\ell^{a+1}$, and
\[
  P(g_*\mathcal O_T)=\ell^aQ(g_*\mathcal O_T)\ne0\qquad\text{in }\CH^n(S)_{(\ell)}.
\]

The finite \'etale morphism $g:T\rightarrow S$ has degree
\[
  mq=\frac{n}{d}\ell^{a+1}=\frac{\ell}{\ell-1}n\leq 2n.
\]
Adding $2n-mq$ disjoint copies of $S$ gives a finite \'etale cover of degree $2n$. Along the corresponding morphism $S\rightarrow\mathscr B\Sigma_{2n}$, the permutation bundle $\mathcal V_{2n}$ pulls back to
\[
  g_*\mathcal O_T\oplus\mathcal O_S^{\oplus(2n-mq)}.
\]
Hence $P(\mathcal V_{2n})$ pulls back to $P(g_*\mathcal O_T)\ne0$. Conversely, by \eqref{eq:etale-chern-annihilator} applied to smooth approximations to $\mathscr B\Sigma_{2n}$, every element of $(D_jc_j\mid j\geq1)$ vanishes on $\mathcal V_{2n}$.

Since $E_g=[g_*\mathcal O_T]$ for every finite \'etale morphism $g:T\rightarrow S$, we have proved that
\[
  I_{\mathrm{dR}}=(D_jc_j\mid j\geq1).
\]
Moreover, by \Cref{prop:chow-etale-detection}, every polynomial in this ideal vanishes on the image of the unit map $u$. Conversely, by \eqref{eq:motivic-euler-derham}, every alternating de Rham class belongs to the image of $u$. Hence $I_{\mathrm{dR}}$ is also the ideal of universal polynomial relations among the Chern classes of elements in the image of $u$.

We now show that the ideal $I_{\mathrm{dR}}$ is also obtained by restricting to families with connected rational geometric fibers. Let $g:T\rightarrow S$ be a finite \'etale morphism of degree $r$. We construct a smooth projective morphism $f:X\rightarrow S$ with connected rational geometric fibers such that $c(E_f)=c(g_*\mathcal O_T)$.

Let $h\geq\max\{2,r\}$. The evaluation map $g^*(g_*\mathcal O_T)\twoheadrightarrow\mathcal O_T$ induces a closed immersion
\[
  T\hookrightarrow\mathbb P_S(g_*\mathcal O_T)
  \hookrightarrow\mathbb P_S(g_*\mathcal O_T\oplus\mathcal O_S^{\oplus(h+1-r)}),
\]
where the projective bundles parametrize $1$-dimensional quotients. Let $X$ be the blowup of the latter projective bundle along $T$ and let $f:X\rightarrow S$ be the structure morphism. \'Etale locally on $S$, the morphism $g$ splits into $r$ disjoint sections, whose images under the above closed immersion are $r$ coordinate points of $\mathbb P^h$. Thus $f$ is smooth and projective with connected rational geometric fibers.

\'Etale locally on $S$, let $H$ be the pullback of the hyperplane class and let $E_1,\ldots,E_r$ be the exceptional divisor classes. By the blowup formula \cite[Tag~0FUC]{StacksProject}, the odd de Rham cohomology vanishes, and $H^i,E_1^i,\ldots,E_r^i$ form a basis in degree $2i$ for $1\leq i\leq h-1$. In degrees $0$ and $2h$, the respective bases are $1$ and $H^h$. Since $H$ is globally defined and the descent data permute the exceptional divisors according to the corresponding sections of $T$, we have
\[
  \mathcal H_{\mathrm{dR}}^{2i}(X/S)\cong
  \begin{cases}
    \mathcal O_S,&i=0,h,\\
    \mathcal O_S\oplus g_*\mathcal O_T,&1\leq i\leq h-1.
  \end{cases}
\]
Thus,
\[
  \begin{aligned}
    E_f&=(h+1)[\mathcal O_S]+(h-1)[g_*\mathcal O_T],\\
    c(E_f)&=c(g_*\mathcal O_T)^{h-1}.
  \end{aligned}
\]

By \eqref{eq:etale-chern-annihilator}, every positive Chern class of $g_*\mathcal O_T$ is torsion. Since there are only finitely many monomials of weight at most $\dim S$, the positive-degree part of the subring of $\CH^\bullet(S)$ generated by these Chern classes is finite. Hence $c(g_*\mathcal O_T)$ has finite multiplicative order in $\CH^\bullet(S)^\times$. Choosing $h\geq\max\{2,r\}$ congruent to $2$ modulo this order gives $c(E_f)=c(g_*\mathcal O_T)$, as desired.

Finally, we show that $D_j$ is the least positive integer annihilating $c_j(E_f)$ for all families of connected rational surfaces. Fix $j>0$ and a prime $\ell$ with $\ell-1\mid j$. Let $a=v_\ell(j)$, $q=\ell^{a+1}$, $d=(\ell-1)\ell^a$ and $s=j/d$.

Let $\mu_q$ act on $\mathbb P_k^2$ by $\zeta\cdot[x:y:z]=[\zeta x:y:z]$. Choose distinct $a_1,\ldots,a_s\in k$. The points $[1:1:a_i]$ have pairwise disjoint free $\mu_q$-orbits. Let $Y$ be the blowup of $\mathbb P_k^2$ along the union of these orbits, with the induced action of $\mu_q$. For each orbit, the corresponding exceptional divisor classes span a copy of the regular representation of $\mu_q$ in $H_{\mathrm{dR}}^2(Y/k)$.

Let $L>j$ and let $g:T\rightarrow S$ be the $\mu_q$-torsor
\[
  \mathbb A_k^L\setminus\{0\}\rightarrow(\mathbb A_k^L\setminus\{0\})/\mu_q.
\]
Let $X=(T\times_k Y)/\mu_q$ be the quotient by the diagonal action and let $f:X\rightarrow S$ be the structure morphism. Since each orbit is a copy of $\mu_q$, the centers of the blowup descend to $s$ disjoint copies of $T$ in the projective bundle $(T\times_k\mathbb P_k^2)/\mu_q$. Thus, $X$ is the blowup along these copies of $T$, and $f$ is smooth and projective with connected rational surfaces as geometric fibers.

By the preceding description of the de Rham cohomology of a blowup, we have
\[
  E_f=3[\mathcal O_S]+s[g_*\mathcal O_T].
\]
Hence,
\[
  \begin{aligned}
    c_z(E_f)&=c_z(g_*\mathcal O_T)^s\\
    &\equiv(1-t^dz^d)^s\pmod\ell.
  \end{aligned}
\]
Since $sd=j$, we obtain $c_j(E_f)\equiv(-1)^st^j\pmod\ell$. By \eqref{eq:surface-test-chow} with $m=1$, $\CH^j(S)$ is cyclic of order $q$ generated by $t^j$. Thus $c_j(E_f)$ has order $q=\ell^{1+v_\ell(j)}$. Varying $\ell$ proves the assertion.
\end{proof}

\begin{remark}
The degree $2n$ in \Cref{thm:intro-derham-annihilator} is optimal whenever $n$ is a power of $2$. Indeed, let $n=2^a$. By \Cref{thm:intro-derham-annihilator}, the polynomial $(D_n/2)c_n$ does not belong to $I_{\mathrm{dR}}$. We claim that
\[
  \frac{D_n}{2}c_n(\mathcal V_{2n-1})=0\qquad\text{in }\CH^n(\mathscr B\Sigma_{2n-1}).
\]
Restricting along $\Sigma_r\subseteq\Sigma_{2n-1}$ gives the same vanishing for $\mathcal V_r$ whenever $1\leq r<2n$. For $n=1$, the claim follows from the triviality of $\mathcal V_1$.

Suppose $n\geq2$. Since $D_nc_n(\mathcal V_{2n-1})=0$, it suffices to work with $\mathbb Z_{(2)}$-coefficients. The subgroup $\Sigma_n\times\Sigma_{n-1}\subseteq\Sigma_{2n-1}$ has odd index $\binom{2n-1}{n}$, so restriction to this subgroup is injective by the projection formula. The permutation bundle restricts to the direct sum of the pullbacks of $\mathcal V_n$ and $\mathcal V_{n-1}$ from the two factors. Since $\mathcal V_n$ contains a trivial line bundle, the Whitney sum formula gives
\[
  c_n(\mathcal V_{2n-1})\longmapsto
  \sum_{j=1}^{n-1}c_j(\mathcal V_n)c_{n-j}(\mathcal V_{n-1}).
\]
For $1\leq j<n$, we have $v_2(D_j)=1+v_2(j)\leq a=v_2(D_n/2)$. Thus, by \eqref{eq:etale-chern-annihilator}, multiplication by $D_n/2$ annihilates each summand, proving the claim.
\end{remark}

\begin{remark}
\label{rem:maillot-rossler}
For smooth projective families $f:X\rightarrow S$ of connected rational surfaces as in \Cref{thm:intro-derham-annihilator}, the odd de Rham cohomology vanishes and the zeroth and fourth de Rham cohomology bundles are trivial. Thus, $c(E_f)=c(\mathcal H_{\mathrm{dR}}^2(X/S))$. For $j>0$, by \Cref{thm:intro-derham-annihilator}, the least positive integer annihilating $c_j(\mathcal H_{\mathrm{dR}}^2(X/S))$ for all such families is $D_j$. This proves the conjecture of Maillot and R\"ossler \cite[Conjecture~1.1]{MaillotRosslerGaussManin} for these families and halves their proposed bound for even $j>0$.
\end{remark}

Since $c_n(E_f)$ is the Schur class corresponding to a single column of length $n$, it is natural to determine the least positive integer annihilating an arbitrary Schur class. For a partition $\lambda$ of $n$ with conjugate partition $\lambda'$, the dual Jacobi--Trudi identity gives
\[
  s_\lambda(E_f)=\det\bigl(c_{\lambda'_i-i+j}(E_f)\bigr)_{1\leq i,j\leq\lambda_1},
\]
where $c_0=1$ and $c_i=0$ for $i<0$.

Recall that a rim hook of length $d$ is an edge-connected skew Young diagram consisting of $d$ boxes and containing no $2\times2$ square. We may remove a rim hook from a Young diagram if the remaining boxes form a Young diagram. The $d$-core of $\lambda$ is obtained by successively removing rim hooks of length $d$ until no further removal is possible. It is independent of the order of removal.

\begin{corollary}
\label{cor:schur-orders}
Let $\lambda$ be a nonempty partition of $n$. Let $D_\lambda$ be the least positive integer annihilating $s_\lambda(E_f)$ in $\CH^n(S)$ for every smooth projective morphism $f:X\rightarrow S$ as in \Cref{thm:intro-derham-annihilator}. For every prime $\ell$ and every $a\geq0$, we have
\[
  \ell^{a+1}\mid D_\lambda
  \quad\Longleftrightarrow\quad
  \lambda\text{ has empty }(\ell-1)\ell^a\text{-core}.
\]
The same integer $D_\lambda$ is obtained by restricting to families with connected rational geometric fibers and allowing the relative dimension to vary.
\end{corollary}

\begin{proof}
Fix a prime $\ell$ and let $d=(\ell-1)\ell^a$. By \eqref{eq:definition-of-Dj}, we have $\ell^{a+1}\mid D_j$ if and only if $d\mid j$. By \Cref{thm:intro-derham-annihilator}, the quotient $\mathbb Z[c_1,c_2,\ldots]/I_{\mathrm{dR}}$ is additively the direct sum of the cyclic groups generated by the monomials $c^\alpha$, including the infinite cyclic group generated by $1$. Each nonconstant monomial $c^\alpha$ has order $\gcd\{D_j:\alpha_j>0\}$. Thus, only monomials in $c_d,c_{2d},\ldots$ can have order divisible by $\ell^{a+1}$.

To isolate these monomials in the dual Jacobi--Trudi determinant, we set $c_j=0$ whenever $d\nmid j$. Since the complete homogeneous symmetric functions $h_1,h_2,\ldots$ are algebraically independent, we may replace $c_{di}$ by $h_i$ for every $i>0$ without changing any of the surviving coefficients. The resulting determinant is obtained from the Jacobi--Trudi determinant of $s_{\lambda'}$ by the substitution
\[
  h_j\longmapsto
  \begin{cases}
    h_{j/d}&\text{if }d\mid j,\\
    0&\text{otherwise}.
  \end{cases}
\]
By Littlewood's factorization theorem \cite[Theorem~1.3]{Albion2025}, this determinant vanishes if $\lambda'$ has nonempty $d$-core. Otherwise, it is, up to sign, a product of Schur functions. For $d=1$, this follows immediately since the substitution is the identity. Transposition preserves rim hooks, so $\lambda$ and $\lambda'$ have empty $d$-core simultaneously.

If $\lambda$ has nonempty $d$-core, every monomial occurring in $s_\lambda$ involves some $c_j$ with $d\nmid j$. Hence, $v_\ell(D_\lambda)\leq a$.

Conversely, suppose that $\lambda$ has empty $d$-core. Since the Schur functions form an integral basis of the ring of symmetric functions, each Schur function remains nonzero modulo $\ell$. Their product is therefore nonzero in $\mathbb F_\ell[h_1,h_2,\ldots]$. Thus, some monomial in $c_d,c_{2d},\ldots$ occurs in $s_\lambda$ with coefficient prime to $\ell$. The projection of $s_\lambda$ to the cyclic group generated by this monomial has order divisible by $\ell^{a+1}$. Hence, $\ell^{a+1}\mid D_\lambda$.

The assertion for families with connected rational geometric fibers follows from the equality of ideals in \Cref{thm:intro-derham-annihilator}.
\end{proof}

\begin{example}[Schur classes in codimension $6$]
We illustrate how \Cref{cor:schur-orders} determines the order of a Schur class from its Young diagram. Although all partitions of $6$ give Schur classes of the same codimension, their orders in $\mathbb Z[c_1,c_2,\ldots]/I_{\mathrm{dR}}$ can be $2$, $12$, or $252$.

Indeed, for a partition of $6$ to have empty $d$-core, we must have $d\mid6$. Among the divisors of $6$, only $1$, $2$, and $6$ are of the form $d=(\ell-1)\ell^a$. The corresponding prime powers are
\[
  \begin{array}{c|ccc}
    d & 1 & 2 & 6\\ \hline
    \ell^{a+1} & 2 & 3,4 & 7,9
  \end{array}
\]
Every partition has empty $1$-core. Thus, it remains to determine whether its Young diagram can be emptied by removing dominoes and whether it is itself a rim hook of length $6$.
\begingroup
\ytableausetup{boxsize=1.35em,centertableaux}
\[
  \begin{array}{ccc}
    \begin{ytableau}
      3\\
      3\\
      2\\
      2\\
      1\\
      1
    \end{ytableau}
    &\begin{ytableau}
      3 & 3\\
      2 & 2\\
      1 & 1
    \end{ytableau}
    &\ydiagram{3,2,1}
  \end{array}
\]
\endgroup
The column and the rectangle can both be emptied by successively removing dominoes in the indicated order. Only the column is itself a rim hook of length $6$. The staircase admits neither removal. Hence,
\[
  \begin{aligned}
    D_{(1^6)}&=4\cdot9\cdot7=252,\\
    D_{(2,2,2)}&=4\cdot3=12,\\
    D_{(3,2,1)}&=2.
  \end{aligned}
\]
\end{example}

\subsection{Integral refinements of Mumford's relations}
\label{subsec:derham-curves}

For $g\geq2$, Mumford's relations \cite[Corollary~5.3 and equation~(5.4)]{Mumford1983} give
\[
  c(\mathbb E_g)c(\mathbb E_g^\vee)=1,\qquad
  \operatorname{ch}_{2m}(\mathbb E_g)=0\quad(m\geq1)
  \qquad\text{in }\CH^\bullet(\mathscr M_{g,k})_{\mathbb Q}.
\]
To bound the order of $\lambda_g^2$ in integral Chow, we refine the first relation in every codimension.

Let $\pi:C\rightarrow S$ be a smooth projective family of geometrically connected curves of genus $g$ over a smooth separated finite-type $k$-scheme $S$, with Hodge bundle $\mathbb E$. By the formula for $-E_\pi$ at the beginning of this section and \Cref{thm:derham-polynomial-relations,thm:intro-derham-annihilator}, we have
\begin{equation}
  \label{eq:integral-mumford-chern}
  \frac{n_i}{2}c_{2i}(\mathbb E\oplus\mathbb E^\vee)
  =D_{2i}c_{2i}(-E_\pi)=0
  \qquad(1\leq i\leq g).
\end{equation}
For the second relation, the Newton class $\mathsf N_{2m}(\mathbb E)$ is an integral lift of $(2m)!\operatorname{ch}_{2m}(\mathbb E)$. To bound its order, we apply Newton's identities to \eqref{eq:integral-mumford-chern}.

For a vector bundle $\mathcal V$ with Chern roots $x_a$, write $\mathsf N_j(\mathcal V)=\sum_a x_a^j$. Taking the logarithmic derivative of $c_t(\mathcal V)=\prod_a(1+x_at)$ gives Newton's identities \cite[Example~3.2.3]{Fulton}
\begin{equation}
  \label{eq:chow-newton-identity}
  \frac{t\frac{d}{dt}c_t(\mathcal V)}{c_t(\mathcal V)}
  =\sum_{j\geq1}(-1)^{j-1}\mathsf N_j(\mathcal V)t^j.
\end{equation}
Since $c_t$ is multiplicative in short exact sequences and has constant term $1$, each $\mathsf N_j$ defines an additive map from $K_0$ to integral Chow.

Fix a prime $\ell$ and work in $\CH^\bullet(S)_{(\ell)}$. Since $v_\ell(D_{2i})\leq1+v_\ell(2i)$, we have
\[
  \ell\cdot 2i\cdot c_{2i}(\mathbb E\oplus\mathbb E^\vee)=0
  \qquad(i\geq1).
\]
Moreover, the odd Chern classes of $\mathbb E\oplus\mathbb E^\vee$ vanish. Thus, by Newton's identities \eqref{eq:chow-newton-identity},
\[
  \sum_{j\geq1}(-1)^{j-1}\ell\,\mathsf N_j(\mathbb E\oplus\mathbb E^\vee)t^j
  =\frac{\ell t\frac{d}{dt}c_t(\mathbb E\oplus\mathbb E^\vee)}
  {c_t(\mathbb E\oplus\mathbb E^\vee)}=0.
\]
Furthermore, if $\ell-1\nmid 2i$, then $\ell\nmid D_{2i}$, so \eqref{eq:integral-mumford-chern} gives $c_{2i}(\mathbb E\oplus\mathbb E^\vee)=0$. Hence $c_t(\mathbb E\oplus\mathbb E^\vee)$ is a polynomial in $t^{\ell-1}$. Applying \eqref{eq:chow-newton-identity} again gives $\mathsf N_j(\mathbb E\oplus\mathbb E^\vee)=0$ whenever $\ell-1\nmid j$. Varying $\ell$, we obtain
\begin{equation}
  \label{eq:integral-mumford-newton}
  \left(\prod_{\substack{\ell\ \mathrm{prime}\\\ell-1\mid j}}\ell\right)
  \mathsf N_j(\mathbb E\oplus\mathbb E^\vee)=0
  \qquad\text{in }\CH^j(S)\qquad(j>0).
\end{equation}
Since $\mathsf N_{2m}(\mathbb E^\vee)=\mathsf N_{2m}(\mathbb E)$, additivity of Newton classes and the von Staudt--Clausen theorem give
\begin{equation}
  \label{eq:integral-mumford-hodge-newton}
  2\operatorname{denom}(B_{2m})\,\mathsf N_{2m}(\mathbb E)=0
  \qquad\text{in }\CH^{2m}(S)\qquad(m\geq1).
\end{equation}

The relations \eqref{eq:integral-mumford-chern}, \eqref{eq:integral-mumford-newton}, and \eqref{eq:integral-mumford-hodge-newton} also hold for smooth proper families of geometrically connected curves. Indeed, for $g\geq2$, the relative dualizing sheaf is relatively ample. For $g=1$, we may replace the family by its relative Jacobian, whose Hodge bundle is isomorphic to $\mathbb E$ by relative duality. For $g=0$, the assertions are immediate.

\begin{proof}[Proof of \Cref{cor:integral-mumford}]
Applying \eqref{eq:integral-mumford-chern} and \eqref{eq:integral-mumford-hodge-newton} to smooth quasi-projective approximations to $\mathscr M_{g,k}$ gives the desired relations in integral Chow. Over $\mathbb C$, applying the cycle class map gives the corresponding relations in integral Betti cohomology.

It remains to prove that the coefficients $n_i/2$ and $2\operatorname{denom}(B_{2m})$ are optimal. For this, it suffices to establish optimality in integral Betti cohomology over $\mathbb C$. Indeed, any integral polynomial relation among the Hodge classes on $\mathscr M_{g,k}$ also holds on $\mathscr M_{g,\mathbb C}$. To see this, choose a smooth quasi-projective approximation to $\mathscr M_g$ over $\mathbb Q$ in the relevant codimension. Since the Hodge bundle is defined over $\mathbb Q$, a rational equivalence establishing the relation over $k$ descends to a finitely generated subfield of $k$. Choosing an embedding of this subfield into $\mathbb C$ gives the desired relation.

To prove sharpness of $n_i/2$ for $i\geq2$, take $g=i$. Then
\[
  c_{2i}(\mathbb E_i\oplus\mathbb E_i^\vee)=(-1)^i\lambda_i^2,
\]
which has order $n_i/2$ in integral Betti cohomology by
\eqref{eq:integral-mumford-chern} and \Cref{prop:cyclic-hodge-order}.

For an odd prime $\ell$ with $\ell-1\mid 2m$, take the genus-$(\ell-1)$ curve with $\mu_\ell$-action in the proof of \Cref{prop:cyclic-hodge-order}. Each Hodge weight is prime to $\ell$, so its $2m$th power is $1$ modulo $\ell$. Thus, as in \eqref{eq:cyclic-hodge-weights}, the pullback of $\mathsf N_{2m}(\mathbb E_{\ell-1})$ to $\mathscr B\mu_\ell$ is $(\ell-1)z^{2m}$ and has order $\ell$, where $z$ is the first Chern class of the standard character.

At $2$, consider the $\mu_4$-action on the genus-$3$ curve in the proof of \Cref{prop:cyclic-hodge-order}. Since the involution is hyperelliptic, all $3$ Hodge weights are odd. Their $2m$th powers sum to $3$ modulo $4$, so the pullback of $\mathsf N_{2m}(\mathbb E_3)$ to $\mathscr B\mu_4$ has order $4$.

Thus, every integer annihilating $\mathsf N_{2m}(\mathbb E_g)$ for all $g\geq2$ is divisible by
\[
  4\prod_{\substack{\ell>2\ \mathrm{prime}\\\ell-1\mid 2m}}\ell
  =2\operatorname{denom}(B_{2m}).
\]
Finally, since
\[
  c_2(\mathbb E_g\oplus\mathbb E_g^\vee)=-\mathsf N_2(\mathbb E_g),
\]
the case $m=1$ also proves sharpness of $n_1/2=2\operatorname{denom}(B_2)=12$ for $c_2(\mathbb E_g\oplus\mathbb E_g^\vee)$.
\end{proof}

We now return to the order of $\lambda_g^m$.

\begin{corollary}
\label{cor:curves-derham-chow-order}
Let $k$ be a field of characteristic $0$, let $g\geq2$, and let $\mathcal H_g$ be the de Rham bundle on $\mathscr M_{g,k}$. The following orders hold in integral Chow over $k$ and in integral Betti cohomology over $\mathbb C$.
\begin{enumerate}[label=\textup{(\roman*)}]
\item For every $m\geq2$, the class $\lambda_g^m$ has order $n_g/2$.
\item For every $m\geq1$, the class $c_{2g}(\mathcal H_g)^m$ has order $n_g/2$.
\end{enumerate}
\end{corollary}

\begin{proof}
Taking $i=g$ in \Cref{cor:integral-mumford} gives
\[
  0=\frac{n_g}{2}c_{2g}(\mathbb E_g\oplus\mathbb E_g^\vee)
  =(-1)^g\frac{n_g}{2}\lambda_g^2\qquad\text{in }\CH(\mathscr M_{g,k}),
\]
and applying the cycle class map gives the same in cohomology.
Hence $(n_g/2)\lambda_g^m=0$ for every $m\geq2$.
The lower bound in Betti cohomology follows from \Cref{prop:cyclic-hodge-order} and
hence in Chow over $\mathbb C$. By the descent argument in the proof of
\Cref{cor:integral-mumford}, it also holds in Chow over $k$. This proves \textup{(i)}.
The assertion (ii) follows from the identity
\[
  c_{2g}(\mathcal H_g)^m=(-1)^{gm}\lambda_g^{2m}.
\]
\end{proof}

\section{The order of $\lambda_g$ in $\mathscr M_g$}

Let $k$ be a field of characteristic $0$ and let $g\geq2$. By \Cref{cor:curves-derham-chow-order}, $\lambda_g^2$ has order $n_g/2$. Pulling back the upper bound of \Cref{cor:universal-upper} along the Torelli morphism, we obtain
\begin{equation}
  \label{eq:curves-chow-first-power-bounds}
  \frac{n_g}{2}\mid\ord_{\CH^g(\mathscr M_{g,k})}(\lambda_g)\mid n_g.
\end{equation}
It remains to improve the upper bound by a factor of $2$.

We now consider the construction of \Cref{subsec:five-torsion-upper-bound} in our
current setting. Let $h:\mathscr R\rightarrow\mathscr M_{g,k}$ be the finite \'etale cover parametrizing nonzero $5$-torsion points of the universal Jacobian $\mathscr J$ modulo the involution $P\mapsto-P$. Let $\mathcal L$ be the sign line bundle of the double cover $\mathscr J[5]\setminus0\rightarrow\mathscr R$, and let $a_j=h_*c_1(\mathcal L)^j$. By \Cref{lem:signed-pairing}, we have
\[
  \frac{5^{2g}-1}{2}\lambda_g=-\sum_{j=1}^g\lambda_{g-j}a_j
  \qquad\text{in }\CH^g(\mathscr M_{g,k})_{(2)}.
\]
Since $v_2((5^{2g}-1)/2)=v_2(n_g/2)$, for our proof to flow as it did in \Cref{subsec:five-torsion-upper-bound} we need
$a_j=0$ in $\CH^j(\mathscr M_{g,k})_{(2)}$ for every $j>0$.
The integral Mumford relations \eqref{eq:integral-mumford-newton} give
\[
  2\mathsf N_j(\mathbb E_g\oplus\mathbb E_g^\vee)=0
  \qquad\text{in }\CH^j(\mathscr M_{g,k})_{(2)},
\]
and so it suffices to prove
\[
  a_j=2\mathsf N_j(\mathbb E_g\oplus\mathbb E_g^\vee).
\]
We will in fact prove this result for every principally polarized abelian scheme.

\begin{theorem}
\label{thm:sign-line-newton}
Let $k$ be a field of characteristic $0$, and let $A\rightarrow S$ be a principally polarized abelian scheme of relative dimension $g\geq1$ over a smooth quasi-projective $k$-scheme $S$, with Hodge bundle $\mathbb E$. Let
\[
  h:R=(A[5]\setminus0)/\{\pm1\}\rightarrow S
\]
be the structure morphism, and let $\mathcal L$ be the sign line bundle of the double cover $A[5]\setminus0\rightarrow R$. For every $j>0$, we have
\[
  h_*c_1(\mathcal L)^j=2\mathsf N_j(\mathbb E\oplus\mathbb E^\vee)
  \qquad\text{in }\CH^j(S)_{(2)}.
\]
\end{theorem}

\subsection{Bott classes and the \texorpdfstring{$5$}{5}-torsion subgroup scheme}
\label{subsec:five-torsion-bott}

Let $A\rightarrow S$ be as in \Cref{thm:sign-line-newton}. To relate $h_*c_1(\mathcal L)^j$ to the Newton classes of $\mathbb E\oplus\mathbb E^\vee$, we first seek a vector bundle on $S$ arising naturally from $\mathcal L$ whose class in $K$-theory can be expressed in terms of $\mathbb E$.

Recall that $\mathcal L$ is the anti-invariant summand of the direct image of the structure sheaf along the double cover $A[5]\setminus0\rightarrow R$. Thus, letting $f:A[5]\rightarrow S$ be the structure morphism and accounting for the zero section, we obtain
\[
  f_*\mathcal O_{A[5]}\cong\mathcal O_S\oplus h_*\mathcal O_R\oplus h_*\mathcal L.
\]
The advantage of considering $f_*\mathcal O_{A[5]}$ is that $A[5]$ is the inverse image of the zero section under multiplication by $5$ on $A$. This suggests computing $[f_*\mathcal O_{A[5]}]$ using a description of the structure sheaf of the zero section that is compatible with pullback along multiplication by $5$.

Let $e^\vee:S\rightarrow A^\vee$ be the zero section of the dual abelian scheme, let $\mathcal P$ be the Poincar\'e bundle on $A\times_S A^\vee$, and let $q$ be the second projection. Since every nontrivial algebraically trivial line bundle on an abelian variety has vanishing cohomology, $Rq_*\mathcal P$ is supported on the zero section. More precisely, the relative Fourier--Mukai formula \cite[Theorem~27.243]{GoertzWedhorn2023} gives
\[
  Rq_*\mathcal P\cong e^\vee_*\bigl((\det\mathbb E)^{-1}\bigr)[-g].
\]

Multiplication by $5$ on $A^\vee$ corresponds to taking fifth tensor powers of line bundles. Hence, by the universal property of the Poincar\'e bundle, we have $(1\times[5])^*\mathcal P\cong\mathcal P^{\otimes5}$. The inverse image of the zero section under multiplication by $5$ is $A^\vee[5]$, which the principal polarization identifies with $A[5]$. Thus, both squares in the following diagram are Cartesian.
\[
  \begin{tikzcd}[ampersand replacement=\&,column sep=4em,row sep=2.5em]
    A\times_S A^\vee \arrow[r,"q"] \arrow[d,"1\times{[5]}"'] \&
    A^\vee \arrow[d,"{[5]}"] \&
    A[5] \arrow[l,hook,"i"'] \arrow[d,"f"] \\
    A\times_S A^\vee \arrow[r,"q"'] \&
    A^\vee \&
    S \arrow[l,hook,"e^\vee"]
  \end{tikzcd}
\]
Applying flat base change to the two squares and using the Fourier--Mukai formula, we obtain
\[
  \begin{aligned}
    Rq_*(\mathcal P^{\otimes5})
    &\cong [5]^*Rq_*\mathcal P\\
    &\cong [5]^*e^\vee_*\bigl((\det\mathbb E)^{-1}\bigr)[-g]\\
    &\cong i_*f^*\bigl((\det\mathbb E)^{-1}\bigr)[-g].
  \end{aligned}
\]
Let $p:A\times_S A^\vee\rightarrow S$ be the structure morphism and let $p_!$ denote pushforward in $K$-theory. Pushing forward to $S$ and applying the projection formula for $f$, we obtain
\begin{equation}
  \label{eq:poincare-pushforwards}
  \begin{aligned}
    p_![\mathcal P]&=(-1)^g[\det\mathbb E]^{-1},\\
    p_![\mathcal P^{\otimes5}]&=(-1)^g[\det\mathbb E]^{-1}[f_*\mathcal O_{A[5]}].
  \end{aligned}
\end{equation}

To express $[f_*\mathcal O_{A[5]}]$ in terms of $\mathbb E$, it therefore suffices to compute $p_![\mathcal P^{\otimes5}]$ from $p_![\mathcal P]$. Recall that the fifth Adams operation $\psi^5$ on $K$-theory satisfies $\psi^5([\mathcal N])=[\mathcal N^{\otimes5}]$ for every line bundle $\mathcal N$. Thus, we would like to compare $p_!(\psi^5([\mathcal P]))$ with $\psi^5(p_![\mathcal P])$.

The Adams--Riemann--Roch theorem relates these two classes through the fifth Bott class of the relative cotangent bundle $\Omega_p^1$. Recall that the fifth Bott class of a line bundle $\mathcal N$ is
\[
  \theta^5(\mathcal N)=1+[\mathcal N]+[\mathcal N]^2+[\mathcal N]^3+[\mathcal N]^4.
\]
For an arbitrary vector bundle, the fifth Bott class is determined by the splitting principle and the identity $\theta^5(\mathcal V\oplus\mathcal W)=\theta^5(\mathcal V)\theta^5(\mathcal W)$.

\begin{lemma}
\label{lem:five-torsion-bott}
In $K_0(S)[1/5]$, we have $[f_*\mathcal O_{A[5]}]=\theta^5(\mathbb E\oplus\mathbb E^\vee)$.
\end{lemma}

\begin{proof}
By the Adams--Riemann--Roch theorem \cite[Theorem~2.2]{MaillotRossler2008}, the following diagram commutes.
\[
  \begin{tikzcd}[ampersand replacement=\&,column sep=4em,row sep=3em]
    K_0(A\times_S A^\vee)[1/5] \arrow[r,"\psi^5"] \arrow[d,"p_!"'] \&
    K_0(A\times_S A^\vee)[1/5] \arrow[d,"{p_!(\theta^5(\Omega_p^1)^{-1}\cdot -)}"]\\
    K_0(S)[1/5] \arrow[r,"\psi^5"'] \& K_0(S)[1/5]
  \end{tikzcd}
\]
Applying \eqref{eq:hodge-identities} to both factors of $A\times_S A^\vee$ and using the principal polarization $A\cong A^\vee$, we obtain $\Omega_p^1\cong p^*(\mathbb E\oplus\mathbb E)$. Hence, $\theta^5(\Omega_p^1)=p^*(\theta^5(\mathbb E)^2)$. By commutativity of the above diagram, the projection formula, and \eqref{eq:poincare-pushforwards}, we obtain
\[
  \begin{aligned}
    (-1)^g[\det\mathbb E]^{-5}
    &=\psi^5(p_![\mathcal P])\\
    &=p_!\bigl(\theta^5(\Omega_p^1)^{-1}\psi^5([\mathcal P])\bigr)\\
    &=p_!\bigl(p^*(\theta^5(\mathbb E)^{-2})[\mathcal P^{\otimes5}]\bigr)\\
    &=\theta^5(\mathbb E)^{-2}p_![\mathcal P^{\otimes5}]\\
    &=(-1)^g\theta^5(\mathbb E)^{-2}[\det\mathbb E]^{-1}[f_*\mathcal O_{A[5]}].
  \end{aligned}
\]
Since $\theta^5(\mathcal N^{-1})=[\mathcal N]^{-4}\theta^5(\mathcal N)$ for a line bundle $\mathcal N$, the splitting principle gives $\theta^5(\mathbb E^\vee)=[\det\mathbb E]^{-4}\theta^5(\mathbb E)$. Consequently,
\[
  \begin{aligned}
    [f_*\mathcal O_{A[5]}]
    &=[\det\mathbb E]^{-4}\theta^5(\mathbb E)^2\\
    &=\theta^5(\mathbb E^\vee)\theta^5(\mathbb E)\\
    &=\theta^5(\mathbb E\oplus\mathbb E^\vee).
  \end{aligned}
\]
\end{proof}

By \Cref{lem:five-torsion-bott}, the fifth Bott class of $\mathbb E\oplus\mathbb E^\vee$ is determined by $A[5]$. We would like to recover $2\mathsf N_j(\mathbb E\oplus\mathbb E^\vee)$ from this class.

Let $\mathcal W$ be a vector bundle of rank $r$ on a smooth scheme $X$ over a field. By the splitting principle \cite[\S3.2, p.~51]{Fulton}, we may assume that $\mathcal W$ admits a filtration with successive line bundle quotients $\mathcal L_i$. Let $x_i=c_1(\mathcal L_i)$. Expanding $\theta^5(\mathcal W)=\prod_{i=1}^r\sum_{m=0}^4[\mathcal L_i]^m$ gives the tensor products $\bigotimes_i\mathcal L_i^{\otimes m_i}$ with $0\leq m_i\leq4$. Since each value of $m_i$ occurs $5^{r-1}$ times, we divide the $j$th Newton class by $5^r$ to make the coefficient of $x_i^j$ independent of $r$. Thus, for $j>0$, we have in $\CH^j(X)[1/5]$
\begin{equation}
  \label{eq:bott-power-sum}
  5^{-r}\mathsf N_j\bigl(\theta^5(\mathcal W)\bigr)
  =\frac1{5^r}\sum_{m_1,\ldots,m_r=0}^4(m_1x_1+\cdots+m_rx_r)^j
  =T_j(x_1,\ldots,x_r),
\end{equation}
where the middle expression defines the symmetric polynomial $T_j$. We write $T_j(\mathcal W)$ for its value on the Chern roots of $\mathcal W$.

Recall that our goal is to recover $2\mathsf N_j(\mathbb E\oplus\mathbb E^\vee)$. If $x_1,\ldots,x_g$ are the Chern roots of $\mathbb E$, then for odd $j$ we have $\mathsf N_j(\mathbb E\oplus\mathbb E^\vee)=\sum_{i=1}^g(x_i^j+(-x_i)^j)=0$. We therefore consider positive even $j$ first.

Let $p_d=\sum_{i=1}^r x_i^d$ for $d>0$. The first indication that we can recover twice the Newton classes comes from the coefficient of $x_i^j$ in $T_j$. Indeed, for positive even $j$, we have
\[
  \frac15\sum_{m=0}^4m^j\equiv\frac15(1^j+3^j)\equiv2\pmod4.
\]
However, to determine the coefficient of $p_j$ when we express $T_j$ in terms of power sums, we must also account for the mixed monomials in $T_j$.

For instance, consider $j=2$. Since $\frac15\sum_{m=0}^4m=2$ and $\frac15\sum_{m=0}^4m^2=6$, we have
\[
  \begin{aligned}
    T_2
    &=6\sum_i x_i^2+4\sum_{i\ne k}x_ix_k\\
    &=6p_2+4(p_1^2-p_2)\\
    &=2p_2+4p_1^2.
  \end{aligned}
\]
Thus, the contribution of the mixed monomials to the coefficient of $p_2$ is divisible by $4$. Moreover, since $\mathsf N_1(\mathbb E\oplus\mathbb E^\vee)=0$, by \eqref{eq:bott-power-sum} we obtain
\[
  5^{-2g}\mathsf N_2\bigl(\theta^5(\mathbb E\oplus\mathbb E^\vee)\bigr)
  =2\mathsf N_2(\mathbb E\oplus\mathbb E^\vee).
\]

It is essential here that we recover twice the Newton class. Indeed, for the universal Jacobian, multiplying the identity in \Cref{thm:sign-line-newton} by another factor of $2$ and applying the integral Mumford relations would give only $2a_j=0$, which already follows from the triviality of $\mathcal L^{\otimes2}$.

More generally, we can express the coefficient of $p_j$ in terms of the Bernoulli number $B_j$ for every positive even $j$.

\begin{lemma}
\label{lem:bott-power-sums}
For every positive even $j$, we have
\begin{equation}
  \label{eq:tj-equality}
  T_j=\frac{(5^j-1)B_j}{j}p_j+4R_j(p_1,\ldots,p_{j-1}),
  \qquad v_2\left(\frac{(5^j-1)B_j}{j}\right)=1,
\end{equation}
where $R_j\in\mathbb Z_{(2)}[p_1,\ldots,p_{j-1}]$ has constant term $0$. For every positive odd $j$, we have
\[
  T_j\in 2p_1\mathbb Z_{(2)}[p_1,\ldots,p_j].
\]
\end{lemma}

\begin{proof}
To express $T_j$ in terms of the power sums, we first separate the variables $x_1,\ldots,x_r$ in $(m_1x_1+\cdots+m_rx_r)^j$ by taking the exponential generating function. Let $T_0=1$. Working with formal power series over $\mathbb Q$, we obtain
\[
  \begin{aligned}
    \sum_{j\geq0}T_j\frac{t^j}{j!}
    &=\frac1{5^r}\sum_{m_1,\ldots,m_r=0}^4e^{(m_1x_1+\cdots+m_rx_r)t}\\
    &=\prod_{i=1}^r\left(\frac15\sum_{m=0}^4e^{mx_it}\right)
    =\prod_{i=1}^r\frac{e^{5x_it}-1}{5(e^{x_it}-1)}.
  \end{aligned}
\]
Taking logarithms turns the product into a sum over $i$, so the coefficient of $t^j$ in the logarithm is a multiple of $p_j$. To compute this multiple, recall that $z/(e^z-1)=\sum_{j\geq0}B_jz^j/j!$. Since $B_1=-1/2$ and $B_j=0$ for odd $j>1$, we have
\[
  \begin{aligned}
    \frac{d}{dz}\log\frac{e^{5z}-1}{5(e^z-1)}
    &=4+\frac5{e^{5z}-1}-\frac1{e^z-1}\\
    &=2+\sum_{m\geq1}(5^{2m}-1)B_{2m}\frac{z^{2m-1}}{(2m)!}.
  \end{aligned}
\]
The logarithm has constant term $0$. Integrating, substituting $z=x_it$, and summing over $i$, we obtain
\begin{equation}
  \label{eq:bott-exponential}
  \sum_{j\geq0}T_j\frac{t^j}{j!}
  =\exp\left(2p_1t+\sum_{m\geq1}\frac{(5^{2m}-1)B_{2m}}{2m}p_{2m}\frac{t^{2m}}{(2m)!}\right).
\end{equation}
As in \Cref{subsec:derham-curves}, the von Staudt--Clausen theorem gives $v_2(B_{2m})=-1$. Hence,
\[
  v_2\left(\frac{(5^{2m}-1)B_{2m}}{2m}\right)
  =2+v_2(2m)-1-v_2(2m)=1.
\]

By the exponential formula for set partitions applied to \eqref{eq:bott-exponential}, only blocks of size $1$ or of even size contribute. Let $\Pi_j$ be the set of partitions of $\{1,\ldots,j\}$ with these block sizes. Then
\[
  T_j=\sum_{\pi\in\Pi_j}
  \prod_{\substack{C\in\pi\\ |C|=1}}(2p_1)
  \prod_{\substack{C\in\pi\\ |C|>1}}
  \left(\frac{(5^{|C|}-1)B_{|C|}}{|C|}p_{|C|}\right).
\]
Each block contributes a factor divisible by $2$ in $\mathbb Z_{(2)}[p_1,\ldots,p_j]$. For even $j$, the unique partition with $1$ block contributes $((5^j-1)B_j/j)p_j$. Every partition with at least $2$ blocks contributes a multiple of $4$ involving only $p_1,\ldots,p_{j-1}$, proving \eqref{eq:tj-equality}. For odd $j$, every partition has a block of odd size. Thus, every nonzero contribution contains the factor $2p_1$.
\end{proof}

Even for a symplectic bundle $\mathcal W$ of rank $r$, the lower Newton classes can contribute to $T_j(\mathcal W)$. For instance, since $\mathsf N_1(\mathcal W)=0$, the only contributions to $T_4$ come from the partition with $1$ block and the $3$ partitions into $2$ blocks of size $2$. Thus, by \eqref{eq:bott-power-sum},
\[
  5^{-r}\mathsf N_4(\theta^5(\mathcal W))
  =-\frac{26}{5}\mathsf N_4(\mathcal W)+12\mathsf N_2(\mathcal W)^2
  \qquad\text{in }\CH^4(X)_{(2)}.
\]

We return to the principally polarized abelian scheme $A\rightarrow S$ of \Cref{thm:sign-line-newton}. For every $j>0$, by \Cref{lem:five-torsion-bott} and \eqref{eq:bott-power-sum}, we have in $\CH^j(S)_{(2)}$
\begin{equation}
  \label{eq:five-torsion-hodge-newton}
  \begin{aligned}
    5^{-2g}\mathsf N_j(f_*\mathcal O_{A[5]})
    &=5^{-2g}\mathsf N_j\bigl(\theta^5(\mathbb E\oplus\mathbb E^\vee)\bigr)\\
    &=T_j(\mathbb E\oplus\mathbb E^\vee).
  \end{aligned}
\end{equation}
Let $a_j=h_*c_1(\mathcal L)^j$ as before. We claim that, to prove \Cref{thm:sign-line-newton}, it suffices to show that
\begin{equation}
  \label{eq:five-torsion-transfer-newton}
  a_j=\mathsf N_j(f_*\mathcal O_{A[5]})
  \qquad\text{in }\CH^j(S)_{(2)}
\end{equation}
for every $j>0$.

Indeed, suppose that \eqref{eq:five-torsion-transfer-newton} holds. For odd $j$, we have $\mathsf N_j(\mathbb E\oplus\mathbb E^\vee)=0$. In particular, $\mathsf N_1(\mathbb E\oplus\mathbb E^\vee)=0$, so \Cref{lem:bott-power-sums} gives $T_j(\mathbb E\oplus\mathbb E^\vee)=0$ as well. Thus, $a_j=0$ by \eqref{eq:five-torsion-hodge-newton} and \eqref{eq:five-torsion-transfer-newton}.

For even $j$, assume inductively that $2\mathsf N_i(\mathbb E\oplus\mathbb E^\vee)=a_i$ for $0<i<j$. Since $2a_i=0$, every such Newton class is annihilated by $4$. Thus, the contribution of $4R_j$ in \eqref{eq:tj-equality} vanishes. Combining \eqref{eq:five-torsion-transfer-newton}, \eqref{eq:five-torsion-hodge-newton}, and \eqref{eq:tj-equality}, we obtain
\[
  \begin{aligned}
    a_j
    &=\mathsf N_j(f_*\mathcal O_{A[5]})\\
    &=5^{2g}T_j(\mathbb E\oplus\mathbb E^\vee)\\
    &=5^{2g}\frac{(5^j-1)B_j}{2j}\cdot 2\mathsf N_j(\mathbb E\oplus\mathbb E^\vee).
  \end{aligned}
\]
By \Cref{lem:bott-power-sums}, the coefficient $5^{2g}(5^j-1)B_j/(2j)$ is a unit in $\mathbb Z_{(2)}$. Since $2a_j=0$, multiplying by its inverse fixes $a_j$. Hence, $a_j=2\mathsf N_j(\mathbb E\oplus\mathbb E^\vee)$, proving the claim.

The advantage of \eqref{eq:five-torsion-transfer-newton} is that both sides are defined entirely in terms of the $5$-torsion subgroup scheme $A[5]$. In particular, we can formulate \eqref{eq:five-torsion-transfer-newton} for any rank-$2g$ $\mathbb F_5$-local system equipped with a perfect alternating pairing into $\mu_5$.

\subsection{Newton classes of the permutation bundle over $\mathbb C$}

In this subsection, we prove \eqref{eq:five-torsion-transfer-newton} over $\mathbb C$. Recall that the construction of the double cover $A[5]\setminus0\rightarrow R$ uses only the zero section and the involution $P\mapsto-P$ on $A[5]$, whereas the permutation bundle $f_*\mathcal O_{A[5]}$ depends only on the finite \'etale cover $A[5]\rightarrow S$. Since neither construction involves the Weil pairing, we consider more generally an arbitrary $\mathbb F_5$-local system $\mathcal V$ of rank $r\geq1$ on a smooth complex scheme $S$.

Let
\[
  f:\mathcal V\rightarrow S,\qquad h: R=(\mathcal V\setminus0)/\{\pm1\}\rightarrow S
\]
be the structure morphisms. Let $\mathcal L$ be the sign line bundle of the double cover $\mathcal V\setminus0\rightarrow R$. For $j>0$, we write $a_j=h_*c_1(\mathcal L)^j$ as in \Cref{subsec:five-torsion-bott}.

To compare $a_j$ and $\mathsf N_j(f_*\mathcal O_{\mathcal V})$, we specialize to characteristic $5$, where we can express both classes in terms of the Chern classes of the standard representation of $\GL_r(\mathbb F_5)$. Indeed, the map $\{v,-v\}\mapsto[v]$ identifies the sign line bundle with the pullback of the tautological line bundle on projective space. Moreover, the permutation representation on functions $\mathbb F_5^r\rightarrow\overline{\mathbb F}_5$ admits a description in terms of polynomials in the coordinates.

\begin{proposition}
\label{prop:complex-five-torsion-transfer}
For every positive even $j$, we have
\[
  h_*c_1(\mathcal L)^j=\mathsf N_j(f_*\mathcal O_{\mathcal V})
  \qquad\text{in }\CH^j(S)_{(2)}.
\]
If $\mathcal V$ is self-dual, the same equality holds for every positive odd $j$, in which case both sides vanish.
\end{proposition}

\begin{proof}
To specialize to characteristic $5$, we first observe that both classes are pulled back from the classifying stack of $G=\GL_r(\mathbb F_5)$. Indeed, let $\varphi: S\rightarrow\mathscr B G_{\mathbb C}$ classify the frame bundle of $\mathcal V$. The covers $f$ and $h$ are pulled back along $\varphi$ from the covers associated to the $G$-sets
\[
  \mathbb F_5^r
  \qquad\text{and}\qquad
  (\mathbb F_5^r\setminus\{0\})/\{\pm1\},
\]
respectively.

Let $k=\overline{\mathbb F}_5$. Since $5\equiv1\pmod4$, by Brokemper's specialization theorem \cite[Theorem~A, Corollary~2.3, and Proposition~B]{Brokemper}, we have
\[
  \CH^\bullet(S)_{(2)}
  \xleftarrow{\ \varphi^*\ }
  \CH^\bullet(\mathscr B G_{\mathbb C})_{(2)}
  \xrightarrow[\sim]{\ \operatorname{sp}\ }
  \CH^\bullet(\mathscr B G_k)_{(2)}.
\]
The two $G$-sets and the quotient map $v\mapsto\{v,-v\}$ define all $3$ covers over $\mathscr B G_{\mathbb Z}$. Since specialization commutes with Chern classes and proper pushforward \cite[\S20.3]{Fulton}, we can compute both classes on $\mathscr B G_k$ and recover their values on $S$ by applying $\varphi^*\operatorname{sp}^{-1}$.

Let $\mathcal W$ be the rank-$r$ vector bundle on $\mathscr B G_k$ associated to the standard representation of $G$ on $k^r$. Pullback by the absolute Frobenius $F$ raises each entry of the transition matrices of $\mathcal W$ to the fifth power. Since these entries belong to $\mathbb F_5$, we have $F^*\mathcal W\cong\mathcal W$. On the other hand, by the splitting principle, Frobenius multiplies each Chern root by $5$. Thus, for $i>0$, we have
\[
  c_i(\mathcal W)=c_i(F^*\mathcal W)=5^i c_i(\mathcal W).
\]
Since $v_2(5^i-1)=2+v_2(i)$, the quotient $(5^i-1)/(4i)$ is a unit in $\mathbb Z_{(2)}$. Hence,
\begin{equation}
  \label{eq:standard-bundle-chern-annihilator}
  4i\,c_i(\mathcal W)=0
  \qquad\text{in }\CH^i(\mathscr B G_k)_{(2)}.
\end{equation}

\emph{The sign line bundle.}
Let $p:\mathbb P(\mathcal W)\rightarrow\mathscr B G_k$ parametrize $1$-dimensional subspaces of the fibers of $\mathcal W$, with tautological subbundle $\mathcal U$ and quotient $\mathcal Q=p^*\mathcal W/\mathcal U$. Since $v$ and $-v$ span the same subspace, we have a morphism
\[
  \rho: R\rightarrow\mathbb P(\mathcal W),
  \qquad \{v,-v\}\longmapsto[v].
\]
Its image $Z$ consists fiberwise of the points of projective space defined over $\mathbb F_5$, or equivalently, the fixed points of the morphism $[w]\mapsto[w^{(5)}]$, where $w^{(5)}$ is obtained by raising each coordinate of $w$ to the fifth power.

A point $[w]$ belongs to $Z$ precisely when the image of $w^{(5)}$ in $\mathcal Q$ vanishes. Since $(aw)^{(5)}=a^5w^{(5)}$, this condition is the vanishing of the section of $\mathcal Q\otimes(\mathcal U^\vee)^{\otimes5}$ corresponding to
\[
  \mathcal U^{\otimes5}\rightarrow\mathcal Q,\qquad
  w^{\otimes5}\longmapsto w^{(5)}\bmod\mathcal U.
\]
In each standard affine chart, the equations are $x_i^5-x_i=0$ for the $r-1$ remaining coordinates. Thus, the zero scheme is reduced of codimension $r-1$, and the section is regular.

By the Whitney sum formula, we have
\[
  c_t(\mathcal Q)=\frac{p^*c_t(\mathcal W)}{1-c_1(\mathcal U^\vee)t},
  \qquad
  c_m(\mathcal Q)=\sum_{i=0}^m p^*c_i(\mathcal W)c_1(\mathcal U^\vee)^{m-i}.
\]
Since tensoring with $(\mathcal U^\vee)^{\otimes5}$ adds $5c_1(\mathcal U^\vee)$ to each Chern root of $\mathcal Q$, we obtain in $\CH^{r-1}(\mathbb P(\mathcal W))_{(2)}$
\[
  \begin{aligned}
    [Z]&=c_{r-1}\bigl(\mathcal Q\otimes(\mathcal U^\vee)^{\otimes5}\bigr)\\
    &=\sum_{m=0}^{r-1}\bigl(5c_1(\mathcal U^\vee)\bigr)^{r-1-m}c_m(\mathcal Q)\\
    &=\sum_{i=0}^{r-1}\left(\sum_{m=i}^{r-1}5^{r-1-m}\right)
    p^*c_i(\mathcal W)c_1(\mathcal U^\vee)^{r-1-i}\\
    &=\sum_{i=0}^{r-1}\frac{5^{r-i}-1}{4}p^*c_i(\mathcal W)c_1(\mathcal U^\vee)^{r-1-i}.
  \end{aligned}
\]
The nonzero vectors in the $1$-dimensional subspace $\mathbb F_5v$ form $2$ orbits under the involution $v\mapsto-v$, namely
\[
  \{v,-v\}\qquad\text{and}\qquad\{2v,-2v\}.
\]
Thus, $\rho$ induces a finite \'etale cover $R\rightarrow Z$ of degree $2$, and $\rho_*[R]=2[Z]$.

By definition of the sign line bundle $\mathcal L$, a vector in its fiber over $\{v,-v\}$ is represented by $(v,a)$ with $a\in k$, subject to the identification $(v,a)\sim(-v,-a)$. Since the fiber of $\mathcal U$ over $[v]$ is $kv$, we obtain an isomorphism
\[
  \mathcal L\xrightarrow{\sim}\rho^*\mathcal U,
  \qquad [(v,a)]\longmapsto av.
\]
Since $h=p\circ\rho$, the projection formula gives
\[
  \begin{aligned}
    a_j=h_*c_1(\mathcal L)^j
    &=p_*\rho_*\bigl(\rho^*c_1(\mathcal U)^j\bigr)\\
    &=p_*\bigl(c_1(\mathcal U)^j\,\rho_*[R]\bigr)\\
    &=2(-1)^jp_*\bigl(c_1(\mathcal U^\vee)^j[Z]\bigr).
  \end{aligned}
\]
Let $s_m(\mathcal W)$ be the $m$th Segre class of $\mathcal W$, so that $c_t(\mathcal W)^{-1}=\sum_{m\geq0}s_m(\mathcal W)t^m$, with $s_m(\mathcal W)=0$ for $m<0$. Substituting the expression for $[Z]$ and applying the projective bundle formula, we obtain
\[
  \begin{aligned}
    a_j
    &=(-1)^j\sum_{i=0}^{r-1}\frac{5^{r-i}-1}{2}
    c_i(\mathcal W)\,p_*\bigl(c_1(\mathcal U^\vee)^{r-1+(j-i)}\bigr)\\
    &=(-1)^j\sum_{i=0}^r\frac{5^{r-i}-1}{2}
    c_i(\mathcal W)s_{j-i}(\mathcal W),
  \end{aligned}
\]
where we have included the zero term at $i=r$.

To express $a_j$ in terms of Newton classes, recall from \eqref{eq:chow-newton-identity} that
\[
  \mathsf N_j(\mathcal W)=(-1)^{j-1}\sum_{i=1}^r i\,c_i(\mathcal W)s_{j-i}(\mathcal W).
\]
We therefore first eliminate the term with $i=0$ in the expression for $a_j$. Comparing coefficients of $t^j$ in $c_t(\mathcal W)c_t(\mathcal W)^{-1}=1$, we have
\[
  \sum_{i=0}^r c_i(\mathcal W)s_{j-i}(\mathcal W)=0
  \qquad (j>0).
\]
Thus, we may subtract $(5^r-1)/2$ from each coefficient $(5^{r-i}-1)/2$ without changing $a_j$.

By \eqref{eq:standard-bundle-chern-annihilator}, the class $2i\,c_i(\mathcal W)$ is annihilated by $2$. Since $v_2(5^i-1)=2+v_2(i)$, we have
\[
  5^{r-i}\frac{5^i-1}{4i}\equiv1\pmod{2}
  \qquad\text{in }\mathbb Z_{(2)}.
\]
Hence, multiplication by $5^{r-i}(5^i-1)/(4i)$ fixes $2i\,c_i(\mathcal W)$. We therefore obtain
\[
  \begin{aligned}
    a_j
    &=(-1)^{j-1}\sum_{i=1}^r5^{r-i}\frac{5^i-1}{2}c_i(\mathcal W)s_{j-i}(\mathcal W)\\
    &=(-1)^{j-1}\sum_{i=1}^r2i\,c_i(\mathcal W)s_{j-i}(\mathcal W)\\
    &=2\mathsf N_j(\mathcal W).
  \end{aligned}
\]

\emph{The permutation bundle.}
The permutation bundle $f_*\mathcal O_{\mathcal V}$ corresponds to the $G$-representation on the algebra of $k$-valued functions on $\mathbb F_5^r$,
\[
  k[X_1,\ldots,X_r]/(X_1^5-X_1,\ldots,X_r^5-X_r).
\]
The monomials $X_1^{m_1}\cdots X_r^{m_r}$ with $0\leq m_i\leq4$ form a basis. The same range of exponents occurs in the expansion of the fifth Bott class in \Cref{subsec:five-torsion-bott}.

To make this correspondence precise, observe that the relations $X_i^5=X_i$ are inhomogeneous. Nevertheless, the action of $G$ by linear substitutions preserves the filtration by total degree. Passing to the associated graded algebra replaces the relations $X_i^5=X_i$ by $X_i^5=0$. Since the linear forms constitute the dual of the standard representation, the associated graded algebra is isomorphic as a graded $G$-algebra to the truncated symmetric algebra $\Sym_k((k^r)^\vee)/(\ell^5\mid\ell\in(k^r)^\vee)$ \cite[Propositions~6.9--6.10]{LewisReinerStanton2017}.

For a line bundle $\mathcal N$, the truncated symmetric algebra is $\bigoplus_{m=0}^4\mathcal N^{\otimes m}$, whose class in $K_0$ is precisely $\theta^5(\mathcal N)$. By multiplicativity and the splitting principle, the same holds for arbitrary vector bundles \cite[Lemma~2.5 and Proposition~2.6]{PinkRossler2012}. Since passing to the associated graded preserves the class in $K_0$, we obtain $[f_*\mathcal O_{\mathcal V}]=\theta^5(\mathcal W^\vee)$ in $K_0(\mathscr B G_k)$. Applying \eqref{eq:bott-power-sum} on smooth approximations to $\mathscr B G_k$, we conclude that
\[
  \begin{aligned}
    \mathsf N_j(f_*\mathcal O_{\mathcal V})
    &=5^r T_j(\mathcal W^\vee)\\
    &=(-1)^j5^r T_j(\mathcal W).
  \end{aligned}
\]

\emph{Comparison.}
So far we have shown that, in $\CH^j(\mathscr B G_k)_{(2)}$,
\begin{equation}
  \label{eq:sign-and-permutation}
  \begin{aligned}
    h_*c_1(\mathcal L)^j&=2\mathsf N_j(\mathcal W),\\
    \mathsf N_j(f_*\mathcal O_{\mathcal V})&=(-1)^j5^r T_j(\mathcal W).
  \end{aligned}
\end{equation}
Suppose first that $j$ is even. Since $\mathcal L^{\otimes2}\cong\mathcal O_R$, we have $2a_i=0$ for every $i>0$. Hence, by \eqref{eq:sign-and-permutation},
\[
  4\mathsf N_i(\mathcal W)=2a_i=0.
\]
Recall from \eqref{eq:tj-equality} that $R_j$ has constant term $0$. Thus, every monomial of $R_j$ contains some $p_i$ with $1\leq i<j$, so the contribution of $4R_j$ vanishes upon substituting $\mathsf N_i(\mathcal W)$ for $p_i$. Combining \eqref{eq:tj-equality} and \eqref{eq:sign-and-permutation}, we obtain
\[
  \begin{aligned}
    \mathsf N_j(f_*\mathcal O_{\mathcal V})
    &=5^rT_j(\mathcal W)\\
    &=5^r\frac{(5^j-1)B_j}{j}\mathsf N_j(\mathcal W)\\
    &=5^r\frac{(5^j-1)B_j}{2j}\,a_j\\
    &=a_j,
  \end{aligned}
\]
where the last equality follows since $2a_j=0$ and $5^r(5^j-1)B_j/(2j)$ is a unit in $\mathbb Z_{(2)}$ by \Cref{lem:bott-power-sums}.
Applying the ring homomorphism $\Psi=\varphi^*\operatorname{sp}^{-1}$ gives the desired equality in $\CH^j(S)_{(2)}$.

Finally, suppose that $j$ is odd and that $\mathcal V$ is self-dual. Let $\iota: G\rightarrow G$ be the automorphism $g\mapsto(g^{-1})^t$, and denote the induced automorphism of $\mathscr B G$ by $\iota$ as well. Since $\iota\circ\varphi$ classifies the frame bundle of $\mathcal V^\vee$, it is $2$-isomorphic to $\varphi$. Moreover, $\iota$ is defined over $\mathbb Z$, so specialization commutes with $\iota^*$. Thus, $\Psi\circ\iota^*=\Psi$. Since $\iota^*\mathcal W\cong\mathcal W^\vee$, we obtain
\[
  \begin{aligned}
    \Psi(\mathsf N_j(\mathcal W))
    &=\Psi(\iota^*\mathsf N_j(\mathcal W))\\
    &=\Psi(\mathsf N_j(\mathcal W^\vee))\\
    &=-\Psi(\mathsf N_j(\mathcal W)).
  \end{aligned}
\]
Hence, applying $\Psi$ to the first equality in \eqref{eq:sign-and-permutation} gives $h_*c_1(\mathcal L)^j=0$ in $\CH^j(S)_{(2)}$.

In particular, $2\Psi(\mathsf N_1(\mathcal W))=0$. By \Cref{lem:bott-power-sums}, $T_j$ is divisible by $2p_1$, so $\Psi(T_j(\mathcal W))=0$. Applying $\Psi$ to the second equality in \eqref{eq:sign-and-permutation} gives $\mathsf N_j(f_*\mathcal O_{\mathcal V})=0$ in $\CH^j(S)_{(2)}$.
\end{proof}

We return to the principally polarized abelian scheme $A\rightarrow S$ of \Cref{thm:sign-line-newton}. To apply \Cref{prop:complex-five-torsion-transfer} in odd degrees as well, we use the perfect alternating Weil pairing $e_5: A[5]\times A[5]\rightarrow\mu_5$ induced by the principal polarization. Choosing a primitive fifth root of unity $\zeta\in\mathbb C$, we identify $\mu_5$ with $\mathbb F_5$ via $\zeta^a\mapsto a$. The Weil pairing then gives an isomorphism of $\mathbb F_5$-local systems
\[
  A[5]\xrightarrow{\sim}A[5]^\vee,
  \qquad P\longmapsto e_5(P,-).
\]
Thus, by \Cref{prop:complex-five-torsion-transfer}, we have
\[
  h_*c_1(\mathcal L)^j=\mathsf N_j(f_*\mathcal O_{A[5]})
  \qquad\text{in }\CH^j(S)_{(2)}
\]
for every $j>0$. This proves \eqref{eq:five-torsion-transfer-newton}, and hence \Cref{thm:sign-line-newton} over $\mathbb C$ by the reduction at the end of \Cref{subsec:five-torsion-bott}.

\subsection{Base change for the classifying stack of the symplectic group}

We now return to the problem of establishing \eqref{eq:five-torsion-transfer-newton} over an arbitrary field $k$ of characteristic $0$. Even when $k=\mathbb Q$, the equality over $\mathbb C$ does not immediately imply the equality over $\mathbb Q$, since extension of scalars need not induce an injection on integral Chow groups. Moreover, adjoining a primitive fifth root of unity to $\mathbb Q$ gives an extension of degree $4$. Thus, restriction followed by pushforward along this extension multiplies Chow classes by $4$ and may annihilate the very classes we wish to compare.

Recall, however, that both sides of \eqref{eq:five-torsion-transfer-newton} are defined entirely in terms of the $5$-torsion subgroup scheme $A[5]$. Thus, it suffices to establish the equality for the universal local system on the classifying stack over $\mathbb Q$ of rank-$2g$ $\mathbb F_5$-local systems equipped with a perfect alternating pairing into $\mu_5$.

To describe this classifying stack, we first seek a rank-$2$ $\mathbb F_5$-local system over $\mathbb Q$ with such a pairing. Recall that the Cartier dual of the constant group scheme $\mathbb F_5$ is $\mu_5$, with evaluation pairing $(a,z)\mapsto z^a$. Thus, $\mathbb F_5\oplus\mu_5$ carries the perfect alternating pairing
\[
  \langle(a,z),(b,w)\rangle=w^az^{-b}.
\]
Let $G_g=\Sp\bigl((\mathbb F_5\oplus\mu_5)^{\oplus g}\bigr)$ be the group scheme of isometries of the orthogonal direct sum of $g$ such planes. After adjoining a primitive fifth root of unity, $G_g$ becomes isomorphic to the constant group scheme $\Sp_{2g}(\mathbb F_5)$.

For any rank-$2g$ $\mathbb F_5$-local system $\mathcal V$ on $S$ equipped with a perfect alternating pairing into $\mu_5$, the isometries from $(\mathbb F_5\oplus\mu_5)^{\oplus g}$ to $\mathcal V$ form a $G_g$-torsor. Let $\varphi:S\rightarrow\mathscr B G_g$ be the corresponding classifying morphism over $\mathbb Q$. Consider the maps
\[
  \CH^\bullet(S)_{(2)}
  \xleftarrow{\ \varphi^*\ }
  \CH^\bullet(\mathscr B G_g)_{(2)}
  \xrightarrow{\ (-)_{\mathbb C}\ }
  \CH^\bullet((\mathscr B G_g)_{\mathbb C})_{(2)}.
\]
Write $\mathcal V$ also for the universal local system on $\mathscr B G_g$. Over $\mathbb C$, a choice of a primitive fifth root of unity identifies this local system with its dual via the pairing. By \Cref{prop:complex-five-torsion-transfer} applied to smooth approximations, the universal classes $a_j$ and $\mathsf N_j(f_*\mathcal O_{\mathcal V})$ therefore agree after extension of scalars to $\mathbb C$. If the right-hand map is injective, the two classes agree over $\mathbb Q$, and pulling back along $\varphi$ gives the desired equality on $S$.

In this subsection, we prove the following stronger result.

\begin{proposition}
\label{prop:five-torsion-descent}
For every $g\geq1$, extension of scalars induces an isomorphism
\[
  \CH^\bullet(\mathscr B G_g)_{(2)}
  \xrightarrow{\ \sim\ }\CH^\bullet((\mathscr B G_g)_{\mathbb C})_{(2)}.
\]
\end{proposition}

To reduce the comparison to symplectic local systems of smaller rank, we consider the finite \'etale cover of $\mathscr B G_g$ parametrizing ordered orthogonal decompositions of the universal local system into $g$ symplectic planes. Since the subgroup scheme preserving each summand of $(\mathbb F_5\oplus\mu_5)^{\oplus g}$ is $G_1^g$, this cover is given by
\[
  (\mathscr B G_1)^g\cong\mathscr B(G_1^g)\rightarrow\mathscr B G_g.
\]
Recall that pullback along a finite \'etale morphism followed by pushforward is multiplication by its degree. Thus, to apply transfer in Chow groups localized at $2$, we seek a cover of odd degree.

Since $|\Sp_2(\mathbb F_5)|=120$ and $v_2(5^{2r}-1)=3+v_2(r)$, the degree of the above cover satisfies
\[
  \begin{aligned}
    v_2\left(\frac{|\Sp_{2g}(\mathbb F_5)|}{|\Sp_2(\mathbb F_5)|^g}\right)
    &=v_2\left(\frac{5^{g^2}\prod_{r=1}^g(5^{2r}-1)}{120^g}\right)\\
    &=\sum_{r=1}^g(3+v_2(r))-3g\\
    &=v_2(g!).
  \end{aligned}
\]
Since each orthogonal decomposition admits $g!$ orderings, forgetting the ordering gives a cover of $\mathscr B G_g$ of odd degree. The group scheme preserving the unordered decomposition is $G_1^g\rtimes\Sigma_g$, where $\Sigma_g$ permutes the symplectic planes.

Moreover, for any Sylow $2$-subgroup $P_g\subseteq\Sigma_g$, both morphisms
\[
  \mathscr B(G_1^g\rtimes P_g)
  \rightarrow\mathscr B(G_1^g\rtimes\Sigma_g)
  \rightarrow\mathscr B G_g
\]
have odd degree. The advantage of passing to $P_g$ is that, for any quasi-projective variety $X$, the quotient $X^g/P_g$ can be constructed using only products and symmetric squares. This allows us to apply Totaro's results on the Chow groups of symmetric squares.

Thus, it suffices to establish the base-change isomorphism for $\mathscr B(G_1^g\rtimes P_g)$. We begin by constructing approximations to $\mathscr B G_1$ over $\mathbb Q$.

\subsubsection{The case of a symplectic plane}
\label{subsubsec:symplectic-plane}

To construct approximations to $\mathscr B G_1$, we seek a representation $W$ over $\mathbb Q$ on which $G_1$ acts freely away from the origin. It suffices to find a faithful $2$-dimensional representation with trivial determinant. Indeed, any geometric group element fixing a nonzero vector would have both eigenvalues equal to $1$ and hence would be the identity, since it has finite order.

The modular curve $Y_\mu(5)$ parametrizes elliptic curves $E$ equipped with an isometry $\mathbb F_5\oplus\mu_5\xrightarrow{\sim} E[5]$ for the Weil pairing. By Cais and Conrad \cite[\S5 and Appendix~C, Theorem~C.1]{CaisConrad2006}, the action of $G_1$ by change of level structure on the compactification $X_\mu(5)\cong\mathbb P^1_{\mathbb Q}$ lifts to a faithful representation $G_1\hookrightarrow\SL(W)$ with $\dim W=2$. Thus, $\mathbb P(W)\cong X_\mu(5)$ equivariantly, and the central involution acts on $W$ by $-1$.

For $m\geq1$, let $X_m=(W^{\oplus m}\setminus0)/G_1$. Since $G_1$ acts freely away from the origin, these schemes approximate $\mathscr B G_1$. We first consider $X_1$.

To stratify $X_1$, we project each nonzero vector in $W$ to the line it spans. Under the identification $X_\mu(5)\cong\mathbb P(W)$, taking the quotient by $G_1$ amounts to forgetting the level structure. Hence, we obtain a commutative diagram
\[
  \begin{tikzcd}[column sep=large]
    W\setminus0 \arrow[r] \arrow[d] & X_1 \arrow[d,"\pi"]\\
    \mathbb P(W) \arrow[r,"j"'] & \mathbb P^1_{\mathbb Q},
  \end{tikzcd}
\]
where the bottom map is the modular $j$-map, with branch values $0,1728,\infty$.

Away from these $3$ branch values, the stabilizer of each geometric line in $W$ is the center $\{\pm1\}$ of $G_1$. Hence, scalar multiplication makes
\[
  \pi^{-1}(\mathbb P^1\setminus\{0,1728,\infty\})
  \rightarrow \mathbb P^1\setminus\{0,1728,\infty\}
\]
a torsor under $\mathbb G_m/\mu_2\cong\mathbb G_m$. This torsor is trivial since $\mathbb P^1\setminus\{0,1728,\infty\}$ has trivial Picard group.

For $b\in\{0,1728,\infty\}$, the geometric lines above $b$ form a single $G_1$-orbit. Thus, $\pi^{-1}(b)_{\mathrm{red}}$ is a single geometric scalar orbit with finite stabilizer $\mu_e$ for some $e$. It is therefore a torsor over $\mathbb Q$ under $\mathbb G_m/\mu_e\cong\mathbb G_m$, hence trivial by Hilbert's Theorem~90.

Thus, $X_1$ admits a stratification into open subsets of positive-dimensional affine spaces over $\mathbb Q$. By localization, $\CH^2(X_1)=0$.

Since $W\setminus0$ has trivial Picard group and only constant units, descent identifies $\Pic(X_1)$ with the character group of $G_1$, which vanishes since $\SL_2(\mathbb F_5)$ is perfect. Thus, $\CH^i(X_1)=0$ for $i>0$. Localization for the zero section of $W$ on $\mathscr B G_1$ now shows that $c_2(W)$ generates the Chow ring. The same argument applies over $\mathbb C$.

The cover $\Spec\mathbb Q\rightarrow\mathscr B G_1$ has degree $120$, so $120c_2(W)=0$ by the projection formula. Since $G_1(\mathbb C)$ is perfect and acts freely on $W_{\mathbb C}\setminus0$, \Cref{lem:free-plane-cohomology} gives $H^2(BG_1(\mathbb C),\mathbb Z)=0$ and shows that $c_2(W)^m$ generates $H^{4m}(BG_1(\mathbb C),\mathbb Z)\cong\mathbb Z/120$ for every $m\geq1$. Hence, we have isomorphisms of graded rings
\[
  \begin{aligned}
    \mathbb Z[c_2(W)]/(120c_2(W))
    &\xrightarrow{\ \sim\ }\CH^\bullet(\mathscr B G_1)\\
    &\xrightarrow{\ \sim\ }\CH^\bullet((\mathscr B G_1)_{\mathbb C})\\
    &\xrightarrow{\ \sim\ }H^{2\bullet}(BG_1(\mathbb C),\mathbb Z).
  \end{aligned}
\]

We extend these calculations to $X_m$ for every $m\geq1$. As before, $X_m$ is the complement of the zero section of the vector bundle on $\mathscr B G_1$ associated to $W^{\oplus m}$. Since $c_{2m}(W^{\oplus m})=c_2(W)^m$, localization gives
\[
  \begin{aligned}
    \CH^\bullet(X_m)
    &\cong\CH^\bullet(\mathscr B G_1)/(c_2(W)^m)\\
    &\cong\mathbb Z[c_2(W)]/(120c_2(W),c_2(W)^m).
  \end{aligned}
\]
The same calculation applies over $\mathbb C$. Moreover, since the odd cohomology of $BG_1(\mathbb C)$ vanishes by \Cref{lem:free-plane-cohomology}, the Gysin sequence gives the analogous presentation in even cohomology. Thus, we have a commutative diagram
\[
  \begin{tikzcd}[column sep=large,row sep=large]
    \CH^\bullet((\mathscr B G_1)_{\mathbb C})/(c_2(W)^m)
    \arrow[r,"\sim"] \arrow[d,"\sim"'] & \CH^\bullet((X_m)_{\mathbb C}) \arrow[d]\\
    H^{2\bullet}(BG_1(\mathbb C),\mathbb Z)/(c_2(W)^m)
    \arrow[r,"\sim"'] & H^{2\bullet}(X_m(\mathbb C),\mathbb Z),
  \end{tikzcd}
\]
where the vertical maps are the cycle class maps. In particular, the right vertical map is an isomorphism. By Poincar\'e duality, the cycle class map into Borel--Moore homology is split injective.

To obtain a stratification of $X_m$ from that of $X_1$, we stratify $W^{\oplus m}\setminus0$ according to the first nonzero coordinate. For $1\leq i\leq m$, projection onto the $i$th coordinate gives a morphism
\[
  \frac{(W\setminus0)\times W^{\oplus(m-i)}}{G_1}
  \rightarrow X_1
\]
from the stratum of $X_m$ where $v_i$ is the first nonzero coordinate of $(v_1,\ldots,v_m)$. Let $\mathcal W$ be the vector bundle on $X_1$ associated to the $G_1$-torsor $W\setminus0\rightarrow X_1$ and the representation $W$. Then this stratum is the total space of $\mathcal W^{\oplus(m-i)}$.

It remains to show that $\mathcal W$ is trivial on each of the affine strata of $X_1$. The $G_1$-equivariant map $v\mapsto(v,v)$ from $W\setminus0$ to $(W\setminus0)\times W$ gives a nowhere-vanishing section of $\mathcal W$. Since $G_1\subseteq\SL(W)$, the determinant of $\mathcal W$ is trivial. Hence, we obtain a short exact sequence
\[
  0\rightarrow\mathcal O_{X_1}
  \rightarrow\mathcal W
  \rightarrow\mathcal O_{X_1}
  \rightarrow0,
\]
which splits on each affine stratum of $X_1$. Thus, $X_m$ admits a stratification into open subsets of affine spaces over $\mathbb Q$.

\subsubsection{Products and symmetric squares}
\label{subsubsec:products-symmetric-squares}

Recall that it suffices to establish the base-change isomorphism for $\mathscr B(G_1^g\rtimes P_g)$, where $P_g$ is a Sylow $2$-subgroup of $\Sigma_g$. Since $X_m^g$ approximates $\mathscr B(G_1^g)$ and $P_g$ acts by permuting the factors, we are led to study the Chow groups of $X_m^g/P_g$.

For $g=2$, the quotient $X_m^2/P_2$ is the symmetric square $\Sym^2(X_m)$. More generally, when $g=2^a$ with $a\geq1$, we divide the $2^a$ factors into $2$ blocks of equal size and let
\[
  P_{2^a}=(P_{2^{a-1}}\times P_{2^{a-1}})\rtimes C_2,
\]
where $P_1=1$ and $C_2$ interchanges the two blocks. Taking the quotient first by $P_{2^{a-1}}\times P_{2^{a-1}}$ and then by $C_2$, we obtain
\[
  X_m^{2^a}/P_{2^a}\cong\Sym^2\left(X_m^{2^{a-1}}/P_{2^{a-1}}\right).
\]

For arbitrary $g$, write $g=2^{a_1}+\cdots+2^{a_r}$ with $a_1>\cdots>a_r\geq0$, and let $P_g=\prod_{i=1}^r P_{2^{a_i}}$ act on the corresponding blocks. By Legendre's formula,
\[
  |P_g|=\prod_{i=1}^r 2^{2^{a_i}-1}=2^{g-r}=2^{v_2(g!)}.
\]
Hence, $P_g$ is a Sylow $2$-subgroup of $\Sigma_g$, and $X_m^g/P_g$ is a product of iterated symmetric squares of $X_m$.

Thus, to establish the base-change isomorphism for $X_m^g/P_g$, it suffices to show that the following three properties of a quasi-projective variety $X$ over $\mathbb Q$, established for $X_m$ in \Cref{subsubsec:symplectic-plane}, are preserved under products and symmetric squares.
\begin{enumerate}[label=\textup{(\roman*)}]
 \item The variety $X$ admits a stratification into open subsets of affine spaces over $\mathbb Q$.
 \item The cycle class map $\CH_\bullet(X_{\mathbb C})\rightarrow H^{\mathrm{BM}}_{2\bullet}(X(\mathbb C),\mathbb Z)$ is split injective.
 \item The base-change map $\CH_\bullet(X)\rightarrow\CH_\bullet(X_{\mathbb C})$ is an isomorphism.
\end{enumerate}

Let $X$ and $Y$ satisfy (i)--(iii). Products of strata give (i) for $X\times Y$. By homotopy invariance and localization applied successively to the strata of $Y$, exterior products are surjective over both $\mathbb Q$ and $\mathbb C$ \cite[Lemmas~6.1 and 6.2]{Totaro1999}. They commute with base change and the cycle class map, giving the commutative diagram
\[
  \begin{tikzcd}[column sep=large,row sep=large]
    \CH_\bullet(X)\otimes\CH_\bullet(Y)
    \arrow[r,two heads] \arrow[d,"\sim"'] & \CH_\bullet(X\times Y) \arrow[d]\\
    \CH_\bullet(X_{\mathbb C})\otimes\CH_\bullet(Y_{\mathbb C})
    \arrow[r,two heads] \arrow[d,"\mathrm{cl}\otimes\mathrm{cl}"'] &
    \CH_\bullet((X\times Y)_{\mathbb C}) \arrow[d,"\mathrm{cl}"]\\
    H^{\mathrm{BM}}_{2\bullet}(X(\mathbb C),\mathbb Z)\otimes H^{\mathrm{BM}}_{2\bullet}(Y(\mathbb C),\mathbb Z)
    \arrow[r] & H^{\mathrm{BM}}_{2\bullet}((X\times Y)(\mathbb C),\mathbb Z).
  \end{tikzcd}
\]
By (ii) and the integral K\"unneth theorem, the composite along the left and bottom of the lower square is split injective. Since the middle horizontal map is surjective, it is an isomorphism and the lower right vertical map is split injective. Similarly, (iii) and surjectivity of the top horizontal map imply that the upper right vertical map is an isomorphism.

Let $q:X\times X\rightarrow\Sym^2(X)$ be the quotient map. For $X=\mathbb A^i$ with $i>0$, the fundamental class is not a pushforward of exterior products, since $q_*[\mathbb A^i\times\mathbb A^i]=2[\Sym^2(\mathbb A^i)]$. This suggests adjoining $\gamma_i([Z])=[\Sym^2(Z)]$ for every integral subvariety $Z\subseteq X$ of dimension $i>0$.

Taking the sum and difference of the two coordinates identifies the complement of the diagonal in $\Sym^2(\mathbb A^i)$ with $\mathbb A^i\times((\mathbb A^i\setminus0)/\mu_2)$. By the calculation in \eqref{eq:surface-test-chow} for a single factor $(\mathbb A^i\setminus0)/\mu_2$, its Chow ring is $\mathbb Z[h]/(h^i,2h)$, where $h$ is the first Chern class of the sign line bundle associated to the restriction of $q$ away from the diagonal. Thus, for $i<j<2i$, the class $h^{2i-j}$ has order $2$ in dimension $j$ and extends uniquely across the diagonal by localization.

To obtain the analogous classes for an arbitrary integral subvariety $Z\subseteq X$ of dimension $i$, let $\mathcal L$ be the line bundle associated to the sign representation of the double cover
\[
  (Z\times Z)\setminus\Delta_Z\rightarrow\Sym^2(Z)\setminus\Delta_Z.
\]
For $i<j<2i$, the class
\[
  c_1(\mathcal L)^{2i-j}\cap[\Sym^2(Z)\setminus\Delta_Z]
\]
extends uniquely to $\CH_j(\Sym^2(Z))$. Let $\alpha_i^j([Z])$ denote its pushforward to $\Sym^2(X)$.

Totaro \cite[\S7]{Totaro1999} proves that the operations $\gamma_i$ and $\alpha_i^j$ are well-defined on Chow groups. To describe the relations among these operations and the pushforwards of exterior products, let $A_\bullet$ be a graded abelian group. Following Totaro, we define $F_2(A_\bullet)$ by adjoining to $A_\bullet\otimes A_\bullet$, for each $x\in A_i$ with $i>0$, a generator $\gamma_i(x)$ in degree $2i$ and generators $\alpha_i^j(x)$ in degrees $i<j<2i$. We require that the $\alpha_i^j$ be additive and impose the relations
\[
  \begin{aligned}
    x\otimes y&=y\otimes x,\\
    2\gamma_i(x)&=x\otimes x,\\
    \gamma_i(x+y)&=\gamma_i(x)+x\otimes y+\gamma_i(y),\\
    2\alpha_i^j(x)&=0.
  \end{aligned}
\]
For $A_\bullet=\CH_\bullet(X)$, the first three relations express the symmetry of $q$, the degree of $q$ away from the diagonal, and the expansion of the symmetric square of a sum of cycles, respectively. The last relation follows from $\mathcal L^{\otimes2}\cong\mathcal O$. Thus, we obtain a natural homomorphism
\[
  F_2\CH_\bullet(X)\rightarrow\CH_\bullet(\Sym^2(X)).
\]

By \cite[Lemma~8.1(2)]{Totaro1999}, property (i) implies that $\Sym^2(X)$ also satisfies (i) and that this homomorphism is surjective. Since the second roots of unity are defined over $\mathbb Q$, Totaro's operations commute with extension of scalars to $\mathbb C$. Moreover, as in the proof of \cite[Lemma~8.1(3)]{Totaro1999}, the cycle class map carries Totaro's operations to the corresponding homology operations of Nakaoka. We therefore obtain a commutative diagram
\[
  \begin{tikzcd}[column sep=large,row sep=large]
    F_2\CH_\bullet(X)
    \arrow[r,two heads] \arrow[d,"\sim"'] & \CH_\bullet(\Sym^2(X)) \arrow[d]\\
    F_2\CH_\bullet(X_{\mathbb C})
    \arrow[r,two heads] \arrow[d,"F_2(\mathrm{cl})"'] &
    \CH_\bullet(\Sym^2(X_{\mathbb C})) \arrow[d,"\mathrm{cl}"]\\
    F_2 H^{\mathrm{BM}}_{2\bullet}(X(\mathbb C),\mathbb Z)
    \arrow[r] & H^{\mathrm{BM}}_{2\bullet}(\Sym^2(X)(\mathbb C),\mathbb Z).
  \end{tikzcd}
\]
By Nakaoka's calculation, the bottom horizontal map is split injective. By functoriality of $F_2$, the lower left vertical map is split injective by (ii), and the upper left vertical map is an isomorphism by (iii). The same argument as for products now shows that the top and middle horizontal maps are isomorphisms and that $\Sym^2(X)$ satisfies (ii) and (iii).

\subsubsection{Passage to the full symplectic group}

\begin{proof}[Proof of \Cref{prop:five-torsion-descent}]
For the Sylow $2$-subgroup $P_g\subseteq\Sigma_g$ constructed in \Cref{subsubsec:products-symmetric-squares}, extension of scalars induces an isomorphism
\[
  \CH_\bullet(X_m^g/P_g)\xrightarrow{\ \sim\ }\CH_\bullet((X_m^g/P_g)_{\mathbb C})
\]
for every $m\geq1$. To deduce the corresponding statement for $\mathscr B(G_1^g\rtimes P_g)$, we seek an open subset of the representation $(W^{\oplus m})^{\oplus g}$ on which $G_1^g\rtimes P_g$ acts freely.

The action of $G_1^g$ is already free on $(W^{\oplus m}\setminus0)^g$, with quotient $X_m^g$. To obtain a free action of $P_g$ on the quotient, we proceed as in the proof of \Cref{thm:framed-hilbert-chow} and consider the ordered configuration space
\[
  \operatorname{Conf}_g(X_m)=X_m^g\setminus\bigcup_{i<j}\Delta_{ij},
\]
where $\Delta_{ij}$ is the locus on which the $i$th and $j$th coordinates agree. Since $P_g$ acts freely on $\operatorname{Conf}_g(X_m)$, the preimage of $\operatorname{Conf}_g(X_m)$ in $(W^{\oplus m}\setminus0)^g$ has a free action of $G_1^g\rtimes P_g$, with quotient $\operatorname{Conf}_g(X_m)/P_g$.

Since $\dim W^{\oplus m}=\dim X_m=2m$, both the coordinate subspaces where one coordinate vanishes and the preimages of the diagonals $\Delta_{ij}$ have codimension $2m$. Hence, by equivariant approximation \cite[Definition--Proposition~1]{EdidinGraham1998} and localization, for $j<2m$, we have
\[
  \begin{aligned}
    \CH^j(\mathscr B(G_1^g\rtimes P_g))
    &\cong\CH^j(\operatorname{Conf}_g(X_m)/P_g)\\
    &\cong\CH_{2mg-j}(X_m^g/P_g).
  \end{aligned}
\]
These isomorphisms commute with extension of scalars to $\mathbb C$. Taking $m$ arbitrarily large, we conclude that
\[
  \CH^\bullet(\mathscr B(G_1^g\rtimes P_g))
  \xrightarrow{\ \sim\ }\CH^\bullet((\mathscr B(G_1^g\rtimes P_g))_{\mathbb C}).
\]

Finally, recall that the inclusion $G_1^g\rtimes P_g\subseteq G_g$ induces a finite \'etale morphism
\[
  \eta:\mathscr B(G_1^g\rtimes P_g)\rightarrow\mathscr B G_g
\]
of odd degree. Thus, after localizing at $2$, the projection formula gives $(\deg\eta)^{-1}\eta_*\eta^*=\mathrm{id}$. By functoriality of pullback and flat base change, we obtain a commutative diagram
\[
  \begin{tikzcd}[column sep=large,row sep=large]
    \CH^\bullet(\mathscr B G_g)_{(2)}
    \arrow[r] \arrow[d,"\eta^*"'] &
    \CH^\bullet((\mathscr B G_g)_{\mathbb C})_{(2)}
    \arrow[d,"\eta_{\mathbb C}^*"]\\
    \CH^\bullet(\mathscr B(G_1^g\rtimes P_g))_{(2)}
    \arrow[r,"\sim"] \arrow[d,"\eta_*/\deg\eta"'] &
    \CH^\bullet((\mathscr B(G_1^g\rtimes P_g))_{\mathbb C})_{(2)}
    \arrow[d,"(\eta_{\mathbb C})_*/\deg\eta"]\\
    \CH^\bullet(\mathscr B G_g)_{(2)}
    \arrow[r] & \CH^\bullet((\mathscr B G_g)_{\mathbb C})_{(2)},
  \end{tikzcd}
\]
where the horizontal maps are induced by extension of scalars. Since the composite of the vertical maps in each column is the identity, the top horizontal map is an isomorphism as well. Indeed, its inverse is obtained by composing $\eta_{\mathbb C}^*$, the inverse of the middle horizontal map, and $\eta_*/\deg\eta$.
\end{proof}

\subsection{The Newton class identity over arbitrary fields of characteristic \texorpdfstring{$0$}{0}}

\begin{corollary}
\label{cor:five-torsion-transfer-newton}
Let $S$ be a smooth quasi-projective scheme over a field of characteristic $0$, and let $\mathcal V$ be a rank-$2g$ $\mathbb F_5$-local system on $S$ equipped with a perfect alternating pairing into $\mu_5$. Let
\[
  f:\mathcal V\rightarrow S,\qquad
  h: R=(\mathcal V\setminus0)/\{\pm1\}\rightarrow S
\]
be the structure morphisms, and let $\mathcal L$ be the sign line bundle of the double cover $\mathcal V\setminus0\rightarrow R$. For every $j>0$, we have
\[
  h_*c_1(\mathcal L)^j=\mathsf N_j(f_*\mathcal O_{\mathcal V})
  \qquad\text{in }\CH^j(S)_{(2)}.
\]
Both classes vanish for odd $j$.
\end{corollary}

\begin{proof}
By \Cref{prop:complex-five-torsion-transfer}, both assertions hold for the universal local system on $(\mathscr B G_g)_{\mathbb C}$, which is self-dual after choosing a primitive fifth root of unity. By \Cref{prop:five-torsion-descent}, they hold on $\mathscr B G_g$ over $\mathbb Q$. Pulling back along the classifying morphism $S\rightarrow\mathscr B G_g$ of $\mathcal V$ with its pairing gives the result.
\end{proof}

\begin{proof}[Proof of \Cref{thm:sign-line-newton}]
Applying \Cref{cor:five-torsion-transfer-newton} to $A[5]$ with its Weil pairing gives \eqref{eq:five-torsion-transfer-newton}. The theorem follows by the reduction at the end of \Cref{subsec:five-torsion-bott}.
\end{proof}

\begin{proof}[Completion of the proof of \Cref{thm:intro-curves}]
By \Cref{cor:curves-derham-chow-order}, it remains to determine the order of $\lambda_g$ itself in $\CH^g(\mathscr M_{g,k})$. We apply \Cref{thm:sign-line-newton} to the pullbacks of the universal Jacobian along smooth quasi-projective approximations to $\mathscr M_{g,k}$. For every $j>0$, the product of primes in \eqref{eq:integral-mumford-newton} contains $2$ exactly once. Since all the odd primes are invertible in $\mathbb Z_{(2)}$, we obtain
\[
  \begin{aligned}
    a_j=h_*c_1(\mathcal L)^j
    &=2\mathsf N_j(\mathbb E_g\oplus\mathbb E_g^\vee)\\
    &=0\qquad\text{in }\CH^j(\mathscr M_{g,k})_{(2)}.
  \end{aligned}
\]
Returning to \Cref{lem:signed-pairing}, we conclude that
\[
  \frac{5^{2g}-1}{2}\lambda_g
  =-\sum_{j=1}^g\lambda_{g-j}a_j
  =0\qquad\text{in }\CH^g(\mathscr M_{g,k})_{(2)}.
\]
Since $v_2((5^{2g}-1)/2)=2+v_2(g)=v_2(n_g/2)$, the $2$-primary part of the order of $\lambda_g$ divides the $2$-primary part of $n_g/2$. Of the two possible orders $n_g/2$ and $n_g$ in \eqref{eq:curves-chow-first-power-bounds}, this leaves only $n_g/2$.

Over $\mathbb C$, the cycle class map gives $(n_g/2)\lambda_g=0$ in integral Betti
cohomology. Together with the lower bound from \Cref{prop:cyclic-hodge-order}, this
completes the proof.
\end{proof}

\begin{remark}
For a principally polarized abelian scheme as in \Cref{thm:sign-line-newton}, the relation $2c_1(\mathcal L)=0$ gives $4\mathsf N_j(\mathbb E\oplus\mathbb E^\vee)=0$ in $\CH^j(S)_{(2)}$ for every $j>0$. For the universal Jacobian, the integral Mumford relations give $2\mathsf N_j(\mathbb E_g\oplus\mathbb E_g^\vee)=0$ in $\CH^j(\mathscr M_{g,k})_{(2)}$. Moreover, since $2a_j=0$ in integral Chow, the vanishing of $a_j$ after localization at $2$ gives
\[
  h_*c_1(\mathcal L)^j=0\qquad\text{in }\CH^j(\mathscr M_{g,k})
\]
for every $j>0$ over every field $k$ of characteristic $0$.
\end{remark}

\bibliographystyle{amsalpha}
\bibliography{references}
\end{document}